\documentclass[11pt]{article}

\usepackage[margin=1in]{geometry}
\usepackage{amsmath,amssymb,amsthm,mathtools,mathrsfs}
\usepackage{enumitem}
\usepackage{booktabs}
\usepackage{graphicx}
\usepackage{listings}
\usepackage{hyperref}
\usepackage{authblk}
\hypersetup{colorlinks=true,linkcolor=blue,citecolor=blue,urlcolor=blue}
\newcommand{\safeincludegraphics}[2][]{%
  \IfFileExists{#2}{\includegraphics[#1]{#2}}{%
    \fbox{\parbox[c][2.1in][c]{0.82\linewidth}{\centering
      Missing working figure:\\[0.4em]\texttt{\detokenize{#2}}}}%
  }%
}

\theoremstyle{plain}
\newtheorem{theorem}{Theorem}[section]
\newtheorem{proposition}{Proposition}[section]
\newtheorem{lemma}{Lemma}[section]
\newtheorem{corollary}{Corollary}[section]
\theoremstyle{definition}
\newtheorem{assumption}{Assumption}[section]
\newtheorem{definition}{Definition}[section]
\newtheorem{example}{Example}[section]
\theoremstyle{remark}
\newtheorem{remark}{Remark}[section]

\newcommand{\Ebf}{\mathbf E}
\newcommand{\Pbf}{\mathbf P}

\newcommand{\TV}{\operatorname{TV}}

\newcommand{\KL}{\operatorname{KL}}
\newcommand{\Law}{\operatorname{Law}}

\newcommand{\softmax}{\operatorname{softmax}}

\DeclareMathOperator{\osc}{osc}

\title{Orbit Privacy for Markov Processes:\\Curvature, Mixing, and Adaptive Release Calibration}
\author[1]{Fengnan Deng\thanks{Email: \href{mailto:fdeng2@gmu.edu}{\texttt{fdeng2@gmu.edu}}}}
\author[1]{Anand N. Vidyashankar\thanks{Corresponding author. Email: \href{mailto:avidyash@gmu.edu}{\texttt{avidyash@gmu.edu}}}}
\affil[1]{Department of Statistics, George Mason University, Fairfax, Virginia 22030, USA}
\date{}

\begin{document}
\maketitle

\begin{abstract}
We study privacy for statistics released from Markov processes.  Orbit privacy
requires the output laws of a common randomized mechanism to be close under
declared population, structural, or transition-conditioned comparison laws.
Fixed- and random-scale location--scale mechanisms convert Wasserstein
pre-noise envelopes for the statistic and its calibration quantity into
total-variation guarantees.  Coupling, return-time and regenerative arguments,
together with Dobrushin and Wasserstein contraction and positive coarse Ricci
curvature, control the propagated trace of protected perturbations; faster
forgetting reduces the required noise, yielding privacy amplification by
Markov mixing before randomization.  For occupation and transition empirical
measures, we derive conditional bridge bounds, explicit finite-state good-event
estimates, guarded adaptive calibration, and oracle-scale accuracy with
exponentially small failure probability.  Under a fixed true law, we establish
first- and second-order limits for raw and repaired releases, identify
direct-noise and adaptive phase transitions, and quantify changes in restricted
concentration exponents.  Public repair and score-coordinate mechanisms
preserve model-specific constraints such as positivity, stability, and
subcriticality.  For transition flows, the log-score/softmax release strictly contracts the
privacy-induced covariance at a common noise scale and always returns an
admissible positive release with finite forward-KL risk.  No ordering of
separately calibrated scalar risks holds uniformly across comparison classes,
envelope norms, and noise levels.  The formal
definition permits other output divergences, but the detailed Markov mechanism
theory is developed in total variation.
\end{abstract}


\medskip

\section{Introduction}
\label{sec:introduction}

Markov models are often published through summaries of their dynamics rather
than through the individual trajectories from which those summaries were
estimated.  Transition matrices and transition flows are used to represent
clinical decisions, movements through hospital and care-pathway states, and
changes in credit ratings
\cite{SonnenbergBeck1993MarkovMDM,DeDekenCoolsVanDeynsePutmanBarbe2025CarePathwayMC,FoucrierEtAl2022HospitalPathwaysCOVID,JarrowLandoTurnbull1997CreditSpreads,MalikThomas2012TransitionMatrixCreditRatings}.
Such objects support planning, prediction, simulation, and risk assessment, but
they may also reveal features of the population or transition mechanism from
which they were learned.  Moreover, a useful released transition structure
must remain nonnegative, normalized, and probabilistically meaningful.  The
problem is therefore not simply to add noise to a table.  It is to release a
statistic of a dependent stochastic system while controlling what the released
output laws reveal and preserving the structure needed for the release to be
used.

The same issue arises beyond finite-state chains.  A released autoregressive
coefficient should remain in the stable region; a branching reproduction
parameter intended to describe a subcritical population should remain below
one; volatility and random-affine summaries must respect positivity and
contraction.  These examples lead to the question studied here.  Given a
statistic computed from an observed Markov process, how should one calibrate a
randomized release so that declared stochastic distinctions are difficult to
infer, while the public output remains in an admissible state or parameter
space?  The answer depends jointly on the geometry of the Markov state space,
the way a protected perturbation propagates through the process, the modulus of
the statistic, the noise scale, and the coordinate system used for the final
release.

Let $P_0$ be a reference path law and let $\mathcal O(P_0)$ be a declared
structural class when structural variation is active.  One common randomized
mechanism is applied to the observed trajectory under every law being compared.
The structural orbit or comparison class is specified in the space of path
laws, but privacy is measured between the induced distributions of the
released output.  Besides reference-centered structural comparisons, the paper
studies local conditional comparisons under a fixed path law, such as two
possible transitions from the same state, and simultaneous comparisons in
which both the structural law and the local transition configuration change.
The latter retain a conditional past bridge as well as the forward Markov
evolution.  When $\mathcal O(P_0)=\{P_0\}$, no structural comparison is
active, but the local conditional comparisons remain nontrivial.  Thus the
protected object is not a perturbed population law chosen by an oracle; it is
the distinction among stochastic experiments as seen through the output of one
mechanism.

Classical differential privacy fits into this formulation as the fully
conditioned deterministic-data experiment.  If the comparison laws are Dirac
measures at neighboring databases, the induced output laws are the usual
mechanism kernels $M(x,\cdot)$ and $M(x',\cdot)$
\cite{DworkMcSherryNissimSmith2006,DworkRoth2014}.  Nondegenerate path or
conditional laws instead retain the sampling randomness of the statistic and
the propagation of the protected perturbation through the process.  This
conditioning distinction is central here.  Pufferfish, Blowfish, and the Markov
Quilt mechanism also begin from declared comparisons or data-generating
scenarios
\cite{KiferMachanavajjhala2014Pufferfish,HeMachanavajjhalaDing2014Blowfish,SongWangChaudhuri2017Pufferfish}.
Pierquin et al.\ \cite{PierquinEtAl2024} extend the Wasserstein mechanism to
general additive noise under R\'enyi Pufferfish privacy.  Here coupling,
return times, and regeneration bound the $W_1$ separation of Markov
statistics for total-variation calibration.  We study predictive disclosure
for general released experiments in separate work.

The fixed- and random-scale location--scale mechanisms provide the analytic
interface between the probability theory and the privacy guarantee.  If $T_n$
is the statistic, $H_n$ is a calibration statistic when the scale is adaptive,
and $Z$ is independent mechanism noise, the raw release has the form
\[
        Y_n^{\rm raw}=T_n+\sigma(H_n)Z,
\]
with fixed scale as the special case in which $H_n$ is inactive.  The first
step is to control a pre-noise Wasserstein separation between the laws of
$T_n$, or the joint movement of $(T_n,H_n)$ when the scale is random.  A
location--scale smoothing inequality then converts that probabilistic envelope
into a total-variation bound for the output laws.  Finally, a fixed public
Markov kernel returns the raw private release to the admissible release class.
The definition of orbit privacy permits other output divergences, but the
detailed Markov theory in this paper uses total variation because expectation-
level coupling and $W_1$ envelopes pass naturally through location--scale
smoothing.  Total variation controls differences in event probabilities; it
does not provide a uniform likelihood-ratio guarantee.  Stronger output
divergences require correspondingly stronger pathwise, tail, or likelihood-
ratio control and belong to the broader program.

The main probability contribution is to quantify how the Markov dynamics
alter the pre-noise envelope.  A local perturbation may affect later states
until the process forgets it, while a persistent structural perturbation is
injected repeatedly and is attenuated rather than eliminated.  Faithful
coupling, return times, regeneration, Dobrushin contraction, and Wasserstein
contraction measure the cumulative trace that reaches the statistic.  Faster
forgetting shortens this trace and reduces the noise required for a fixed
output-law privacy level.  We call this privacy amplification by Markov mixing.
The amplification takes place in the data-generating process before privacy
noise is added.  It is therefore distinct from amplification obtained by
applying a mixing Markov operator to the output of a private mechanism
\cite{BalleBartheGaboardiGeumlek2019Mixing}, and from amplification by hiding
intermediate states in a contractive noisy iteration
\cite{FeldmanMironovTalwarThakurta2018Iteration}.

Viewed from Markov perturbation theory, privacy asks for more than the
stability of one approximate kernel.  Perturbation results for approximate
Markov chains and noisy MCMC primarily control finite-time marginals, invariant
laws, or ergodic averages
\cite{Mitrophanov2005Sensitivity,RudolfSchweizer2018Perturbation,
JohndrowMattingly2017Coupling,AlquierFrielEverittBoland2016NoisyMonteCarlo,
MedinaAguayoLeeRoberts2016NoisyMH,LeeLatuszynski2014ABC}.  A release mechanism
adds four demands.  The comparison ranges over a declared class of structural
or conditional alternatives; finite-horizon cumulants, moment-generating
functions, and restricted concentration exponents must remain stable; the
protected distinction may be a conditional path event and therefore involve
past bridges and reverse kernels; and the noise scale may be estimated from
the same protected path.  These are perturbation questions created by privacy,
not by approximate simulation alone.

The resulting theory has three different levels of uniformity.  A local
transition comparison uses the trace of one fixed reference kernel over the
active starting pairs.  A structural conclusion may be uniform over a kernel
orbit without requiring uniform regeneration over that orbit: a hybrid-kernel
telescope inserts one alternative transition at a time and propagates every
resulting defect through the reference dynamics.  Uniform regeneration over
the orbit is first needed when the regenerative cycle laws, cumulants,
finite-horizon moment-generating functions, bridge probabilities, or adaptive
calibration quantities associated with the alternative kernels themselves are
compared.  In finite state space, a suitable primitive skeleton supplies the
reference forgetting gap even when the one-step Dobrushin coefficient equals
one; in general state space, regeneration must be combined with moments of the
cost accumulated during regenerative excursions.  Dobrushin contraction is
the discrete-cost specialization of this formulation, Ollivier's coarse Ricci
curvature gives a geometric one-step evaluation, and splitting and return
cycles supply the trace and exponent control beyond global contraction
\cite{Ollivier2009Ricci,JoulinOllivier2010Curvature,
AthreyaNey1978NewApproach,Nummelin1978Splitting,MeynTweedie2009}.

The empirical objects needed for this program require more than a one-step
kernel perturbation bound.  We develop orbit-stable return--reward transforms
for occupation and transition empirical measures, including unbounded
observables controlled by a Lyapunov envelope.  For transition statistics, a
scalar cycle transform can fail even for an i.i.d. two-state chain.  Under the
full split in Example~\ref{ex:two-state-boundary-operator}, consecutive
transition rewards share a random boundary state.  The boundary operator
accounts for their covariance and gives the correct cumulant.  Conditional
transition comparisons require a past-bridge term in addition to the future
propagation.  Finite-state kernel releases also require probability bounds for
poorly visited rows and small transition cells.  When the Dobrushin, curvature,
or stability quantity is estimated from the same protected trajectory, the
statistic and scale-selection statistic must be controlled jointly.  The
guarded mechanisms isolate the exceptional-event contribution, and the
adaptive scale approximates its oracle counterpart with exponentially small
failure probability under the stated regeneration and concentration conditions.

Under the fixed true law $P_0$, we then study the probabilistic behavior of the
released objects.  The regenerative construction yields a joint limit for the
statistic and the random multiplier used by the mechanism.  This formulation
covers fixed, oracle, random-scale, and data-adaptive releases.  Hadamard
directional differentiability allows nonsmooth calibration functionals, such as
maxima and absolute row differences entering a Dobrushin coefficient, to feed
into the same limit theorem.  The resulting phase behavior depends on the
relative sizes of the sampling scale, the direct privacy scale, and the scale
on which the multiplier is estimated.  At the critical adaptive boundary, the
additional product of the calibration fluctuation and the independent
mechanism noise is generally non-Gaussian.  The same analysis shows how privacy
changes the local curvature and restricted exponents in the concentration
bounds, while calibration failures form a separate exponential channel.  These
are pointwise probabilistic results under $P_0$; no uniform inferential theory
over a non-singleton structural orbit is asserted.

Utility is therefore part of mechanism design rather than a consequence of
post-processing alone.  Public repair preserves the privacy bound, but the
state-space cost, statistic modulus, admissible coordinates, and derivative of
the decoder determine both the privacy envelope and how the calibrated noise
enters the released object.  At a common first-order noise scale, exact
log-score perturbation followed by softmax has strictly smaller
privacy-induced limiting covariance than Euclidean projection in every
nonzero transition-flow tangent direction.  After separate calibration,
however, a strict Loewner improvement is not available uniformly, and no
scalar-risk ordering persists across comparison classes, envelope norms,
public floors, and noise levels.  The score release remains positive and has
finite forward-KL risk, whereas unregularized projection reaches the boundary
with positive probability.  Binary-softmax coordinates for stable
autoregression and a bounded score for the branching mean illustrate the same
distinction between common-scale coordinate contraction and mechanism-specific
calibration.  No unrestricted optimality over release transformations is
asserted.

This utility perspective is complementary to the time-series privacy work of
McElroy, Roy, and Hore.  Their FLIP mechanism releases a transformed time
series and uses all-pass filtering to preserve second-order structure important
for prediction; the multivariate extension uses matrix all-pass filters and an
optimization of privacy against multivariate utility
\cite{McElroyRoyHore2023FLIP,HoreMcElroyRoy2025MultivariatePrivacy}.  The
present paper instead releases Markov summaries and structural statistics and
calibrates them through the propagation of perturbations in the underlying
process.  The common principle is that a privacy mechanism for dependent data
must preserve the structure required for its intended use, but the release
objects and the probability tools are different.

The finite-state transition-flow theory provides the canonical discrete
example.  Stable autoregression and subcritical branching with immigration
show how the same program operates for Euclidean and countable-state Markov
systems.  Appendices~\ref{app:simulation} and~\ref{app:simulation-ar2}
retain, respectively, the finite-state transition-flow study and the
conservative AR$(2)$ coefficient-release illustration.  They show how the
probabilistic scale, public good events, and admissible coordinates affect the
output; they are not intended as a broad empirical efficiency study.

The paper is organized as follows.  Section~\ref{sec:framework} defines orbit
privacy and proves the fixed- and random-scale location--scale results together
with data processing and probabilistic admissibility.  Section~\ref{sec:probabilistic-theory}
develops trace-admissible coupling, privacy amplification by Markov mixing,
orbit-uniform regenerative stability, conditional bridges, and guarded
adaptive calibration.  Section~\ref{sec:limit-laws-privacy} establishes the
joint regenerative limit, phase transitions for general random multipliers,
Hadamard-directional calibration consequences, and private concentration
exponents.  Section~\ref{sec:release-design-examples} develops admissible
release design, including common-scale covariance contraction and the
matched-calibration qualifications for softmax and projection, and gives
finite-state, autoregressive, and branching examples.
Section~\ref{sec:focused-concluding-remarks} concludes.  The two numerical
illustrations follow as appendices.  Appendix~\ref{app:numerical-supplement} gives the
finite-noise comparisons, the exceptional-event bounds over the path-length
grid, and the accompanying code.
\section{Orbit privacy and location--scale releases}
\label{sec:framework}

Let $X=(X_t)_{t\geq0}$ be a stochastic process with state space $E$.  We call
its probability law $P$ the \emph{path law}; for each $n$, the distribution of
the observed trajectory $(X_0,\ldots,X_n)$ is the corresponding finite-dimensional
joint distribution under $P$.  Set
$\mathcal G_n=\sigma(X_0,\ldots,X_n)$ and
$\mathcal G_\infty=\sigma(X_t:t\geq0)$.  An $\mathbb R^m$-valued statistic
$T_n$, measurable with respect to $\mathcal G_n$, is to be released through a
randomized mechanism, and $Y_n$ denotes the released statistic.  Privacy
concerns the distribution of $Y_n$, not only the realized value of $T_n$:
after the same mechanism is applied, the output distributions under the
stochastic laws being protected should be difficult to distinguish.

This section isolates the analytic step that turns a probabilistic bound for
$T_n$ into such an indistinguishability guarantee.  The Markov analysis begins in Section~\ref{sec:probabilistic-theory},
where trace coupling, regeneration, and curvature control the separation of the
sampling distributions of $T_n$.  Here we define orbit privacy, prove the fixed-
and random-scale location--scale bounds used throughout the paper, and record
the probability argument used when the randomized output must be returned to
the state space of the statistic.

\subsection{Path laws and orbit privacy}
\label{subsec:comparison-laws}

Fix a reference path law $P_0$ and a class $\mathcal O(P_0)$ of path laws
associated with it.  The class may describe structural perturbations of the
reference process or a collection of possible laws over which the release is
to be stable.  It is fixed before the mechanism is applied.  The mechanism does
not observe or perturb a path law; it acts on the realized trajectory and is
evaluated under each law in $\mathcal O(P_0)$.

For each $n$, a randomized release mechanism is a Markov kernel
$M_n:E^{n+1}\rightsquigarrow\mathsf Y$.  Conditional on the observed trajectory,
its output satisfies, for every measurable $B\subseteq\mathsf Y$,
\[
        \mathbb P\{Y_n\in B\mid\mathcal G_n\}
        =M_n\{(X_0,\ldots,X_n),B\}.
\]
Under a path law $P$, the resulting output distribution is
$\Law_P(Y_n)=P^{(n)}M_n$, where $P^{(n)}$ is the joint law of
$(X_0,\ldots,X_n)$.  Thus the class of path laws is mapped by the same mechanism
into a collection of output distributions.

\begin{definition}[Orbit privacy]
\label{def:orbit-privacy}
Let $\mathsf d$ be a distance or divergence between probability distributions
on $\mathsf Y$.  The mechanism $M_n$ satisfies $\mathsf d$-orbit privacy at
level $\tau$ relative to $P_0$ and $\mathcal O(P_0)$ if
\begin{equation}
\label{eq:orbit-privacy-definition}
        \mathsf d\!\left\{\Law_{P_0}(Y_n),\Law_P(Y_n)\right\}
        \leq \tau
        \qquad
        \text{for every }P\in\mathcal O(P_0),\ P\neq P_0 .
\end{equation}
\end{definition}

When $\mathcal O(P_0)=\{P_0\}$, no structural comparison is active.  The local
privacy questions studied later remain nontrivial: they keep the structural law
$P_0$ fixed and compare output distributions under different conditional path
laws, such as conditioning on two possible transitions.  Those comparisons are
stated directly where they enter the Markov analysis.  The mechanism bounds
below apply to any two path laws, including such conditional laws, and
calibrate the release in total variation.

\subsection{Fixed- and random-scale location--scale mechanisms}
\label{subsec:additive-mechanisms}

We use $\TV(\mu,\nu)=\sup_A|\mu(A)-\nu(A)|$ and let $W_1$ denote the
Wasserstein distance on $\mathbb R^m$ induced by the $\ell^1$ norm.  In
particular, any coupling $(U,V)$ of $\mu$ and $\nu$ gives
\begin{equation}
\label{Wass-L1bd}
        W_1(\mu,\nu)\leq \mathbb E\|U-V\|_1 .
\end{equation}

Let $q$ be a probability density on $\mathbb R^m$, write
$q_\sigma(z)=\sigma^{-m}q(z/\sigma)$, and let $Z\sim q$ be independent of
$\mathcal G_\infty$.  The fixed-scale location--scale release is
\begin{equation}
\label{eq:fixed-location-scale-release}
        Y_n=T_n+\sigma Z.
\end{equation}
Under any path law $P$, $\Law_P(Y_n)=\Law_P(T_n)*q_\sigma$.  The following
smoothing estimate is the link between the sampling distribution of the
statistic and the distribution of the released statistic.

\begin{lemma}[Location--scale smoothing]
\label{lem:general-smoothing}
Let $q\in W^{1,1}(\mathbb R^m)$ be a probability density and put
\[
        C_q:=\frac12\max_{1\leq j\leq m}\|\partial_jq\|_{L^1}.
\]
Then, for all probability measures $\mu$ and $\nu$ on $\mathbb R^m$ with
finite first moments and every $\sigma>0$,
\begin{equation}
\label{eq:location-smoothing}
        \TV(\mu*q_\sigma,\nu*q_\sigma)
        \leq \frac{C_q}{\sigma}W_1(\mu,\nu).
\end{equation}
\end{lemma}

\begin{proof}
For a measurable set $A$, define
$h_A(x)=\int_Aq_\sigma(y-x)\,dy$.  Its weak partial derivatives satisfy
$\partial_jh_A(x)=-\int_A\partial_jq_\sigma(y-x)\,dy$.  Since
$\int\partial_jq_\sigma=0$, the absolute value of this integral is at most
$\frac12\|\partial_jq_\sigma\|_{L^1}$, and hence $h_A$ is
$C_q/\sigma$-Lipschitz for the $\ell^1$ norm.  Kantorovich--Rubinstein duality
gives
\[
        |(\mu*q_\sigma)(A)-(\nu*q_\sigma)(A)|
        \leq \frac{C_q}{\sigma}W_1(\mu,\nu),
\]
and taking the supremum over $A$ proves the result.
\end{proof}

\begin{corollary}[Gaussian smoothing]
\label{cor:gaussian-laplace-smoothing}
For the standard Gaussian density on $\mathbb R^m$,
$C_q=1/\sqrt{2\pi}$, and therefore
\[
        \TV(\mu*\varphi_{\sigma,m},\nu*\varphi_{\sigma,m})
        \leq \frac{1}{\sqrt{2\pi}\,\sigma}W_1(\mu,\nu).
\]
\end{corollary}

The probabilistic work needed for a fixed-scale release is now transparent.  If
$\mathcal O(P_0)$ contains structural alternatives, define
\[
        b_n:=\sup_{\substack{P\in\mathcal O(P_0)\\ P\neq P_0}}
        W_1\!\left\{\Law_{P_0}(T_n),\Law_P(T_n)\right\},
\]
whenever this set of alternatives is nonempty.  The quantity $b_n$ is determined
before noise is added; it records how far the sampling distribution of the
statistic can move over the structural orbit.

\begin{theorem}[Fixed-scale location--scale release]
\label{thm:additive-or-mechanism}
Under the preceding assumptions,
\[
        \sup_{\substack{P\in\mathcal O(P_0)\\ P\neq P_0}}
        \TV\!\left\{\Law_{P_0}(Y_n),\Law_P(Y_n)\right\}
        \leq \frac{C_qb_n}{\sigma}.
\]
Consequently, total-variation orbit privacy at level $\tau$ is obtained by
choosing $\sigma\geq C_qb_n/\tau$.  More generally, for any two path laws $P$
and $Q$, the same conclusion holds with
$W_1\{\Law_P(T_n),\Law_Q(T_n)\}$ in place of $b_n$.
\end{theorem}

\begin{proof}
Apply Lemma~\ref{lem:general-smoothing} to the two sampling distributions and
then take the supremum over the structural alternatives.
\end{proof}

A fixed scale is appropriate when a deterministic upper bound on the
probabilistic separation is available.  In a Markov problem, however, the
contraction or stability quantity used in that bound may itself be estimated
from the observed trajectory.  Let $H_n$ be an $\mathsf H$-valued,
$\mathcal G_n$-measurable calibration statistic and let
$\sigma:\mathsf H\to(0,\infty)$ be measurable.  With the same $Z$, independent
of $\mathcal G_\infty$, the random-scale release is
\begin{equation}
\label{eq:random-location-scale-release}
        Y_n=T_n+\sigma(H_n)Z.
\end{equation}
Translation and dilation of the noise law also enter smooth-sensitivity
calibration \cite{NissimRaskhodnikovaSmith2007}.  Here the total-variation
bound averages the location and log-scale changes over coupled trajectories.

\begin{lemma}[Random-scale location--scale smoothing]
\label{lem:random-scale-smoothing}
Assume $q\in W^{1,1}(\mathbb R^m)$ and
\[
        A_q:=\frac12\int_{\mathbb R^m}
        |m q(z)+z\cdot\nabla q(z)|\,dz<\infty.
\]
For $u\in\mathbb R^m$ and $h\in\mathsf H$, let $Q_{u,h}$ have density
$q_{\sigma(h)}(\,\cdot-u)$.  Then, for all $u,v$ and $h,\widetilde h$,
\begin{equation}
\label{eq:random-scale-deterministic}
\begin{aligned}
        \TV(Q_{u,h},Q_{v,\widetilde h})
        \leq{}&
        \frac{C_q}{\sigma(h)\wedge\sigma(\widetilde h)}\|u-v\|_1 \\
        &+A_q|\log\sigma(h)-\log\sigma(\widetilde h)|.
\end{aligned}
\end{equation}
Consequently, for any coupling of $(U,H)$ and $(V,\widetilde H)$,
\begin{equation}
\label{eq:random-scale-coupled}
\begin{aligned}
&\TV\!\left\{
  \Law\bigl(U+\sigma(H)Z\bigr),
  \Law\bigl(V+\sigma(\widetilde H)Z\bigr)
  \right\} \\
&\qquad\leq
 C_q\,\mathbb E\!\left[
 \frac{\|U-V\|_1}{\sigma(H)\wedge\sigma(\widetilde H)}
 \right]
 +A_q\,\mathbb E|\log\sigma(H)-\log\sigma(\widetilde H)|,
\end{aligned}
\end{equation}
where $Z\sim q$ is independent of the coupled variables.
\end{lemma}

\begin{proof}
By the triangle inequality and Lemma~\ref{lem:general-smoothing},
\[
\begin{aligned}
\TV(Q_{u,h},Q_{v,\widetilde h})
&\leq \TV(Q_{u,h},Q_{v,h})+\TV(Q_{v,h},Q_{v,\widetilde h}) \\
&\leq \frac{C_q}{\sigma(h)\wedge\sigma(\widetilde h)}\|u-v\|_1
      +\TV(Q_{v,h},Q_{v,\widetilde h}).
\end{aligned}
\]
For the scale term, put
$\rho=\log\sigma(h)$ and $\widetilde\rho=\log\sigma(\widetilde h)$.  Since
$q_{e^t}(y)=e^{-mt}q(e^{-t}y)$,
\[
        \partial_tq_{e^t}(y)
        =-e^{-mt}\{m q(z)+z\cdot\nabla q(z)\},
        \qquad z=e^{-t}y,
\]
and a change of variables gives
$\|\partial_tq_{e^t}\|_{L^1}=2A_q$.  Therefore
\[
\TV(Q_{v,h},Q_{v,\widetilde h})
=\frac12\|q_{e^\rho}-q_{e^{\widetilde\rho}}\|_{L^1}
\leq\frac12\int_{\rho\wedge\widetilde\rho}^{\rho\vee\widetilde\rho}
\|\partial_tq_{e^t}\|_{L^1}\,dt
=A_q|\rho-\widetilde\rho|.
\]
Combining the two bounds proves \eqref{eq:random-scale-deterministic}.
For a measurable set $B$ and the chosen coupling,
\[
\begin{aligned}
&|\mathbb P\{U+\sigma(H)Z\in B\}
 -\mathbb P\{V+\sigma(\widetilde H)Z\in B\}| \\
&\qquad\leq \mathbb E|Q_{U,H}(B)-Q_{V,\widetilde H}(B)|
\leq \mathbb E\,\TV(Q_{U,H},Q_{V,\widetilde H}).
\end{aligned}
\]
Taking the supremum over $B$ and applying the deterministic estimate proves
\eqref{eq:random-scale-coupled}.
\end{proof}

In particular, if $\mathsf H\subseteq\mathbb R$, $\sigma(h)\geq\sigma_{\min}>0$ and
$|\log\sigma(h)-\log\sigma(\widetilde h)|
\leq L_\sigma|h-\widetilde h|$, then the right-hand side of
\eqref{eq:random-scale-coupled} is at most
\[
        \frac{C_q}{\sigma_{\min}}\mathbb E\|U-V\|_1
        +A_qL_\sigma\mathbb E|H-\widetilde H|.
\]
Later sections obtain these two expectations from a joint coupling of the
Markov trajectories and show when the adaptive scale is asymptotically
indistinguishable from its oracle counterpart.

\subsection{Probabilistic admissibility}
\label{subsec:repair-fidelity}
\label{subsubsec:repair}

The statistic $T_n$ often takes values in a measurable set
$\mathcal C\subseteq\mathbb R^m$, its state space.  After noise is added, the
released statistic $Y_n$ need not remain in $\mathcal C$.  A noisy probability
vector may have negative coordinates or fail to have unit mass, a noisy
transition flow may violate its balance equations, and a perturbed parameter
may leave the region in which the process is stable.  We call a released
statistic probabilistically admissible when it belongs to $\mathcal C$ almost
surely.

Let $R:\mathbb R^m\rightsquigarrow\mathcal C$ be a Markov kernel satisfying
$R(y,\mathcal C)=1$ for every $y$.  Applying the same Markov kernel to two
probability laws cannot increase their total variation distance; this is the
data-processing step.  When $R$ is applied after randomization to return the
output to $\mathcal C$, it provides the repair.  If $Y_n$ is the location--scale
output, write $Y_n^{\rm rep}$ for the output obtained by applying $R$.  A
measurable map from $\mathbb R^m$ into $\mathcal C$ is included through its
point-mass Markov kernel.

\begin{proposition}[Data processing and probabilistic admissibility]
\label{thm:repair-preserves-privacy}
\label{lem:or-post-processing}
For probability measures $\mu$ and $\nu$ on $\mathbb R^m$,
\begin{equation}
\label{eq:tv-data-processing}
        \TV(\mu R,\nu R)\leq\TV(\mu,\nu).
\end{equation}
Consequently, for any two path laws $P$ and $Q$,
\begin{equation}
\label{eq:repair-data-processing}
        \TV\!\left\{\Law_P(Y_n^{\rm rep}),\Law_Q(Y_n^{\rm rep})\right\}
        \leq
        \TV\!\left\{\Law_P(Y_n),\Law_Q(Y_n)\right\}.
\end{equation}
Hence every total-variation orbit or conditional privacy bound established for
$Y_n$ is preserved by the final Markov kernel, and
$Y_n^{\rm rep}\in\mathcal C$ almost surely.
\end{proposition}

\begin{proof}
For every measurable $B\subseteq\mathcal C$,
\[
        |(\mu R)(B)-(\nu R)(B)|
        =\left|\int R(y,B)\,(\mu-\nu)(dy)\right|
        \leq\TV(\mu,\nu),
\]
because $0\leq R(y,B)\leq1$.  Taking the supremum over $B$ proves
\eqref{eq:tv-data-processing}.  The repaired laws are
$\Law_P(Y_n)R$ and $\Law_Q(Y_n)R$, which gives
\eqref{eq:repair-data-processing}; the support condition gives
$Y_n^{\rm rep}\in\mathcal C$ almost surely.
\end{proof}

Probabilistic admissibility does not by itself determine statistical utility.
The appropriate coordinates and state space depend on the Markov object being
released.  Projection, score-space perturbation followed by softmax, row
clipping, and stability repair are therefore studied in
Section~\ref{sec:release-design-examples}, after the corresponding empirical
measures and limit laws have been developed.  If a floor, tuning
parameter, or final Markov kernel is itself selected from the observed
trajectory, its data dependence must be included in the mechanism rather than
treated as a fixed final step.
\section{The probabilistic theory}
\label{sec:probabilistic-theory}

Perturbation theory for Markov chains and approximate MCMC typically compares
one perturbed kernel with a reference kernel and controls finite-time
marginals, invariant laws, or ergodic averages
\cite{Mitrophanov2005Sensitivity,RudolfSchweizer2018Perturbation,
JohndrowMattingly2017Coupling,AlquierFrielEverittBoland2016NoisyMonteCarlo,
MedinaAguayoLeeRoberts2016NoisyMH,LeeLatuszynski2014ABC}.  Privacy requires a
different collection of controls.  The comparison is taken over a declared
class of structural or conditional alternatives; the released statistic must
be controlled at finite horizons; concentration and cumulant quantities must
remain stable; and, when the scale is estimated from the protected path, the
calibration statistic becomes part of the mechanism.  These requirements lead
to three distinct levels of uniformity.

First, a local comparison is propagated by a fixed reference kernel and needs
control of the reference trace only over the active starting pairs.  Second, a
structural comparison may be uniform over a kernel orbit without requiring a
regenerative construction uniform over the orbit: a hybrid-kernel telescope
reduces the comparison to one-step defects against the reference kernel, and
each injected defect is propagated by the reference dynamics.  Third, when the
cycle laws, cumulants, finite-horizon moment generating functions, conditional
probability bounds, or calibration statistics associated with the alternative
kernels are themselves compared, the regenerative structure must be controlled
uniformly over the orbit.  Theorems~\ref{thm:trace-perturbation},
\ref{thm:privacy-amplification}, and~\ref{thm:orbit-regenerative-stability}
correspond to these three levels.

Throughout, $E$ is a Polish space with its Borel sigma-field, $K_0$ is a
$\varphi$-irreducible positive Harris recurrent reference kernel with invariant
probability $\pi_0$ and aperiodic return increments, and
$c:E\times E\to[0,\infty]$ is a lower-semicontinuous metric or extended metric
compatible with the released statistic.  We write $W_{1,c}$ for the
corresponding, possibly extended, Wasserstein distance.  Finite-horizon paths
may start from arbitrary initial laws.  The invariant law enters the reference
coupling through the finite-mean return identity and enters stationary
structural comparisons through orbit averaging.

\subsection{Trace-admissible coupling and perturbation of path statistics}
\label{subsec:trace-coupling}

Why should privacy improve with the length of the released trajectory?  It
need not.  If the chain never moves, then a time average repeats the protected
observation and its sensitivity remains of constant order.  What creates
amplification is decay of the propagated trace.  When that trace is summable,
the influence of one protected coordinate on a time average is diluted at rate
$n^{-1}$.

The transparent case is Dobrushin contraction.  If two copies of the chain are
coupled so that their expected disagreement $u_h$ satisfies
\begin{equation}
\label{eq:dobrushin-motivation}
        u_{h+1}\le \alpha u_h
        \qquad\Longrightarrow\qquad
        \sum_{h\ge0}u_h\le \frac{u_0}{1-\alpha},
\end{equation}
then a perturbation introduced at one time is forgotten geometrically.  For the discrete cost, the same coefficient is the total-variation contraction
coefficient of the Markov operator, so this is also the elementary
strong-data-processing form of one-step forgetting
\cite{Dobrushin1956NonstationaryI,DelMoralLedouxMiclo2003Contraction,PolyanskiyWu2017SDPI}.
A global contraction coefficient is not needed, however.  A transition-level
comparison needs only the cost accumulated from the declared post-transition
pair.  A structural comparison needs the one-step kernel defect propagated by
the reference dynamics.  The common object is the \emph{trace potential}
\begin{equation}
\label{eq:trace-potential}
\begin{aligned}
        g_{c,h}^{0}(x,y)
        &:=\Ebf_{x,y}^{0}c(X_h,Y_h),\\
        \mathcal U_{c,H}^{0}(x,y)
        &:=\sum_{h=0}^{H}g_{c,h}^{0}(x,y),
        \qquad
        \mathcal U_c^{0}(x,y):=\sum_{h\ge0}g_{c,h}^{0}(x,y),
\end{aligned}
\end{equation}
computed along a coupling of two copies of the reference chain.  On the same
coupling space put
\begin{equation}
\label{eq:random-trace}
        R_{c,H}^{0}:=\sum_{h=0}^{H}c(X_h,Y_h),
        \qquad
        R_c^{0}:=\sum_{h\ge0}c(X_h,Y_h).
\end{equation}
For a faithful coupling, the cost vanishes after coalescence.  Contraction,
when available, evaluates the trace potential; it is not needed to define it.

\begin{definition}[Trace-admissible reference coupling]
\label{def:trace-admissible}
A measurable family $\{\mathbf Q_{x,y}^{0}:(x,y)\in E^2\}$ is a
$c$-trace-admissible coupling of $K_0$ if both coordinates are $K_0$-chains
started from $x$ and $y$, and the profiles $g_{c,h}^{0}$ and partial traces
$\mathcal U_{c,H}^{0}$ are measurable and finite at every starting pair used by
the comparison.  It is $p$th-order trace-admissible if
$\Ebf_{x,y}^{0}(R_c^{0})^p<\infty$ at those pairs.
\end{definition}

\paragraph{Finite- and general-state trace control.}
For a finite-state irreducible and aperiodic reference chain, some skeleton
$K_0^m$ is strictly positive and hence has Dobrushin coefficient
\[
        \alpha_m:=\alpha(K_0^m)<1.
\]
A maximal coupling of the $m$-skeleton therefore has a geometrically
integrable meeting time uniformly over the finitely many starting pairs.  If
$c_{\max}:=\max_{x,y}c(x,y)<\infty$, common bridge fills within each skeleton
block give
\begin{equation}
\label{eq:finite-state-trace-bound}
        \sup_{x,y\in E}\mathcal U_c^{0}(x,y)
        \le \frac{m c_{\max}}{1-\alpha_m},
\end{equation}
and all polynomial trace moments, together with a small exponential trace
moment, follow automatically.  Thus a one-step forgetting gap is not required:
if $\alpha(K_0)=1$, the $m$-step skeleton supplies the gap.  Stationarity is
used later for structural averages; the uniformity here is only over starting
pairs for the fixed reference chain.

On a general state space, positive Harris recurrence supplies regeneration but
does not by itself control an unbounded release-compatible cost accumulated
before coupling.  Polynomial trace results therefore require moments of
$R_c^{0}$, and exponent-level results require a small exponential moment.  A
standard sufficient route is a drift condition for a function $V$ together
with $c(x,y)\le C\{V(x)+V(y)\}$ and the corresponding moment control along a
regenerative excursion.

Nummelin splitting and renewal coupling give a faithful reference coupling
\cite{Nummelin1978Splitting,AthreyaNey1978NewApproach,MeynTweedie2009,
Lindvall1992Coupling,Thorisson2000Coupling}.  Fill each $m$-step skeleton
block from the conditional $K_0$-path law given its endpoints.  After the
first shared regeneration endpoint use identical transitions for both chains.

\begin{proposition}[Return transforms and moments of the coupling trace]\label{prop:return-trace-moments}
Consider a faithful regenerative coupling obtained from an $m$-step
minorization $K_0^m(x,\cdot)\ge\varepsilon_{\min}\nu(\cdot)$ on a set $C$
with $\pi_0(C)>0$.  Let $\tau_{\rm c}$ be its coalescence time, and let
$T_0<T_1<\cdots$ be the simultaneous entries of the two split skeletons into
$C$, with a shared regeneration coin of success probability
$\varepsilon_{\rm c}\ge\varepsilon_{\min}$.  Suppose that for some $r>1$,
\begin{equation}
\label{eq:cycle-transforms}
\begin{aligned}
        B_0(r;x,y)&:=\Ebf_{x,y}^{0}r^{T_0}<\infty,\\
        \Ebf\!\left[r^{T_{j+1}-T_j}\mid
        \mathcal F_{T_j},\ \text{failure at }T_j\right]&\le B(r),\\
        a(r)&:=(1-\varepsilon_{\rm c})B(r)<1.
\end{aligned}
\end{equation}
Then
\begin{equation}
\label{eq:coupling-tail}
        \Ebf_{x,y}^{0}r^{\tau_{\rm c}}
        \le D_r(x,y):=\frac{r^mB_0(r;x,y)}{1-a(r)},
        \qquad
        \Pbf_{x,y}^{0}(\tau_{\rm c}>k)\le D_r(x,y)r^{-k}.
\end{equation}
If, for $p\ge1$ and $r_{\rm H}>1$,
\[
        M_{c,pr_{\rm H}}(x,y)
        :=\sup_{k\ge0}
        \{\Ebf_{x,y}^{0}c(X_k,Y_k)^{pr_{\rm H}}\}^{1/(pr_{\rm H})}<\infty,
\]
then with $\theta_{\rm H}=(r_{\rm H}-1)/(pr_{\rm H})$,
\begin{equation}
\label{eq:trace-moment}
        \{\Ebf_{x,y}^{0}(R_c^{0})^p\}^{1/p}
        \le M_{c,pr_{\rm H}}(x,y)
        \frac{D_r(x,y)^{\theta_{\rm H}}}{1-r^{-\theta_{\rm H}}}.
\end{equation}
\end{proposition}

\begin{proof}
Let $N$ count failed attempts before the first success.  Iterating the
conditional transform bound gives
\[
        \Ebf_{x,y}^{0}\{r^{T_j}\mathbf1(N\ge j)\}
        \le B_0(r;x,y)a(r)^j.
\]
On success at $T_N$ the two block endpoints agree, so $\tau_{\rm c}\le T_N+m$.
Summing over the successful attempt index proves the first part of
\eqref{eq:coupling-tail}, and Markov's inequality gives the tail.  Faithfulness
gives
$c(X_h,Y_h)=c(X_h,Y_h)\mathbf1(\tau_{\rm c}>h)$.  Minkowski and H\"older then
yield
\[
\begin{aligned}
        \{\Ebf_{x,y}^{0}(R_c^{0})^p\}^{1/p}
        &\le \sum_{h\ge0}
        \{\Ebf_{x,y}^{0}c(X_h,Y_h)^p
        \mathbf1(\tau_{\rm c}>h)\}^{1/p}\\
        &\le M_{c,pr_{\rm H}}(x,y)
        \sum_{h\ge0}\Pbf_{x,y}^{0}(\tau_{\rm c}>h)^{\theta_{\rm H}},
\end{aligned}
\]
and substitution of the geometric tail proves \eqref{eq:trace-moment}.
\end{proof}

Let $(\mathsf Z,d_{\mathsf Z})$ be Polish.  A statistic
$S_n:E^{n+1}\to\mathsf Z$ has coordinate moduli
$\ell_{n,0},\ldots,\ell_{n,n}$ if
\begin{equation}
\label{eq:coordinate-moduli}
        d_{\mathsf Z}\{S_n(x_0,\ldots,x_n),S_n(y_0,\ldots,y_n)\}
        \le \sum_{t=0}^{n}\ell_{n,t}c(x_t,y_t).
\end{equation}
For a structural alternative $K$, let
\[
        \mathfrak s_c(x;K,K_0)
        :=W_{1,c}\{K(x,\cdot),K_0(x,\cdot)\}.
\]
Given a measurable one-step coupling
$\Gamma_x^K\in\Gamma\{K(x,\cdot),K_0(x,\cdot)\}$, define
\begin{equation}
\label{eq:propagated-defects}
\begin{aligned}
        \Delta_{c,H}^{0,\Gamma}(x;K,K_0)
        &:=\int\mathcal U_{c,H}^{0}(u,v)\,\Gamma_x^K(du,dv),\\
        \overline\Delta_{c,H}^{0,\Gamma}(K,K_0)
        &:=\int\Delta_{c,H}^{0,\Gamma}(x;K,K_0)\,\pi_K(dx),
\end{aligned}
\end{equation}
and similarly $\Delta_c^{0,\Gamma}$ and
$\overline\Delta_c^{0,\Gamma}$ with the infinite trace.  When the infimum is
taken over measurable one-step coupling kernels, write
\[
        \overline\Delta_c^{0}(K,K_0)
        :=\inf_{\Gamma}\overline\Delta_c^{0,\Gamma}(K,K_0).
\]
The initial-law term is
\begin{equation}
\label{eq:initial-term}
        \mathfrak I_{n,c}^{0}(\mu,\mu_0;S_n)
        :=\inf_{\gamma_0\in\Gamma(\mu,\mu_0)}
        \int\sum_{t=0}^{n}\ell_{n,t}g_{c,t}^{0}(u,v)\,\gamma_0(du,dv).
\end{equation}

\begin{theorem}[Trace perturbation of path statistics]
\label{thm:trace-perturbation}
Let the reference dynamics admit a $c$-trace-admissible coupling and let
$S_n$ satisfy \eqref{eq:coordinate-moduli}.

\emph{(i) Local comparison.}  Suppose the two comparison laws admit a
joint coupling with a shared prefix
$\Xi=X_{0:r}=Y_{0:r}$.  Conditional on $\Xi=\xi$, let
$\gamma_\xi(du,dv)$ couple the two conditional time-$(r+1)$ laws, and let both
futures thereafter evolve under the reference coupling for $K_0$.  If
$\mu_r$ is the law of the shared prefix, then
\begin{equation}
\label{eq:local-trace-bound}
\begin{aligned}
        W_{1,d_{\mathsf Z}}
        \{\Law(S_n^{(1)}),\Law(S_n^{(2)})\}
        \le
        \int \mu_r(d\xi)\int\sum_{h=0}^{n-r-1}
        \ell_{n,r+1+h}g_{c,h}^{0}(u,v)\,\gamma_\xi(du,dv).
\end{aligned}
\end{equation}

\emph{(ii) Structural comparison.}  For arbitrary initial laws and any
measurable one-step coupling kernel $\Gamma^K$,
\begin{equation}
\label{eq:structural-trace-bound}
\begin{aligned}
        &W_{1,d_{\mathsf Z}}
        \{\Law_{P_{\mu,K}}(S_n),\Law_{P_{\mu_0,K_0}}(S_n)\}\\
        &\quad\le
        \mathfrak I_{n,c}^{0}(\mu,\mu_0;S_n)
        +\sum_{j=0}^{n-1}\int\mu K^j(dx)
        \int\sum_{h=0}^{n-j-1}
        \ell_{n,j+1+h}g_{c,h}^{0}(u,v)\,\Gamma_x^K(du,dv).
\end{aligned}
\end{equation}
\end{theorem}

\begin{proof}
Any coupling of two path laws induces a coupling of the statistic laws, and
\eqref{eq:coordinate-moduli} gives
\begin{equation}
\label{eq:path-coupling-composition}
        W_{1,d_{\mathsf Z}}\{\Law(S_n(X)),\Law(S_n(Y))\}
        \le \sum_{t=0}^{n}\ell_{n,t}\Ebf c(X_t,Y_t).
\end{equation}
For the local comparison, draw the shared prefix $\Xi$, then draw the
time-$(r+1)$ pair from the conditional coupling $\gamma_\Xi$, and run the
reference coupling from that pair.  This construction has the prescribed path
marginals by compatibility of the conditional coupling.  Substitution in
\eqref{eq:path-coupling-composition}, followed by integration over the shared
prefix, proves \eqref{eq:local-trace-bound}.

For the structural comparison, let $Q_j$ be the path law using $K$ for the
first $j$ transitions and $K_0$ thereafter.  Couple $Q_{j+1}$ and $Q_j$ to
agree through time $j$; at their common state $x$, draw the next pair from
$\Gamma_x^K$ and propagate both paths with the reference coupling.  The $j$th
hybrid difference is bounded by the corresponding summand in
\eqref{eq:structural-trace-bound}.  Summing the hybrid telescope and then
coupling the two initial laws through the reference dynamics gives the result.
Universally measurable $\delta$-optimal one-step coupling kernels may replace
exact measurable optimizers, after which $\delta\downarrow0$.
\end{proof}

For later use, define the occupation and transition empirical measures by
\begin{equation}
\label{eq:empirical-measures}
        L_n^X:=\frac1n\sum_{t=0}^{n-1}\delta_{X_t},
        \qquad
        \widehat\Gamma_n^X:=\frac1n\sum_{t=0}^{n-1}
        \delta_{(X_t,X_{t+1})},
\end{equation}
with product cost
$c_2\{(x,x'),(y,y')\}=c(x,y)+c(x',y')$.
Under stationary initialization the population transition measure is
$F_K(dx,dy):=\pi_K(dx)K(x,dy)$.
In finite state space write $\widehat\pi_n(i)=L_n(\{i\})$ and
$\widehat F_n(i,j)=\widehat\Gamma_n(\{(i,j)\})$.

\begin{corollary}[Additive averages and empirical releases]\label{cor:additive-empirical-releases}
If
$S_n^\psi=n^{-1}\sum_{t=0}^{n-1}\psi(X_t)$ and
$\|\psi(x)-\psi(y)\|_1\le L_{\psi,c}c(x,y)$, then a local comparison with
a shared prefix and fixed post-transition pair $(j,j')$ satisfies
\begin{equation}
\label{eq:additive-local}
        W_1\{\Law(S_n^{\psi,j}),\Law(S_n^{\psi,j'})\}
        \le \frac{L_{\psi,c}}{n}
        \mathcal U_{c,n-r-1}^{0}(j,j').
\end{equation}
If the alternative chain starts from $\pi_K$, then
\begin{equation}
\label{eq:additive-structural}
\begin{aligned}
        &W_1\{\Law_{P_{\pi_K,K}}(S_n^\psi),
        \Law_{P_{\mu_0,K_0}}(S_n^\psi)\}\\
        &\quad\le
        \mathfrak I_{n,c}^{0}(\pi_K,\mu_0;S_n^\psi)
        +\frac{L_{\psi,c}}{n}\sum_{H=0}^{n-1}
        \overline\Delta_{c,H}^{0,\Gamma}(K,K_0)\\
        &\quad\le
        \mathfrak I_{n,c}^{0}(\pi_K,\mu_0;S_n^\psi)
        +L_{\psi,c}\overline\Delta_c^{0,\Gamma}(K,K_0).
\end{aligned}
\end{equation}
Moreover, under any path coupling,
\begin{equation}
\label{eq:empirical-lift}
\begin{aligned}
        W_{1,c}(L_n^X,L_n^Y)
        &\le \frac1n\sum_{t=0}^{n-1}c(X_t,Y_t),\\
        W_{1,c_2}(\widehat\Gamma_n^X,\widehat\Gamma_n^Y)
        &\le \frac1n\sum_{t=0}^{n-1}
        \{c(X_t,Y_t)+c(X_{t+1},Y_{t+1})\}.
\end{aligned}
\end{equation}
Thus Theorem~\ref{thm:trace-perturbation} applies to every finite-dimensional
Lipschitz functional of $L_n$ or $\widehat\Gamma_n$.
\end{corollary}

\subsection{Privacy amplification by Markov mixing}
\label{subsec:privacy-amplification}

The preceding theorem is pre-noise: it measures how strongly the protected
perturbation reaches the statistic.  The fixed-scale location--scale theorem
of Section~2 converts a pre-noise $W_1$ envelope $b$ into the total-variation
bound $C_qb/\sigma$ for $Y_n=S_n+\sigma Z$.  With the shared-prefix law
$\mu_r$ and conditional coupling $\gamma_\xi$ of
Theorem~\ref{thm:trace-perturbation}(i), define
\begin{equation}
\label{eq:privacy-envelopes}
\begin{aligned}
        b_{n,r}^{\rm loc}
        &:=\int\mu_r(d\xi)\int\sum_{h=0}^{n-r-1}\ell_{n,r+1+h}
        g_{c,h}^{0}(u,v)\,\gamma_\xi(du,dv),\\
        b_n^{\rm str}(K,K_0)
        &:=\mathfrak I_{n,c}^{0}(\mu,\mu_0;S_n)
        +\sum_{j=0}^{n-1}\int\mu K^j(dx)
        \int\sum_{h=0}^{n-j-1}\ell_{n,j+1+h}
        g_{c,h}^{0}(u,v)\,\Gamma_x^K(du,dv).
\end{aligned}
\end{equation}

\begin{theorem}[Privacy amplification by Markov mixing]
\label{thm:privacy-amplification}
Let $S_n:E^{n+1}\to\mathbb R^{m'}$ satisfy the hypotheses of
Theorem~\ref{thm:trace-perturbation}, let $q\in W^{1,1}(\mathbb R^{m'})$ have
smoothing constant $C_q$, and release $Y_n=S_n+\sigma Z$ with
$Z\sim q$ independent of the path.

\emph{(i) Local comparison.}
\begin{equation}
\label{eq:privacy-local}
        \TV\{\Law(Y_n^{(1)}),\Law(Y_n^{(2)})\}
        \le \frac{C_q}{\sigma}b_{n,r}^{\rm loc}.
\end{equation}
For an additive average, take $\ell_{n,t}=L_{\psi,c}/n$ for $t<n$ and
$\ell_{n,n}=0$.  Then
\begin{equation}
\label{eq:privacy-local-rate}
        b_{n,r}^{\rm loc}
        \le \frac{L_{\psi,c}}{n}
        \int\mu_r(d\xi)\int\mathcal U_{c,n-r-1}^{0}(u,v)\,\gamma_\xi(du,dv).
\end{equation}
At fixed privacy level, the sufficient scale is $O(n^{-1})$ whenever
$\int\mu_r(d\xi)\int\mathcal U_c^0(u,v)\,\gamma_\xi(du,dv)$ is bounded
uniformly over the horizons and local comparisons under consideration.  For
a fixed post-transition pair $(j,j')$, this integral equals
$\mathcal U_c^0(j,j')$.

\emph{(ii) Structural orbit.}
For every $K$ in a declared structural orbit,
\begin{equation}
\label{eq:privacy-structural}
        \TV\{\Law_{P_{\mu,K}}(Y_n),
        \Law_{P_{\mu_0,K_0}}(Y_n)\}
        \le \frac{C_q}{\sigma}b_n^{\rm str}(K,K_0).
\end{equation}
Under stationary alternative initialization and bounded total coordinate
modulus, the transition contribution is horizon-uniform whenever
$\overline\Delta_c^{0,\Gamma}(K,K_0)<\infty$.  For additive averages,
\eqref{eq:additive-structural} gives the bound.  Thus a persistent structural
defect is attenuated but generally does not vanish with $n$.

\emph{(iii) Explicit trace evaluations.}
If a compatible reference coupling satisfies
\[
        g_{c,h}^{0}(x,y)\le(1-\kappa_c)^h c(x,y),
        \qquad \kappa_c>0,
\]
then
\begin{equation}
\label{eq:curvature-evaluation}
        \mathcal U_c^{0}(x,y)\le \frac{c(x,y)}{\kappa_c},
        \qquad
        \overline\Delta_c^{0}(K,K_0)
        \le \frac{\overline\gamma_c(K,K_0)}{\kappa_c},
\end{equation}
where
$\overline\gamma_c(K,K_0)
=\int W_{1,c}\{K(x,\cdot),K_0(x,\cdot)\}\,\pi_K(dx)$.
The integrated trace in \eqref{eq:privacy-local-rate} is at most
$\kappa_c^{-1}\int\mu_r(d\xi)\int c(u,v)\,\gamma_\xi(du,dv)$.
If $E$ is finite and $K_0$ is irreducible and aperiodic, choose $m$ with
$\alpha_m:=\alpha(K_0^m)<1$.  Then \eqref{eq:finite-state-trace-bound} holds.
For the discrete cost and the row-TV orbit
$\sup_x\TV\{K(x,\cdot),K_0(x,\cdot)\}\le\eta$,
\begin{equation}
\label{eq:finite-state-structural-evaluation}
        \sup_K\overline\Delta_{c_{\rm disc}}^{0}(K,K_0)
        \le \frac{m\eta}{1-\alpha_m}.
\end{equation}
In every case, total-variation privacy at level $\tau$ follows from
$\sigma\ge C_qb/\tau$ with the corresponding pre-noise envelope $b$.
\end{theorem}

\begin{proof}
\emph{Step 1: local propagation.}
Theorem~\ref{thm:trace-perturbation} gives
$W_1\le b_{n,r}^{\rm loc}$ by averaging the conditional trace given the
shared prefix.

\emph{Step 2: reference-centered structural propagation.}
The hybrid telescope in Theorem~\ref{thm:trace-perturbation} introduces one
$K$-versus-$K_0$ transition at a time and then evolves both futures under
$K_0$.  Consequently, the orbit controls the injected one-step defects and
their insertion-state averages, while $K_0$ controls every propagated trace.
No regenerative construction uniform over the alternative kernels is used in
parts~(i)--(ii).

\emph{Step 3: local versus persistent perturbations.}
For additive averages, substitution of the common coordinate modulus
$L_{\psi,c}/n$ gives \eqref{eq:privacy-local-rate} and
\eqref{eq:additive-structural}.  A local perturbation is injected once and
forgotten.  A structural perturbation is injected at every hybrid step and is
therefore attenuated rather than removed.

\emph{Step 4: evaluation by mixing.}
Summing the geometric contraction profile gives
\eqref{eq:curvature-evaluation}.  In finite state space, maximal coupling of
the $m$-skeleton gives a geometric meeting time with persistence $\alpha_m$;
each pre-meeting block contributes at most $mc_{\max}$, which proves
\eqref{eq:finite-state-trace-bound}.  Under the discrete cost, a maximal
coupling of $K(x,\cdot)$ and $K_0(x,\cdot)$ mismatches with probability at
most $\eta$; integrating the reference trace gives
\eqref{eq:finite-state-structural-evaluation}.

\emph{Step 5: smoothing.}
The fixed-scale smoothing theorem of Section~2 converts each pre-noise
Wasserstein bound into \eqref{eq:privacy-local} or
\eqref{eq:privacy-structural} and yields the sufficient scales.
\end{proof}

\paragraph{Amplification factors.}
If the reference coupling is faithful and $c\le c_\star$, then
$R_{c,H}^{0}\le c_\star\{\tau_{\rm c}\wedge(H+1)\}$.  The reduction relative
to an unattenuated horizon is summarized by the meeting-time factor
\begin{equation}
\label{eq:meeting-factor}
        \mathsf A_H^{\rm meet}(x,y)
        :=\frac{H+1}{\Ebf_{x,y}^{0}
        \{\tau_{\rm c}\wedge(H+1)\}},
\end{equation}
which grows linearly when $\Ebf_{x,y}^{0}\tau_{\rm c}<\infty$.  Under
positive coarse Ricci curvature, the corresponding geometric trace-reduction
factor is
\begin{equation}
\label{eq:geometric-factor}
        \mathsf A_H^{\rm geom}
        :=\frac{(H+1)\kappa_c}
        {1-(1-\kappa_c)^{H+1}}.
\end{equation}
These factors express the same reduction principle but need not arise from the
same coupling.

\paragraph{Pre-mechanism versus post-mechanism amplification.}
Theorem~\ref{thm:privacy-amplification} acts on the data-generating process:
mixing reduces the separation of the statistic laws before the release scale
is chosen.  This differs from applying a mixing Markov operator to the output
of an already randomized mechanism, or from hiding intermediate states of a
contractive randomized algorithm
\cite{BalleBartheGaboardiGeumlek2019Mixing,
FeldmanMironovTalwarThakurta2018Iteration}.  The expectation-level trace is
naturally converted by smoothing into total variation.  Stronger
likelihood-ratio guarantees would require correspondingly stronger pathwise or
exponential control and a different smoothing analysis; they are not claimed
here.

\subsection{Orbit-uniform regeneration and exponent-level stability}
\label{subsec:orbit-regenerative-stability}

Theorems~\ref{thm:trace-perturbation}--\ref{thm:privacy-amplification}
propagate every discrepancy through the fixed reference dynamics.  Their
structural conclusion may therefore be uniform over an orbit even when no
regenerative construction is uniform over the alternative kernels: the orbit
controls the injected one-step defects, while $K_0$ controls their propagation.
The next result concerns probability objects generated by the alternatives
themselves---cycle laws, return--reward transforms, cumulants, finite-horizon
moment generating functions, and restricted Cram\'er exponents.  Only at this
level is a regenerative construction uniform over the orbit required.

The finite-state distinction is concrete.  If $K_0$ is irreducible and
aperiodic, choose $m$ such that
\[
        p_\star:=\min_{x,y}K_0^m(x,y)>0.
\]
For the row-TV neighborhood
$\sup_x\TV\{K(x,\cdot),K_0(x,\cdot)\}\le\eta$, a transition-by-transition
hybrid argument gives
\[
        \sup_x\TV\{K^m(x,\cdot),K_0^m(x,\cdot)\}\le m\eta.
\]
Hence, when $\eta\le p_\star/(2m)$,
$K^m(x,y)\ge p_\star/2$ for every $x,y$, so the whole neighborhood has one
skeleton order and one global minorization.  The number of blocks to regeneration
is then geometric.  Together with bounded per-step costs, this gives a common
exponential cycle moment for a sufficiently small positive exponent.

First-moment transport of the cycle law controls cycle averages.  To compare
boundary operators on $L^2(\nu_\star)$ we use a stronger sufficient condition:
the marked-block couplings keep the same terminal draw and control the
cycle distance in square mean.  The two-state calculation below shows how
averaging out a shared endpoint can change the return--reward curvature.

\paragraph{Common regeneration and half-open cycles.}
Fix a structural orbit $\mathcal O_\eta(K_0)$.  Assume that there are
$m\ge1$, a measurable set $C_{\rm reg}$, a probability $\nu_\star$ supported on $C_{\rm reg}$,
constants $\varepsilon_\star>0$, $0<\bar\lambda_V<1$, $b_V<\infty$,
and a measurable $V\ge1$, all independent of
$K\in\mathcal O_\eta(K_0)$, such that
\begin{equation}
\label{eq:common-regeneration}
\begin{aligned}
 K^m(x,\cdot)&\ge \varepsilon_\star\nu_\star(\cdot),&&x\in C_{\rm reg},\\
 K^mV&\le \bar\lambda_VV+b_V\mathbf1_{C_{\rm reg}}.
\end{aligned}
\end{equation}
For a chain started at regeneration, let $\tau_0=0$ and let
$\tau_1<\tau_2<\cdots$ be the ends of successive successful split blocks.
Cycle $j$ has length $\ell_{K,j}:=\tau_{j+1}-\tau_j$ and marked path
$\mathcal C_j:=(\ell_{K,j};X_{\tau_j},\ldots,X_{\tau_{j+1}})$.
Write $\ell_K:=\ell_{K,0}$ for the first cycle length.
On general state spaces the geometric drift in \eqref{eq:common-regeneration}
alone does not control the exponential of the accumulated $V$-cost.  For
some $a_0>0$ assume
\begin{equation}
\label{eq:cycle-exponential-moment}
 \sup_{K\in\mathcal O_\eta(K_0)}
 \Ebf_{\nu_\star,K}
 \exp\left[a_0\left\{\ell_K+
 \sum_{t=0}^{\ell_K}V(X_t)\right\}\right]<\infty.
\end{equation}
A sufficient multiplicative drift condition of the type studied in
\cite{KontoyiannisMeyn2005} is the following.  Write $D$ for the indicator
of regeneration at the end of a split block.  If a common $U\ge1$ satisfies
$\nu_\star U<\infty$ and, for every $x,K$,
\[
 \Ebf_{K,x}\!\left[
 e^{a_0\sum_{t=0}^{m-1}(1+V(X_t))}
 \big\{(1-D)U(X_m)+D e^{a_0V(X_m)}\big\}\right]\le U(x),
\]
then iteration up to the first successful block bounds the expectation
in \eqref{eq:cycle-exponential-moment} by $\nu_\star U$.

A marked half-open cycle is
$\mathcal C=(\ell;X_0,\ldots,X_\ell)$, with body
$X_0,\ldots,X_{\ell-1}$ and terminal transition
$(X_{\ell-1},X_\ell)$.  Fix $x_\star\in E$, let $E_\partial=E\cup\{\partial\}$ and put
\begin{equation}
\label{eq:boundary-state-cost}
\begin{aligned}
 \bar c_V(x,y)&:=c(x,y)+|V(x)-V(y)|,&&x,y\in E,\\
 \bar c_V(x,\partial)&=\bar c_V(\partial,x)
 :=1+V(x)+c(x,x_\star),\\
 \bar c_V(\partial,\partial)&:=0.
\end{aligned}
\end{equation}
Pad the body by $X_t^\partial=X_t$ for $t<\ell$ and
$X_t^\partial=\partial$ for $t\ge\ell$.  For $s\ge1$, define
\begin{equation}
\label{eq:cycle-metric}
\begin{aligned}
 d_{s,V}^{\rm cyc}(\mathcal C,\mathcal C')
 :={}&|\ell-\ell'|
 +\sum_{t\ge0}s^t\bar c_V(X_t^\partial,X_t^{\prime\partial})\\
 &+\bar c_V(X_{\ell-1},X'_{\ell'-1})
 +\bar c_V(X_\ell,X'_{\ell'}).
\end{aligned}
\end{equation}
The half-open convention prevents double counting of occupation rewards.  The
last two coordinates in \eqref{eq:cycle-metric} control the reward on the
terminal transition through its departure and arrival states.

Let $\mathcal F$ be a class of state observables with $|f|\le V$ and
$|f(x)-f(y)|\le L_{\mathcal F}\bar c_V(x,y)$.  Let $\mathcal G$ be a class of
transition observables with $|g(x,y)|\le V(x)+V(y)$ and
\[
 |g(x,y)-g(x',y')|
 \le L_{\mathcal G}\{\bar c_V(x,x')+\bar c_V(y,y')\}.
\]
The corresponding half-open rewards are
\begin{equation}
\label{eq:cycle-rewards}
 R_f(\mathcal C):=\sum_{t=0}^{\ell-1}f(X_t),
 \qquad
 R_g^{(2)}(\mathcal C):=\sum_{t=0}^{\ell-1}g(X_t,X_{t+1}).
\end{equation}
They are Lipschitz for $d_{s,V}^{\rm cyc}$: matched body coordinates are paid
by the weighted sum, unmatched coordinates by the padding state, and the
terminal transition by the last two terms of \eqref{eq:cycle-metric}.  Integrating
the $m$-step drift inequality against $\pi_K$ gives the common bound
\begin{equation}
\label{eq:common-Vbar-ch}
 \overline V:=\sup_{K\in\mathcal O_\eta(K_0)}\pi_KV
 \le \frac{b_V}{1-\bar\lambda_V},
 \qquad
 c_h:=2(1+\overline V).
\end{equation}
For a state or transition observable $h$, write
$\widetilde R_{K,h,j}:=R_h(\mathcal C_j)-\ell_{K,j}\Pi_Kh$
for its centered cycle reward, where $(R_h,\Pi_Kh)$ denotes
$(R_f,\pi_K f)$ for state rewards and $(R_g^{(2)},F_Kg)$ for transition rewards.
Then
\begin{equation}
\label{eq:cycle-reward-envelope}
 |\widetilde R_{K,h,j}|\le c_hH_{{\rm cyc},j},
 \qquad
 H_{{\rm cyc},j}:=\ell_{K,j}+\sum_{t=\tau_j}^{\tau_{j+1}}V(X_t).
\end{equation}
The same constant bounds an incomplete centered path fragment by its
corresponding cycle-cost envelope.

\paragraph{The primitive square-mean marked-block condition.}
For a block-start state $x$, put
$p_x=\varepsilon_\star\mathbf1_{C_{\rm reg}}(x)$.  Conditional on a common Bernoulli
variable $D$ with $\Pbf(D=1)=p_x$, couple the marked $K$- and $K_0$-blocks.
On $D=1$, both blocks are conditioned to end at the same prescribed
$y\in C_{\rm reg}$; on $D=0$, they use their respective residual block laws.  Write a
block as $B=(x_1,\ldots,x_m)$, with $x_0=x$ and endpoint $e(B)=x_m$.  For
$u=s^m$, let
\begin{equation}
\label{eq:immediate-block-cost}
\begin{aligned}
 \kappa_{s,V}^{0}(B,B')
 &:=\sum_{i=1}^{m-1}s^i\bar c_V(x_i,x_i'),\\
 \kappa_{s,V}^{1}(B,B')
 &:=\kappa_{s,V}^{0}(B,B')
   +\bar c_V(x_{m-1},x'_{m-1}).
\end{aligned}
\end{equation}
The second line pays the departure-state component of the successful terminal
transition; the common endpoint has zero arrival-state cost.

Write $\mathsf Q_{K,z}^{y}$ for the law of a cycle started from $z$ under $K$
conditional on its terminal draw $y$, and put
$\mathsf Q_K^y=\int\mathsf Q_{K,z}^y\,\nu_\star(dz)$.
Subscript $0$ denotes $K_0$.  The reference continuation potential is
\begin{equation}
\label{eq:reference-L2-continuation}
 \mathcal U_{\partial,2,s}^{y}(z,z')
 :=W_{2,d_{s,V}^{\rm cyc}}(\mathsf Q_{0,z}^{y},\mathsf Q_{0,z'}^{y}).
\end{equation}
If $\Gamma_x^y(K,K_0)$ is the class of common-coin block couplings above, set
\begin{equation}
\label{eq:primitive-B2-defect}
\begin{aligned}
 A_{s,V}^{y}(D,B,B')
 &:={\kappa}_{s,V}^{D}(B,B')
 +u\mathbf1_{\{D=0\}}
 \mathcal U_{\partial,2,s}^{y}\{e(B),e(B')\},\\
 \mathfrak d_{\partial,2,s}(x;K,K_0)^2
 &:=\int_{C_{\rm reg}}\inf_{\gamma\in\Gamma_x^y(K,K_0)}
 \Ebf_\gamma A_{s,V}^{y}(D,B,B')^2\,\nu_\star(dy).
\end{aligned}
\end{equation}
The checkable second-order assumption is
\begin{assumption}[Square-mean marked-block condition]
\label{ass:square-mean-marked-block}
For some $1<s<s_\star:=e^{a_0/2}$,
\begin{equation}
\label{eq:B2}
 \sup_{K\in\mathcal O_\eta(K_0)}
 \mathfrak d_{\partial,2,s}(x;K,K_0)
 \le \delta_{\rm blk,2}(\eta)H_2(x),
 \qquad H_2(x)\le\kappa_2V(x),
 \qquad \delta_{\rm blk,2}(\eta)\downarrow0.
\end{equation}
\end{assumption}
On the finite-state row-TV
neighborhood above, \eqref{eq:B2} holds with $H_2\equiv1$ and
$\delta_{\rm blk,2}(\eta)\le C_{\rm fs}\sqrt{\eta}$.

\begin{proof}[Proof of the finite-state assertion]
Fix a block start $x$.  For $H\in\{K,K_0\}$ write $P_H$ for the law of
$(X_1,\ldots,X_m)$ from $x$, $p_H(z)=H^m(x,z)$ for its endpoint law, and
$P_H^z$ for its bridge to $z$ whenever $p_H(z)>0$.
Couple the two paths from $x$ and let $G_j$ denote agreement through step $j$.
While they agree at $u$, assign mass $K(u,v)\wedge K_0(u,v)$ to each diagonal
pair $(v,v)$ and couple the residual masses.  After the first disagreement
the paths may evolve independently.  For the joint history $\mathcal F_j$,
\[
 \Pbf(G_{j+1}\mid\mathcal F_j)
 =\mathbf1_{G_j}\sum_v [K(X_j,v)\wedge K_0(X_j,v)]
 \ge (1-\eta)\mathbf1_{G_j}.
\]
Taking expectations and iterating from $\Pbf(G_0)=1$ gives
$\Pbf(G_m)\ge(1-\eta)^m$.  For any block event $A$, the indicators
$\mathbf1_A(B)$ and $\mathbf1_A(B')$ agree on $G_m$.  Hence
\[
 \delta_x:=\TV(P_K,P_{K_0})
 \le \Pbf(G_m^c)\le 1-(1-\eta)^m\le m\eta.
\]

To use this bound in \eqref{eq:primitive-B2-defect}, the coupled blocks must
share the regeneration mark.  By the data-processing inequality
\eqref{eq:tv-data-processing} applied to the endpoint map,
$\TV(p_K,p_{K_0})\le\delta_x$.  Thus for $\eta\le p_\star/(2m)$, both
endpoint laws assign at least $p_\star/2$ to each state.  The first line of
\eqref{eq:common-regeneration} holds on $C_{\rm reg}=E$ with $\nu_\star$
uniform on $E$ and $\varepsilon_\star=|E|p_\star/2\le1/2$.
For kernel $H$, assign the common mass to a mark $D=1$ and the remainder
to $D=0$ by giving the mark and endpoint $Z$ the joint law
\[
 \Pbf_{H,x}(D=1,Z=z)=\varepsilon_\star\nu_\star(z),\qquad
 \Pbf_{H,x}(D=0,Z=z)=p_H(z)-\varepsilon_\star\nu_\star(z).
\]
Summing over $D$ recovers $p_H(z)$, and summing the first identity over $z$
gives $\Pbf_{H,x}(D=1)=\varepsilon_\star$ for both kernels.
Hence, we can use a single Bernoulli coin to couple the two marked blocks.
Draw the eventual success endpoint $Y\sim\nu_\star$ in advance, independently
of the coins and failed blocks.  On success the two endpoints equal $Y$.
On failure their respective laws are
$r_H(z)=[p_H(z)-\varepsilon_\star\nu_\star(z)]/(1-\varepsilon_\star)$.
In either case, filling the block given $Z=z$ with $P_H^z$ recovers the
prescribed block law after averaging over the mark and endpoint.

Fix $Y=y$.  On success, maximally couple the bridges to $y$.  On failure,
maximally couple the residual endpoints and, if they agree at $z$, maximally
couple the bridges to $z$.  For unequal endpoints draw the bridges
independently.  Each maximal coupling on these finite sets is obtained by
placing the common mass at each atom on the diagonal.  For any event $F$
with $P(F)\ge Q(F)>0$ and any $A\subseteq F$,
$P(A\mid F)-Q(A\mid F)\le [P(A)-Q(A)]/P(F)$.
Taking the supremum over $A$, and interchanging $P,Q$ in the opposite case,
gives $\TV(P_K^z,P_{K_0}^z)\le\delta_x/[p_K(z)\vee p_{K_0}(z)]
\le\delta_x/p_\star$.  The resulting $\gamma_x^y\in\Gamma_x^y(K,K_0)$
therefore satisfies
\[
 \begin{aligned}
 \Pbf_{\gamma_x^y}(B\ne B')
 &\le (1-\varepsilon_\star)\TV(r_K,r_{K_0})
      +\sup_z\TV(P_K^z,P_{K_0}^z)\\
 &\le \TV(p_K,p_{K_0})+\delta_x/p_\star
 \le m(1+p_\star^{-1})\eta.
 \end{aligned}
\]

It remains to bound the cost on disagreement.  The independent split coins
give $T=\ell/m$ a geometric law on $\{1,2,\ldots\}$, independently of $Y$.
Couple two reference continuations from $z,z'$ to share $T$ and $Y=y$,
drawing each path conditionally on those values.  Put
$M=\max_{a,b\in E}\bar c_V(a,b)$.  Since the lengths and terminal states
agree, \eqref{eq:cycle-metric} gives
$d_{s,V}^{\rm cyc}\le M(1+\sum_{j=0}^{mT-1}s^j)$.
Choose $1<s<e^{a_0/2}$ sufficiently close to one that
$(1-\varepsilon_\star)s^{2m}<1$.
Then
\[
 \Ebf s^{2mT}=
 \frac{\varepsilon_\star s^{2m}}{1-(1-\varepsilon_\star)s^{2m}}<\infty ,
\]
so $U_s:=\sup_{z,z',y}\mathcal U_{\partial,2,s}^y(z,z')<\infty$ by
\eqref{eq:reference-L2-continuation}.  Also
$\mathcal U_{\partial,2,s}^y(z,z)=0$.  Equations
\eqref{eq:immediate-block-cost}--\eqref{eq:primitive-B2-defect} now give
$A_{s,V}^y\le C_s\mathbf1_{\{B\ne B'\}}$, where
$C_s=M(1+\sum_{i=1}^{m-1}s^i)+s^mU_s$.  Squaring and integrating the
disagreement bound in \eqref{eq:primitive-B2-defect} yields
\[
 \sup_{K\in\mathcal O_\eta(K_0)}\sup_{x\in E}
 \mathfrak d_{\partial,2,s}(x;K,K_0)
 \le C_s\sqrt{m(1+p_\star^{-1})}\,\sqrt{\eta}.
 \qedhere
\]
\end{proof}


\begin{lemma}[Averaged square-cycle potential]
\label{lem:averaged-cycle-potential}
Let $Y_j=X_{jm}$ be the skeleton state after the $j$th marked block and let
$T_K$ be the number of blocks in a cycle.  Put
\begin{equation}
\label{eq:square-cycle-potential}
 M_{2,\nu_\star}(u_2):=\sup_{K\in\mathcal O_\eta(K_0)}
 \left\{\Ebf_{K,\nu_\star}
 \left(\sum_{j=0}^{T_K-1}u_2^jV(Y_j)\right)^2\right\}^{1/2}.
\end{equation}
If $\epsilon:=a_0-2\log u_2/m>0$, then
\begin{equation}
\label{eq:averaged-cycle-potential-bound}
 M_{2,\nu_\star}(u_2)^2
 \le\left\{\frac{2}{e\epsilon}\right\}^2
 \sup_{K\in\mathcal O_\eta(K_0)}\Ebf_{\nu_\star,K}e^{a_0H_{\rm cyc}}<\infty.
\end{equation}
\end{lemma}

\begin{proof}
Since $\ell_K=mT_K$, for $j<T_K$,
$u_2^j\le e^{(\log u_2/m)\ell_K}$, while
$\sum_{j<T_K}V(Y_j)\le H_{\rm cyc}$.  The inequality
$x^2\le\{2/(e\epsilon)\}^2e^{\epsilon x}$ for $x\ge0$, together with
$\ell_K\le H_{\rm cyc}$, proves \eqref{eq:averaged-cycle-potential-bound}.
\end{proof}

\begin{assumption}[Measurable primitive block couplings]
\label{ass:measurable-primitive-couplings}
For each $K\in\mathcal O_\eta(K_0)$ and each $\epsilon>0$, the infima in the
primitive endpoint-bridge and common-coin block costs admit jointly measurable
$(1+\epsilon)$-optimal probability kernels in the block-start state, terminal
draw, and continuation states.  This condition is automatic in finite state
space; on Polish spaces it follows, for example, from measurable selection for
continuous transport costs \cite[Cor.~5.22]{Villani2009OptimalTransport}.
\end{assumption}

\begin{proposition}[Fixed-start cycle and boundary-operator stability]
\label{prop:cycle-and-boundary-stability}
Assume \eqref{eq:common-regeneration}--\eqref{eq:cycle-exponential-moment},
Assumption~\ref{ass:square-mean-marked-block}, and
Assumption~\ref{ass:measurable-primitive-couplings}.  Let $u=s^m<u_2$ with
$2\log u_2/m<a_0$, and put
\begin{equation}
\label{eq:endpoint-modulus}
 \widetilde\omega_{\partial,2}^{\rm av}(\eta)
 :=\frac{\kappa_2M_{2,\nu_\star}(u_2)}{1-u/u_2}
 \delta_{\rm blk,2}(\eta).
\end{equation}
For every $\epsilon>0$ there is a probability kernel
$(x,y)\mapsto\Gamma_{x,y}$ coupling $\mathsf Q_{K,x}^y$ and
$\mathsf Q_{0,x}^y$ such that
\begin{equation}
\label{eq:fixed-start-cycle-bound}
 \int\!\!\int
 \Ebf_{\Gamma_{x,y}}
 \{d_{s,V}^{\rm cyc}(\mathcal C,\mathcal C')^2\}
 \,\nu_\star(dx)\nu_\star(dy)
 \le(1+\epsilon)^2
 \{\widetilde\omega_{\partial,2}^{\rm av}(\eta)\}^2.
\end{equation}
Consequently,
\begin{equation}
\label{eq:endpoint-synchronous-cycle-bound}
 \left[\int
 W_{2,d_{s,V}^{\rm cyc}}^2(\mathsf Q_K^y,\mathsf Q_0^y)
 \,\nu_\star(dy)\right]^{1/2}
 \le\widetilde\omega_{\partial,2}^{\rm av}(\eta).
\end{equation}
If $L_h$ is the cycle-reward Lipschitz constant and
$\Pi_Kh$ denotes $\pi_Kh$ or $F_Kh$, then
\begin{equation}
\label{eq:cycle-center-stability}
 |\Pi_Kh-\Pi_0h|
 \le\frac{L_h+c_h}{m}\widetilde\omega_{\partial,2}^{\rm av}(\eta).
\end{equation}
Let $\mathcal M_{K,h}$ be the boundary operator in \eqref{eq:boundary-operator}.
For every $\gamma\in(0,1)$ there are $b_\gamma>0$ and
$C_{{\rm op},\gamma}<\infty$ such that, for all complex $\lambda,\theta$
with $|\lambda|,|\theta|\le b_\gamma$,
\begin{equation}
\label{eq:operator-stability}
 \sup_h\|
 \mathcal M_{K,h}(\lambda,\theta)-\mathcal M_{0,h}(\lambda,\theta)
 \|_{\rm HS}
 \le C_{{\rm op},\gamma}
 \{\widetilde\omega_{\partial,2}^{\rm av}(\eta)\}^{\gamma}.
\end{equation}
\end{proposition}

\begin{proof}
At a fixed start $x$, run the marked-block telescope with the same terminal
draw $y$ for both cycles, composing the measurable primitive couplings by the
Ionescu--Tulcea theorem.  Let $L_j$ be the distance between the two adjacent
hybrid cycles in the $j$th replacement, with $L_j=0$ on $\{T_K\le j\}$.
On $\{T_K>j\}$ the shared prefix consists of $j$ failed $K$-blocks.
Conditional on this prefix, the eventual regeneration endpoint has law
$\nu_\star$.  Thus we may apply \eqref{eq:primitive-B2-defect}--\eqref{eq:B2}
at $Y_j$, averaging over that endpoint.  Writing $\Ebf_{x,y}$ for expectation
under the adjacent-hybrid coupling with start $x$ and terminal draw $y$, we obtain
\[
 \left[\int \Ebf_{x,y}(L_j^2)\,\nu_\star(dy)\right]^{1/2}
 \le
 (1+\epsilon)\kappa_2\delta_{\rm blk,2}(\eta)
 \left[\Ebf_{K,x}\{\mathbf1_{\{T_K>j\}}u^{2j}V(Y_j)^2\}\right]^{1/2}.
\]
Pathwise,
\[
 \mathbf1_{\{T_K>j\}}u^jV(Y_j)
 \le (u/u_2)^j\sum_{k<T_K}u_2^kV(Y_k).
\]
Minkowski's inequality, summation of the geometric series, squaring, and
integration against $\nu_\star(dx)$ give
\eqref{eq:fixed-start-cycle-bound}.  Integrating the common start $x$ first
gives \eqref{eq:endpoint-synchronous-cycle-bound}; integrating both $x$ and
$y$ also gives first-moment transport of the complete cycle laws.

Kac's formula gives
$\Pi_Kh=\Ebf_{\nu_\star,K}R_h/\Ebf_{\nu_\star,K}\ell$.  Since $R_h$ and
$\ell$ are Lipschitz for $d_{1,V}^{\rm cyc}$, with constants $L_h$ and $1$,
respectively, the preceding coupling and $\Ebf_{\nu_\star,K}\ell\ge m$ yield
\eqref{eq:cycle-center-stability}.

For the operator bound, disintegrate a cycle from $x$ by its terminal draw
$y$ and write
\[
 m_{K,h}(x,y)
 :=\int e^{\lambda \widetilde R_{K,h}(\mathcal C)-\theta\ell(\mathcal C)}
       \mathsf Q_{K,x}^y(d\mathcal C).
\]
For $(\mathcal C,\mathcal C')\sim\Gamma_{x,y}$, the exact centering gives
\[
 \widetilde R_{K,h}(\mathcal C)-\widetilde R_{0,h}(\mathcal C')
 =R_h(\mathcal C)-R_h(\mathcal C')
  -\Pi_Kh(\ell-\ell')-\ell'(\Pi_Kh-\Pi_0h).
\]
Let $a=\lambda \widetilde R_{K,h}(\mathcal C)-\theta\ell$ and
$a'=\lambda \widetilde R_{0,h}(\mathcal C')-\theta\ell'$.  Take
$0<b_\gamma<a_0(1-\gamma)/[2(c_h+1)]$.  For complex
$|\lambda|,|\theta|\le b_\gamma$, the last identity gives
\[
 |a-a'|\le C d_{s,V}^{\rm cyc}(\mathcal C,\mathcal C')
       +b_\gamma\ell'|\Pi_Kh-\Pi_0h|,\qquad
 \Re a\le b_\gamma(c_h+1)H_{\rm cyc}(\mathcal C),
\]
with the same real-part bound for $a'$.  Take norms under
$\nu_\star(dx)\nu_\star(dy)\Gamma_{x,y}$.
By \eqref{eq:fixed-start-cycle-bound} and \eqref{eq:cycle-center-stability},
$\|a-a'\|_2\le C(1+\epsilon)\widetilde\omega_{\partial,2}^{\rm av}(\eta)$.
Put $U=e^{\Re a}+e^{\Re a'}$.  The bound
$|e^a-e^{a'}|\le U\min\{1,|a-a'|\}$ follows by integration along the
line segment and the triangle inequality.  Conditional Jensen and H\"older give
\[
 \|m_{K,h}-m_{0,h}\|_{L^2(\nu_\star\otimes\nu_\star)}
 \le\|e^a-e^{a'}\|_2
 \le\|a-a'\|_2^\gamma\,\|U\|_{2/(1-\gamma)} .
\]
The last norm is uniformly bounded by \eqref{eq:cycle-exponential-moment}
and the choice of $b_\gamma$.  The kernel norm on the left is the
Hilbert--Schmidt norm; letting $\epsilon\downarrow0$ proves
\eqref{eq:operator-stability}.
\end{proof}

The same coupling also controls the scalar return--reward transforms
$\Phi_{K,h}(\lambda,\theta)=\Ebf_{\nu_\star,K}e^{\lambda R_h-\theta\ell}$.
Write $w_h=1$ for state rewards and $w_h=2$ for transition rewards.  For
$0<b<a_0$, $0<\beta<1-b/a_0$, and integers $p,q\ge0$ with $p+q\le2$,
\[
 \sup_{\substack{K,h,\ w_h|\lambda|+|\theta|\le b}}
 \bigl|\partial_\lambda^p\partial_\theta^q
 (\Phi_{K,h}-\Phi_{0,h})(\lambda,\theta)\bigr|
 \le C_{b,p,q,\beta}\{\widetilde\omega_{\partial,2}^{\rm av}(\eta)\}^{\beta}.
\]
Indeed, mix \eqref{eq:fixed-start-cycle-bound} over both endpoints and write
$D=d_{1,V}^{\rm cyc}(\mathcal C,\mathcal C')$.  Then
$\Ebf D\le(1+\epsilon)\widetilde\omega_{\partial,2}^{\rm av}(\eta)$.
Choose $b<b_1<(1-\beta)a_0$.  Since $R_h$ and $\ell$ are Lipschitz,
the difference of the derivative integrands
$R_h^p(-\ell)^qe^{\lambda R_h-\theta\ell}$ is bounded by
$C(1\wedge D)(e^{b_1H_{\rm cyc}}+e^{b_1H'_{\rm cyc}})$.
H\"older's inequality with exponents $1/\beta,1/(1-\beta)$,
\eqref{eq:cycle-exponential-moment}, and $\epsilon\downarrow0$ give the bound.

\paragraph{Boundary operators and exact cycle centering.}
For the centered cycle rewards in \eqref{eq:cycle-reward-envelope}, Kac's
formula gives
\begin{equation}
\label{eq:cycle-centered-rewards}
 \Ebf_{\nu_\star,K}R_h(\mathcal C_j)
 =\Pi_Kh\,\Ebf_{\nu_\star,K}\ell_{K,j},
 \qquad \Ebf_{\nu_\star,K}\widetilde R_{K,h,j}=0.
\end{equation}
We omit $K,h$ or the cycle index when they are fixed.  Centering each
summand by $\Pi_Kh$ decomposes the centered path sum into complete-cycle rewards
and two incomplete fragments.  Because the successful block is bridged to
the terminal regeneration draw, adjacent marked-cycle rewards may share that
boundary variable.  The sequence is stationary and one-dependent.  For $m=1$
a state reward uses only the path before the terminal draw and is independent
of that draw.

On $L^2(\nu_\star)$ define
\begin{equation}
\label{eq:boundary-operator}
 \{\mathcal M_{K,h}(\lambda,\theta)\varphi\}(x)
 :=\Ebf_{K,x}\left[e^{\lambda \widetilde R_{K,h,0}-\theta\ell_{K,0}}
 \varphi(X_{\tau_1})\right].
\end{equation}
When its spectral radius is denoted by
$\mathfrak r_{K,h}(\lambda,\theta)$, the normalized cumulant is the critical
root
\begin{equation}
\label{eq:cumulant-root}
 \mathfrak r_{K,h}\{\lambda,\Lambda_{K,h}(\lambda)\}=1.
\end{equation}
This is the regenerative boundary-operator counterpart of the
Markov-additive cumulant construction of Ney and Nummelin
\cite{NeyNummelin1987a,NeyNummelin1987b}.
For perturbation of isolated spectrum, expansions of dominant Fourier
eigenvalues, and regularity of invariant laws, see
\cite{KellerLiverani1999,HervePene2010,FerreHerveLedoux2013}, respectively.
Here a coupling of marked blocks bounds the Hilbert--Schmidt perturbation
of the boundary operator uniformly over the kernel orbit.

\begin{example}[Boundary dependence for a two-state transition flow]
\label{ex:two-state-boundary-operator}
Let $E=\{1,2\}$, fix $a\in(0,1)$, put
$\nu_\star=a\delta_1+(1-a)\delta_2$, and take the full split
$K(x,\cdot)=\nu_\star(\cdot)$.  The chain is an i.i.d.
$\nu_\star$-sequence, every epoch is post-regeneration, and
$\ell_j\equiv1$.  Write $B_j=X_j$ and consider the $(1,1)$ coordinate of the
empirical transition flow.  For
$h(x,x')=\mathbf1\{x=1,x'=1\}$, the centered cycle reward is
\[
        \widetilde R_j=h(B_j,B_{j+1})-a^2.
\]
The dynamics have no temporal dependence, but $\widetilde R_j$ and $\widetilde R_{j+1}$ share
$B_{j+1}$.  Consequently,
\[
 \Ebf(\widetilde R_0\widetilde R_1)=a^3(1-a),
 \qquad
 \Ebf \widetilde R_0^2=a^2(1-a^2),
\]
and
\begin{equation}
\label{eq:two-state-long-run-variance}
 n\operatorname{Var}\{\widehat F_n(1,1)\}
 =a^2(1-a^2)+2\left(1-\frac1n\right)a^3(1-a)
 \longrightarrow a^2(1-a)(1+3a).
\end{equation}

The scalar return--reward root solves
$\Ebf e^{\lambda \widetilde R_0-\theta}=1$ and is
\[
 \theta_{\rm sc}(\lambda)
 =\log\{a^2e^\lambda+1-a^2\}-\lambda a^2,
 \qquad
 \theta_{\rm sc}''(0)=a^2(1-a^2).
\]
It therefore understates the long-run variance by the factor
$(1+3a)/(1+a)$, and a corresponding standard-deviation scale by the square
root of that factor.  At $a=1/2$, the true variance is $5/16$, whereas the
scalar curvature is $3/16$.  Thus a Gaussian or quadratic concentration
approximation based on the scalar transform is anti-conservative.

The boundary operator is the $2\times2$ matrix
\[
 \mathcal M_h(\lambda,\theta)
 =e^{-\theta-\lambda a^2}A(\lambda),
 \qquad
 A(\lambda)=
 \begin{pmatrix}
 ae^\lambda&1-a\\[2pt]
 a&1-a
 \end{pmatrix}.
\]
Its determinant is $a(1-a)(e^\lambda-1)$, so the matrix is rank one at the
origin and full rank for every sufficiently small nonzero $\lambda$.  The
cross-difference
\[
 h(1,1)-h(2,1)-h(1,2)+h(2,2)=1
\]
rules out additive separation of the two boundary coordinates.  If
$\varrho(\lambda)$ is the Perron root of $A(\lambda)$, then
\[
 \Lambda(\lambda)=\log\varrho(\lambda)-\lambda a^2,
 \qquad
 \Ebf e^{\lambda\sum_{t=0}^{n-1}h(X_t,X_{t+1})}
 =\nu_\star^\top A(\lambda)^n\mathbf1.
\]
Hence $\Lambda$ is the exact limiting cumulant and
$\Lambda''(0)=a^2(1-a)(1+3a)$, agreeing with
\eqref{eq:two-state-long-run-variance}.

The answer depends on the split.  For the same kernel choose
$\nu_\star=\delta_1$ and $\varepsilon_\star=a$.  The cycles between
successive visits to state $1$ are i.i.d., with
$\ell\sim\operatorname{Geom}(a)$ on $\{1,2,\ldots\}$ and
$R_h=\mathbf1_{\{\ell=1\}}$.  The scalar root
$\Ebf e^{\lambda(R_h-a^2\ell)-\theta\ell}=1$ now has curvature
\[
 \frac{\Ebf(R_h-a^2\ell)^2}{\Ebf\ell}
 =a\{a-2a^3+a^2(2-a)\}=a^2(1-a)(1+3a).
\]
Likewise, on the small finite-state orbit above, $K^m(x,z)\ge p_\star/2$
for every $x,z$, so a fixed state $z$ gives the common minorization
$(p_\star/2)\delta_z$.  Even under the full split, a state observable
depends only on $B_j$ and thus has independent cycle rewards.
\end{example}

\begin{equation}
\label{eq:centered-path-sums}
\begin{aligned}
 S_{n,K}(f)&:=\sum_{t=0}^{n-1}\{f(X_t)-\pi_Kf\},\\
 S_{n,K}(g)&:=\sum_{t=0}^{n-1}\{g(X_t,X_{t+1})-F_Kg\}.
\end{aligned}
\end{equation}

\paragraph{Renewal notation.}
Write
\[
 u_n(x):=\Ebf_{K,x}e^{\lambda S_{n,K}(h)},
 \quad
 b_n(x):=\Ebf_{K,x}[e^{\lambda S_{n,K}(h)};\ell>n],
 \quad
 \mathcal A_s\varphi(x):=\Ebf_{K,x}[e^{\lambda \widetilde R_{K,h,0}}\varphi(X_{\tau_1});\ell=s].
\]
Conditioning on the first complete cycle gives the exact renewal equation
\begin{equation}
\label{eq:operator-renewal}
 u_n=b_n+\sum_{s=1}^{n}\mathcal A_su_{n-s},
 \qquad u_0=b_0=1.
\end{equation}  Moreover, $\mathcal M_{K,h}(\lambda,\theta)=\sum_se^{-\theta s}\mathcal A_s$.
Put $a_\lambda:=|\lambda|c_h$ and
\[
 M(\gamma):=\sup_{K\in\mathcal O_\eta(K_0)}\Ebf_{\nu_\star,K}e^{\gamma H_{\rm cyc}},
\]
which is finite for $\gamma<a_0$ by \eqref{eq:cycle-exponential-moment}.  Recall that $|\widetilde R_{K,h}|\le c_h H_{\rm cyc}$,
$\ell\le H_{\rm cyc}$, and $|S_{n,K}(h)|\le c_h H_{\rm cyc}$ on $\{\ell>n\}$.

\paragraph{Split-chain convention.}
The following properties of the split chain are used repeatedly.  Label the block starts
$jm$, let $D_j$ be the coin of block $j$, and put
$\mathcal G_j:=\sigma(X_0,\dots,X_{jm},D_0,\dots,D_j)$.  In the construction:
\begin{itemize}
\item $\Pbf(D_j=1\mid X_0,\dots,X_{jm},D_0,\dots,D_{j-1})=p_{X_{jm}}$, with
$p_x=\varepsilon_\star\mathbf 1_{C_{\rm reg}}(x)$;
\item on $\{D_j=1\}$, the endpoint $X_{(j+1)m}$ has conditional law $\nu_\star$ given
$\mathcal G_j$, and the block interior is drawn from the bridge given its two
endpoints;
\item on $\{D_j=0\}$, the block follows the residual kernel.
\end{itemize}
With $J:=\min\{j:D_j=1\}$ one has $\ell=(J+1)m$ and $X_{\tau_1}=X_{(J+1)m}$.

\begin{lemma}[Split-chain convention]
\label{lem:split-chain-convention}
For every $K\in\mathcal O_\eta(K_0)$ the following hold.
\begin{enumerate}[label=(\roman*),leftmargin=2em]
\item $\nu_\star(C_{\rm reg})=1$, and $\Pbf_{K,x}(\ell=m)=\varepsilon_\star$ for
$x\in C_{\rm reg}$.
\item For every $x\in E$, under $\Pbf_{K,x}$ the draw $X_{\tau_1}$ has law
$\nu_\star$ and is independent of $\ell$.
\item For $\nu_\star\otimes\nu_\star$-a.e.\ $(x,y)$, $\mathsf Q^y_{K,x}(\ell=m)=\varepsilon_\star$,
and $B^y_{K,x}:=\mathsf Q^y_{K,x}(\cdot\mid\ell=m)$ is the law of the one-block bridge
from $x$ to $y$.  Under $\Pbf_{\nu_\star,K}(\cdot\mid\ell=m)$ the pair
$(X_0,X_{\tau_1})$ has law $\nu_\star\otimes\nu_\star$.  Hence, for measurable $F\ge0$,
\begin{equation}\label{eq:bridgeavg}
 \int\!\!\int B^y_{K,x}(F)\,\nu_\star(dx)\,\nu_\star(dy)
 =\Ebf_{\nu_\star,K}[F\mid\ell=m]\le\varepsilon_\star^{-1}\Ebf_{\nu_\star,K}F .
\end{equation}
\item For complex $\theta$ with $\operatorname{Re}\theta>-a_0/2$,
$\mathcal M_{K,h}(0,\theta)=g_{K,\theta}\otimes\nu_\star$ with
$g_{K,\theta}(x):=\Ebf_{K,x}e^{-\theta\ell}$.  Put
$f_K(\theta):=\nu_\star(g_{K,\theta})=\Ebf_{\nu_\star,K}e^{-\theta\ell}$.
The spectrum is
$\{f_K(\theta)\}$ if $\dim L^2(\nu_\star)=1$ and $\{0,f_K(\theta)\}$
otherwise.  When $f_K(\theta)\ne0$, it is an algebraically simple
eigenvalue with eigenvector $g_{K,\theta}$.
\end{enumerate}
\end{lemma}

\begin{proof}
(i) The first claim is the standing assumption that $\nu_\star$ is supported on
$C_{\rm reg}$.  For $x\in C_{\rm reg}$, $\{\ell=m\}=\{D_0=1\}$ has probability
$p_x=\varepsilon_\star$.

(ii) We have $\{J=j\}=\{D_0=\dots=D_{j-1}=0,\ D_j=1\}\in\mathcal G_j$.  On
$\{D_j=1\}$, $X_{(j+1)m}$ has conditional law $\nu_\star$ given $\mathcal G_j$.
Therefore
\[
 \Pbf_{K,x}\bigl(\ell=(j+1)m,\ X_{\tau_1}\in A\bigr)
 =\Ebf_{K,x}\bigl[\mathbf 1\{J=j\}\,\nu_\star(A)\bigr]
 =\Pbf_{K,x}\bigl(\ell=(j+1)m\bigr)\,\nu_\star(A).
\]

(iii) By (ii), $\Pbf_{K,x}(\ell=m\mid X_{\tau_1}=y)=\Pbf_{K,x}(\ell=m)$ for
$\nu_\star$-a.e.\ $y$.  By (i) this equals $\varepsilon_\star$ for $x\in C_{\rm reg}$.  On
$\{\ell=m\}=\{D_0=1\}$ the cycle is the first block, whose interior is drawn
from the bridge given $(X_0,X_m)$.

Integrating (ii) against $\nu_\star(dx)$ shows that under $\Pbf_{\nu_\star,K}$ the draw
$X_{\tau_1}$ has law $\nu_\star$ and is independent of $(X_0,\ell)$.  By (i), $X_0$
still has law $\nu_\star$ given $\{\ell=m\}$.  The inequality in \eqref{eq:bridgeavg}
is $\Pbf_{\nu_\star,K}(\ell=m)=\varepsilon_\star$.

(iv) At $\lambda=0$, (ii) gives
$\mathcal M_{K,h}(0,\theta)\varphi(x)=\Ebf_{K,x}[e^{-\theta\ell}\varphi(X_{\tau_1})]
=g_{K,\theta}(x)\,\nu_\star(\varphi)$.  Write $A=g_{K,\theta}\otimes\nu_\star$
and $f=f_K(\theta)$.  In dimension one $A=fI$.  In higher dimension
$A^2=fA$ and $A$ vanishes on the nontrivial mean-zero subspace.
If $f\ne0$, $A/f$ is the rank-one spectral projection at $f$, since
$A g_{K,\theta}=f g_{K,\theta}$.
\end{proof}

By Lemma~\ref{lem:split-chain-convention}(ii),
$\mathcal A_s\varphi(x)=\int\nu_\star(dy)\,a_s(x,y)\varphi(y)$, where
\[
 a_s(x,y):=\int\mathsf Q^y_{K,x}(d\mathcal C)\,e^{\lambda \widetilde R_{K,h}(\mathcal C)}
 \mathbf 1\{\ell(\mathcal C)=s\}.
\]
By Lemma~\ref{lem:split-chain-convention}(iii),
$a_m(x,y)=\varepsilon_\star B^y_{K,x}(e^{\lambda \widetilde R_{K,h}})$ for
$\nu_\star\otimes\nu_\star$-a.e.\ $(x,y)$.

\begin{lemma}[Critical root on a common window]
\label{lem:critical-root-common-window}
Fix $K\in\mathcal O_\eta(K_0)$ and $h$ in the declared classes, and write
$\mathfrak r(\lambda,\theta):=r\{\mathcal M_{K,h}(\lambda,\theta)\}$ for the spectral
radius on $L^2(\nu_\star)$.
\begin{enumerate}[label=(\roman*),leftmargin=2em]
\item Let $\lambda$ be real with $2a_\lambda<a_0$, and put
$\bar\ell_K:=\Ebf_{\nu_\star,K}\ell$.  On $[0,\infty)$ the map
$\theta\mapsto\mathfrak r(\lambda,\theta)$ is continuous and strictly
decreasing, and
\[
 \mathfrak r(\lambda,0)\ge1,
 \qquad
 e^{-\theta\bar\ell_K}\le\mathfrak r(\lambda,\theta)\le e^{-m\theta}M(2a_\lambda)^{1/2}.
\]
Hence the equation $\mathfrak r(\lambda,\theta)=1$ has a unique root
$\theta=\Lambda_{K,h}(\lambda)\ge0$.  Moreover
$\Lambda_{K,h}(\lambda)\le(2m)^{-1}\log M(2a_\lambda)$ and $\Lambda_{K,h}(0)=0$.
\item Fix $\lambda_{\rm an}>0$ with $4\lambda_{\rm an}c_h<a_0$, and
$\rho_0\in(0,a_0/8]$.  Put
\[
 L_1:=\sup_K\Ebf_{\nu_\star,K}[\ell e^{\rho_0\ell}],\qquad
 L_2:=\sup_K\Ebf_{\nu_\star,K}[\ell^2e^{\rho_0\ell}],\qquad
 G:=\sup_K\bigl(\Ebf_{\nu_\star,K}e^{2\rho_0\ell}\bigr)^{1/2},
\]
\[
 C_2:=c_h\sup_K\bigl(\Ebf_{\nu_\star,K}H_{\rm cyc}^2e^{2\lambda_{\rm an}c_h H_{\rm cyc}+2\rho_0\ell}\bigr)^{1/2},
 \qquad R:=6(1+6G),
\]
\[
 \rho:=\min\Bigl\{\frac{\rho_0}{2},\ \frac1{4L_1},\ \frac m{L_2}\Bigr\},
 \qquad
 \lambda_2:=\min\Bigl\{\lambda_{\rm an},\ \frac1{C_2R^2},\ \frac{m\rho}{12C_2G}\Bigr\}.
\]
Let $\lambda,\theta$ be complex with $|\lambda|<\lambda_2$ and
$|\theta|\le2\rho$.  Then:
\begin{itemize}
\item the spectrum of $\mathcal M_{K,h}(\lambda,\theta)$ lies in
$D(0,\frac16)\cup D(f_K(\theta),\frac16)$;
\item its part in the second disk is one algebraically simple eigenvalue
$\mathfrak r_\sharp(\lambda,\theta)$;
\item $\mathfrak r_\sharp$ is analytic in $(\lambda,\theta)$ and satisfies
$|\mathfrak r_\sharp(\lambda,\theta)-f_K(\theta)|\le6C_2G|\lambda|$;
\item for real $(\lambda,\theta)$, $\mathfrak r_\sharp(\lambda,\theta)=\mathfrak r(\lambda,\theta)$.
\end{itemize}
\item In the setting of (ii), $\lambda\mapsto\Lambda_{K,h}(\lambda)$ extends to
an analytic function on $\{|\lambda|<\lambda_2\}$ with $|\Lambda_{K,h}|<\rho$.
Consequently $\Lambda_{K,h}'(0)=0$, and for real $|\lambda|\le\lambda_2/2$,
\[
 0\le\Lambda_{K,h}(\lambda)\le\frac{2\rho}{\lambda_2^2}\,\lambda^2,
 \qquad
 |\Lambda_{K,h}'''(\lambda)|\le\frac{48\rho}{\lambda_2^3}.
\]
\end{enumerate}
The constants depend only on $m$, $c_h$, $a_0$ and the averaged moments in
\eqref{eq:cycle-exponential-moment}.  No smallness of $\eta$ is used.
\end{lemma}

\begin{proof}
In (i) write $\mathcal M=\mathcal M(\theta)$ for $\mathcal M_{K,h}(\lambda,\theta)$.

(i) \emph{Lower bounds.}  For $n\ge1$, the strong Markov property at the
regeneration times and Lemma~\ref{lem:split-chain-convention}(ii) give
\[
 \mathcal M_{K,h}(\lambda,\theta)^n1(x)
 =\Ebf_{K,x}\exp\Bigl\{\sum_{i=1}^n(\lambda \widetilde R_i-\theta\ell_i)\Bigr\}
\]
over the first $n$ cycles.  Under $\Pbf_{\nu_\star,K}$ every cycle starts from
$\nu_\star$, so $\Ebf \widetilde R_i=\Ebf_{\nu_\star,K}\widetilde R_{K,h}=0$ by Kac's formula and
$\Ebf\ell_i=\bar\ell_K$.  Jensen's inequality gives
$\langle1,\mathcal M^n1\rangle_{\nu_\star}\ge e^{-n\theta\bar\ell_K}$.  Since
$\|1\|_{L^2(\nu_\star)}=1$, we get $\|\mathcal M^n\|\ge e^{-n\theta\bar\ell_K}$, and
Gelfand's formula gives $\mathfrak r(\lambda,\theta)\ge e^{-\theta\bar\ell_K}$.
At $\theta=0$ this is $\mathfrak r(\lambda,0)\ge1$.

\emph{Upper bound.}  Jensen's inequality for the conditional expectation given
the endpoints, together with $\ell\ge m$, gives
\[
 \mathfrak r\le\|\mathcal M\|_{\rm HS}\le(\Ebf_{\nu_\star,K}e^{2\lambda \widetilde R-2\theta\ell})^{1/2}
 \le e^{-m\theta}M(2a_\lambda)^{1/2}.
\]

\emph{Monotonicity.}  For $\theta<\theta'$ the kernels
$\mathfrak m_\theta(x,y):=\int\mathsf Q^y_{K,x}(d\mathcal C)e^{\lambda \widetilde R_{K,h}-\theta\ell}$
satisfy $0\le\mathfrak m_{\theta'}\le e^{-m(\theta'-\theta)}\mathfrak m_\theta$.  Hence
$|\mathcal M(\theta')^n\varphi|\le e^{-nm(\theta'-\theta)}\mathcal M(\theta)^n|\varphi|$, and
$\mathfrak r(\lambda,\theta')\le e^{-m(\theta'-\theta)}\mathfrak r(\lambda,\theta)
<\mathfrak r(\lambda,\theta)$.  The same argument applies on any interval where
$\mathcal M$ is Hilbert--Schmidt.

\emph{Continuity.}  The map $\theta\mapsto\mathcal M(\lambda,\theta)$ is continuous in
Hilbert--Schmidt norm by dominated convergence, and the spectral radius is
continuous at compact operators \cite{Newburgh1951}.

\emph{Conclusion.}  The intermediate value theorem and strict monotonicity give
the unique root.  It is nonnegative because $\mathfrak r(\lambda,0)\ge1$, and
the upper bound at $\theta=\Lambda$ gives $\Lambda\le(2m)^{-1}\log M(2a_\lambda)$.  At
$\lambda=0$, Lemma~\ref{lem:split-chain-convention}(iv) gives $\mathfrak r(0,\theta)=f_K(\theta)$,
and $f_K(0)=1$.

(ii) Put $A_0:=\mathcal M_{K,h}(0,\theta)=g\otimes\nu_\star$, with $g:=g_{K,\theta}$ and
$f:=f_K(\theta)$ (Lemma~\ref{lem:split-chain-convention}(iv)), and $\mathcal E:=\mathcal M_{K,h}(\lambda,\theta)-A_0$.

\emph{Bounds on the pieces.}
\begin{itemize}
\item Since $|e^{-\theta\ell}|\le e^{\rho_0\ell}$, we have $\|g\|\le G$.
\item We have $|f-1|\le|\theta|L_1\le\frac12$, so $|f|\ge\frac12$.
\item Since $|(e^{\lambda \widetilde R}-1)e^{-\theta\ell}|\le|\lambda|c_h H_{\rm cyc} e^{\lambda_{\rm an}c_h H_{\rm cyc}+\rho_0\ell}$,
Jensen's inequality gives $\varepsilon:=\|\mathcal E\|\le\|\mathcal E\|_{\rm HS}\le C_2|\lambda|<R^{-2}$.
\end{itemize}

\emph{Resolvent of $A_0$.}  For $z\notin\{0,f\}$,
$(z-A_0)^{-1}=z^{-1}\{I+(z-f)^{-1}g\otimes\nu_\star\}$, so
\[
 \|(z-A_0)^{-1}\|\le|z|^{-1}\bigl(1+G|z-f|^{-1}\bigr).
\]
This is at most $R$ when $|z|\ge\frac16$ and $|z-f|\ge\frac16$.  On
$\Gamma:=\{|z-f|=\frac16\}$ we have $|z|\ge\frac13$, and the bound is at most
$R/2$.

\emph{Splitting.}  For $z$ outside both disks, $\varepsilon R<1$, so
$z-\mathcal M=(z-A_0)\{I-(z-A_0)^{-1}\mathcal E\}$ is invertible.

\emph{Simplicity.}  On $\Gamma$ the second resolvent identity gives
$\|(z-\mathcal M)^{-1}-(z-A_0)^{-1}\|\le(R/2)^2\varepsilon/(1-\varepsilon R/2)\le R^2\varepsilon/2$.
Hence the Riesz projections $P,P_0$ over $\Gamma$ satisfy
$\|P-P_0\|\le R^2\varepsilon/12<1$.  Now $P_0=f^{-1}g\otimes\nu_\star$ has rank one.
If $u\in\operatorname{ran}P$ and $P_0u=0$, then $\|u\|=\|(P-P_0)u\|<\|u\|$ unless
$u=0$.  So $P_0$ is injective on $\operatorname{ran}P$, and symmetrically;
hence $\operatorname{rank}P=1$.

\emph{Location.}  The eigenvalue $z=\mathfrak r_\sharp$ satisfies
$z=\nu_\star((I-\mathcal E/z)^{-1}g)$.  The rank-one reduction gives
$z-\mathcal M=z\{(I-\mathcal E/z)-(g/z)\otimes\nu_\star\}$, and the rank-one factor is singular
exactly when this identity holds.  Since $|z|\ge\frac13$ and
$\varepsilon/|z|\le\frac12$,
\[
 |\mathfrak r_\sharp-f|=|\nu_\star(((I-\mathcal E/z)^{-1}-I)g)|\le2G\varepsilon/|z|\le6G\varepsilon .
\]

\emph{Analyticity.}  $\mathcal M_{K,h}(\lambda,\theta)$ is analytic in
Hilbert--Schmidt norm on the polydisk.  The only spectral point in
$\{|z|\ge\frac16\}$ is $\mathfrak r_\sharp$, and it lies within
$6G\varepsilon\le\frac1{36}$ of $f_K(\theta)$.  Since $f_K$ is continuous,
near any point $(\lambda^\circ,\theta^\circ)$ the fixed circle
$\{|z-f_K(\theta^\circ)|=\frac16\}$ lies in the resolvent set and encloses
$\mathfrak r_\sharp$.  So the Riesz projection over that circle, and
$\mathfrak r_\sharp=\operatorname{tr}(\mathcal M P)$, are analytic there.

\emph{Real points.}  $\mathcal M$ is positive, so $r(\mathcal M)\in\sigma(\mathcal M)$
\cite[Prop.~V.4.1]{Schaefer1974}.  The rest of the spectrum lies in
$D(0,\frac16)$, while $|\mathfrak r_\sharp|\ge\frac13$.  Hence
$\mathfrak r_\sharp=r(\mathcal M)$.

(iii) \emph{The zero.}  For $|\lambda|<\lambda_2$, the function
$F_\lambda(\theta):=\mathfrak r_\sharp(\lambda,\theta)-1$ is analytic on
$\{|\theta|<2\rho\}$.  On $\{|\theta|=\rho\}$, Taylor's formula with
$\bar\ell_K\ge m$ and $\rho\le m/L_2$ gives
$|f_K(\theta)-1|\ge\bar\ell_K\rho-L_2\rho^2/2\ge m\rho/2$.  On the same circle,
by (ii),
\[
 |F_\lambda(\theta)-(f_K(\theta)-1)|\le6C_2G|\lambda|<m\rho/2 .
\]
In $\{|\theta|<\rho\}$ the function $f_K-1$ has exactly one zero, the simple
zero $\theta=0$, because $|f_K(\theta)-1|\ge m|\theta|/2$ there.  By Rouch\'e's
theorem $F_\lambda$ has exactly one zero $\theta(\lambda)$ in $\{|\theta|<\rho\}$.
The formula
$\theta(\lambda)=(2\pi i)^{-1}\oint_{|\theta|=\rho}\theta\,\partial_\theta F_\lambda/F_\lambda\,d\theta$
shows that $\theta(\lambda)$ is analytic.

\emph{Identification.}  Let $\lambda$ be real.  The kernels are real, so
$F_\lambda(\bar\theta)=\overline{F_\lambda(\theta)}$, and uniqueness makes
$\theta(\lambda)$ real.  By (ii), $\mathfrak r(\lambda,\theta(\lambda))=1$.
Strict monotonicity on $(-2\rho,\infty)$ together with
$\mathfrak r(\lambda,0)\ge1$ excludes $\theta(\lambda)<0$.  So
$\theta(\lambda)=\Lambda_{K,h}(\lambda)$ by uniqueness in (i).

\emph{Bounds.}  Since $\Lambda_{K,h}(0)=0$ and $\Lambda_{K,h}\ge0$ on the real
line, $\Lambda_{K,h}'(0)=0$.  Cauchy's estimates for the analytic extension,
which is bounded by $\rho$ on $\{|\lambda|<\lambda_2\}$, give Taylor
coefficients $|c_k|\le\rho\lambda_2^{-k}$, with $c_0=c_1=0$.  For
$|\lambda|\le\lambda_2/2$, summing the series gives the quadratic bound.
Cauchy's derivative estimate on the disk centered at $\lambda$ with radius
$r<\lambda_2/2$ gives $|\Lambda'''_{K,h}(\lambda)|\le 3!\rho/r^3$.
Letting $r\uparrow\lambda_2/2$ gives the stated constant.
\end{proof}

\noindent From now on fix real $\lambda$ with $2a_\lambda<a_0$ and put
$\Lambda:=\Lambda_{K,h}(\lambda)\ge0$ (Lemma~\ref{lem:critical-root-common-window}(i)).  Put
$\tilde a_s:=e^{-\Lambda s}a_s$ and
$\tilde{\mathcal A}_s:=e^{-\Lambda s}\mathcal A_s$.  Let
$\mathcal M:=\mathcal M_{K,h}(\lambda,\Lambda)=\sum_s\tilde{\mathcal A}_s$, with kernel
$\mathfrak m:=\sum_s\tilde a_s$, so that
$\mathfrak m(x,y)=\int\mathsf Q^y_{K,x}(d\mathcal C)e^{\lambda \widetilde R_{K,h}-\Lambda\ell}$.
The renewal operators are
\[
 \mathcal R_0:=I,
 \qquad
 \mathcal R_t:=\sum_{s=1}^{t}\tilde{\mathcal A}_s\mathcal R_{t-s}
 =\sum_{k\ge1}\bigl(\tilde{\mathcal A}^{*k}\bigr)_t\quad(t\ge1),
\]
where $(\tilde{\mathcal A}^{*k})_t$ is the sum of
$\tilde{\mathcal A}_{s_1}\cdots\tilde{\mathcal A}_{s_k}$ over
$s_1+\dots+s_k=t$.  All kernels are nonnegative, so adjoints and compositions
are defined by Tonelli's theorem.

\begin{lemma}[Perron pair and renewal contraction]
\label{lem:renewal-contraction}
Let $2a_\lambda<a_0$.
\begin{enumerate}[label=(\roman*),leftmargin=2em]
\item There are measurable $\psi,\tilde\psi:E\to(0,\infty)$ in $L^2(\nu_\star)$ with
$\int\psi\,d\nu_\star=\int\tilde\psi\,d\nu_\star=1$, such that $\mathcal M\psi=\psi$ and
$\mathcal M^*\tilde\psi=\tilde\psi$ hold $\nu_\star$-a.e.
\item For $p\in[1,\infty)$ put
$\|f\|_{p,*}:=\bigl(\int|f|^p\psi^{1-p}\tilde\psi\,d\nu_\star\bigr)^{1/p}$, and put
$\|f\|_{\infty,*}:=\|f/\psi\|_{L^\infty(\nu_\star)}$.  Then for every $t\ge0$ and
$p\in[1,\infty]$,
\[
 \|\mathcal R_tf\|_{p,*}\le\|f\|_{p,*}.
\]
\end{enumerate}
\end{lemma}

\begin{proof}
(i) Jensen's inequality for the conditional expectation given the endpoints,
together with $\Lambda\ge0$, gives
\[
 \|\mathfrak m\|_{L^2(\nu_\star\otimes\nu_\star)}^2\le\Ebf_{\nu_\star,K}e^{2\lambda \widetilde R_{K,h}-2\Lambda\ell}
 \le M(2a_\lambda)<\infty .
\]
So $\mathcal M$ is a positive Hilbert--Schmidt operator on $L^2(\nu_\star)$, and
$r(\mathcal M)=1$ by Lemma~\ref{lem:critical-root-common-window}(i).

\emph{Existence.}  Since $\mathcal M$ is positive, $r(\mathcal M)\in\sigma(\mathcal M)$
\cite[Prop.~V.4.1]{Schaefer1974}, so $\|(z-\mathcal M)^{-1}\|\to\infty$ as
$z\downarrow1$.  For $z>1$ the resolvent $\sum_{n\ge0}z^{-n-1}\mathcal M^n$ is
positive, so its norm is approached on nonnegative unit vectors.  Choose
$z_k\downarrow1$ and $f_k\ge0$ with $\|f_k\|=1$ and
$c_k:=\|(z_k-\mathcal M)^{-1}f_k\|\to\infty$, and put
$g_k:=c_k^{-1}(z_k-\mathcal M)^{-1}f_k\ge0$.  Then $\|g_k\|=1$ and
$z_kg_k-\mathcal M g_k=f_k/c_k\to0$.  By compactness, $\mathcal M g_k\to g$ along a
subsequence; hence $g_k\to g$, $g\ge0$, $\|g\|=1$ and $\mathcal M g=g$.  The same
argument applied to $\mathcal M^*$, which is positive and compact with
$r(\mathcal M^*)=1$, gives $\tilde g$.

\emph{Positivity.}  By Lemma~\ref{lem:split-chain-convention}(iii),
$\mathfrak m(x,y)\ge\varepsilon_\star e^{-m\Lambda}B^y_{K,x}(e^{\lambda \widetilde R_{K,h}})>0$
for a.e.\ $(x,y)$.  Hence $g(x)=\int\mathfrak m(x,y)g(y)\,\nu_\star(dy)>0$ for a.e.\
$x$, and likewise $\tilde g>0$ a.e.  Put $\psi:=g/\int g$ and
$\tilde\psi:=\tilde g/\int\tilde g$, and modify both on a null set.  Let $E_0$
be the set of full measure on which $\psi,\tilde\psi\in(0,\infty)$ and both
eigenvalue equations hold.

(ii) \emph{Forward tilt.}  For $x\in E_0$,
\[
 \tilde P(x;s,dy):=\psi(x)^{-1}\tilde a_s(x,y)\psi(y)\,\nu_\star(dy)
\]
is a probability measure on $m\mathbb N\times E$, because
$\sum_s\int\tilde a_s(x,y)\psi(y)\,\nu_\star(dy)=(\mathcal M\psi)(x)=\psi(x)$.  It charges
only $m\mathbb N\times E_0$.  Let $(Y_k,T_k)_{k\ge0}$ be the Markov renewal
process with $Y_0=x$ and $T_0=0$, in which $(T_k-T_{k-1},Y_k)$ has conditional
law $\tilde P(Y_{k-1};\cdot)$ given the past (Ionescu-Tulcea); write
$\tilde\Pbf_x,\tilde\Ebf_x$.  Induction on $k$ and Tonelli's theorem give, for
measurable $\varphi\ge0$,
\[
 \tilde\Ebf_x[\varphi(Y_k)\mathbf 1\{T_k=t\}]
 =\psi(x)^{-1}\bigl((\tilde{\mathcal A}^{*k})_t(\psi\varphi)\bigr)(x).
\]
Hence
\begin{equation}\label{eq:tilt}
 \mathcal R_t(\psi\varphi)=\psi\,\tilde U_t\varphi,
 \qquad
 \tilde U_t\varphi(x):=\tilde\Ebf_x\sum_{k\ge0}\varphi(Y_k)\mathbf 1\{T_k=t\}.
\end{equation}
Since $T_k-T_{k-1}\ge m\ge1$, at most one $k$ satisfies $T_k=t$, and therefore
$\tilde U_t1\le1$.

\emph{Backward tilt.}  For $y\in E_0$,
\[
 \tilde P^{\leftarrow}(y;s,dx):=\tilde\psi(y)^{-1}\tilde\psi(x)\tilde a_s(x,y)\,\nu_\star(dx)
\]
is a probability measure because $\mathcal M^*\tilde\psi=\tilde\psi$.  The same
argument, run for the reversed Markov renewal process, gives
$\mathcal R_t^*\tilde\psi\le\tilde\psi$.

\emph{Contraction.}  Let $\tilde\pi:=\psi\tilde\psi\,\nu_\star$, a finite measure
since $\psi,\tilde\psi\in L^2(\nu_\star)$.  By \eqref{eq:tilt} and Tonelli's
theorem, for measurable $A$,
\[
 \int\tilde U_t\mathbf 1_A\,d\tilde\pi
 =\int\tilde\psi\,\mathcal R_t(\psi\mathbf 1_A)\,d\nu_\star
 =\int(\mathcal R_t^*\tilde\psi)\,\psi\mathbf 1_A\,d\nu_\star\le\tilde\pi(A).
\]
So $\tilde U_t$ is sub-Markov and $\tilde\pi$-subinvariant.  For
$p\in[1,\infty)$, H\"older's inequality for the measure $\tilde U_t(x,\cdot)$,
whose mass is at most $1$, gives $|\tilde U_t\varphi|^p\le\tilde U_t|\varphi|^p$.
Hence $\int|\tilde U_t\varphi|^p\,d\tilde\pi\le\int|\varphi|^p\,d\tilde\pi$; the
case $p=\infty$ is $\tilde U_t1\le1$.  Finally
$\|f\|_{p,*}=\|f/\psi\|_{L^p(\tilde\pi)}$, and
$\mathcal R_tf=\psi\,\tilde U_t(f/\psi)$ by \eqref{eq:tilt} applied to $f^\pm$.
\end{proof}

\begin{lemma}[Moments of the Perron pair]
\label{lem:perron-pair-moments}
Let $4a_\lambda<a_0$ and $\chi_\lambda:=\varepsilon_\star e^{-m\Lambda}$.
\begin{enumerate}[label=(\alph*),leftmargin=2em]
\item $e^{m\Lambda}\le M(2a_\lambda)^{1/2}$; hence $\chi_\lambda\ge\varepsilon_\star M(2a_\lambda)^{-1/2}$.
\item $\|\psi\|_{L^2(\nu_\star)}\le M(4a_\lambda)^{1/2}$ and $\|\tilde\psi\|_{L^2(\nu_\star)}\le M(4a_\lambda)^{1/2}$.
\item For $\nu_\star$-a.e.\ $x$ and $y$,
\[
 \psi(x)\le M(4a_\lambda)^{1/2}\bigl\{\Ebf_{K,x}e^{2a_\lambda H_{\rm cyc}}\bigr\}^{1/2},
 \qquad
 \tilde\psi(y)\le M(4a_\lambda)^{1/2}\bigl\{\Ebf_{\nu_\star,K}[e^{2a_\lambda H_{\rm cyc}}\mid X_{\tau_1}=y]\bigr\}^{1/2}.
\]
Hence $\int\psi^q\,d\nu_\star$ and $\int\tilde\psi^q\,d\nu_\star$ are at most
$M(4a_\lambda)^{q/2}M(q a_\lambda)$ for $q\ge2$ with $qa_\lambda<a_0$.
\item For $q>0$ with $2qa_\lambda<a_0$,
\[
 \int\psi^{-q}\,d\nu_\star,\ \int\tilde\psi^{-q}\,d\nu_\star
 \ \le\ \chi_\lambda^{-q}\varepsilon_\star^{-1/2}M(2q a_\lambda)^{1/2}M(4a_\lambda)^{1/2}.
\]
\end{enumerate}
\end{lemma}

\begin{proof}
(a) This is the bound $\Lambda\le(2m)^{-1}\log M(2a_\lambda)$ of
Lemma~\ref{lem:critical-root-common-window}(i).

(b) By Cauchy--Schwarz with respect to the probability measure $\psi\,\nu_\star$,
\[
 \psi(x)=\int\mathfrak m(x,y)\psi(y)\,\nu_\star(dy)
 \le\Bigl\{\int\mathfrak m(x,y)^2\psi(y)\,\nu_\star(dy)\Bigr\}^{1/2}.
\]
Integrating, $\|\psi\|_2^2\le\int\mathfrak c(y)\psi(y)\,\nu_\star(dy)\le\|\mathfrak c\|_2\|\psi\|_2$,
where $\mathfrak c(y):=\int\mathfrak m(x,y)^2\,\nu_\star(dx)$.  Since
$0\le\mathfrak m(x,y)\le\mathsf Q^y_{K,x}(e^{a_\lambda H_{\rm cyc}})$, Jensen's inequality and Lemma~\ref{lem:split-chain-convention}(ii)
give $\mathfrak c(y)\le\Ebf_{\nu_\star,K}[e^{2a_\lambda H_{\rm cyc}}\mid X_{\tau_1}=y]$, and then
$\|\mathfrak c\|_2^2\le M(4a_\lambda)$.  For $\tilde\psi$, exchange rows and columns: the
row function $\mathfrak w(x):=\int\mathfrak m(x,y)^2\,\nu_\star(dy)$ satisfies
$\mathfrak w(x)\le\Ebf_{K,x}e^{2a_\lambda H_{\rm cyc}}$ and $\|\mathfrak w\|_2^2\le M(4a_\lambda)$.

(c) We have $\psi(x)\le\|\mathfrak m(x,\cdot)\|_2\|\psi\|_2=\mathfrak w(x)^{1/2}\|\psi\|_2$
and $\tilde\psi(y)\le\mathfrak c(y)^{1/2}\|\tilde\psi\|_2$.  For $q\ge2$,
Jensen's inequality gives
$(\Ebf_{K,x}e^{2a_\lambda H_{\rm cyc}})^{q/2}\le\Ebf_{K,x}e^{q a_\lambda H_{\rm cyc}}$, and similarly for
$\mathfrak c$.  Now integrate against $\nu_\star$, using that $X_0\sim\nu_\star$ and
$X_{\tau_1}\sim\nu_\star$ under $\Pbf_{\nu_\star,K}$.

(d) By Lemma~\ref{lem:split-chain-convention}(iii) and Jensen's inequality, applied once inside
$B^y_{K,x}$ and once with respect to the probability measure $\psi\,\nu_\star$,
\[
 \psi(x)\ge\chi_\lambda\int B^y_{K,x}(e^{\lambda \widetilde R_{K,h}})\psi(y)\,\nu_\star(dy)
 \ge\chi_\lambda\exp\Bigl\{-a_\lambda\int B^y_{K,x}(H_{\rm cyc})\psi(y)\,\nu_\star(dy)\Bigr\}.
\]
Raise this to the power $-q$ and apply Jensen's inequality twice more:
\[
 \psi(x)^{-q}\le\chi_\lambda^{-q}\int B^y_{K,x}(e^{q a_\lambda H_{\rm cyc}})\psi(y)\,\nu_\star(dy).
\]
Integrate in $x$ and apply Cauchy--Schwarz in $y$.  This gives
$\int\psi^{-q}\,d\nu_\star\le\chi_\lambda^{-q}\|\mathfrak b_q\|_2\|\psi\|_2$, where
$\mathfrak b_q(y):=\int B^y_{K,x}(e^{q a_\lambda H_{\rm cyc}})\,\nu_\star(dx)$.  By Jensen's
inequality and \eqref{eq:bridgeavg},
\[
 \|\mathfrak b_q\|_2^2\le\int\!\!\int B^y_{K,x}(e^{2q a_\lambda H_{\rm cyc}})\,\nu_\star(dx)\,\nu_\star(dy)
 \le\varepsilon_\star^{-1}M(2q a_\lambda).
\]
For $\tilde\psi$, start from
$\tilde\psi(y)=\int\tilde\psi(x)\mathfrak m(x,y)\,\nu_\star(dx)$ and exchange the
roles of $x$ and $y$.
\end{proof}

\begin{proposition}[Finite-horizon bound]
\label{prop:finite-horizon-renewal}
Assume the standing assumptions of this subsection, so that
Lemmas~\ref{lem:split-chain-convention} and
\ref{lem:critical-root-common-window}(i) apply.  Fix $\theta_1>0$ and
$\lambda_{\rm fh}>0$ with
\[
 12a_{\rm fh}<a_0,
 \qquad
 9(a_{\rm fh}+\theta_1)<a_0,
 \qquad
 a_{\rm fh}:=\lambda_{\rm fh}c_h.
\]
Let $K\in\mathcal O_\eta(K_0)$, let $h$ be in the declared classes, let
$\lambda$ be real with $|\lambda|\le\lambda_{\rm fh}$, and let $n\ge0$.  Put
$\beta(x):=\Ebf_{K,x}e^{a_\lambda H_{\rm cyc}+\theta_1\ell}$, where
$a_\lambda:=|\lambda|c_h$.
\begin{enumerate}[label=(\roman*),leftmargin=2em]
\item For every $p\in[1,\infty]$,
\[
 \|e^{-n\Lambda}u_n\|_{p,*}\le\frac{\|\beta\|_{p,*}}{1-e^{-\theta_1}} .
\]
\item With $\chi_{\rm fh}:=\varepsilon_\star M(2a_{\rm fh})^{-1/2}$,
\begin{equation}\label{eq:finite-n-mgf}
 \|u_n\|_{L^2(\nu_\star)}\le A_{\rm fh}e^{n\Lambda_{K,h}(\lambda)},
 \qquad\text{hence}\qquad
 \Ebf_{\nu_\star,K}e^{\lambda S_{n,K}(h)}\le A_{\rm fh}e^{n\Lambda_{K,h}(\lambda)} .
\end{equation}
Here $A_{\rm fh}:=(1-e^{-\theta_1})^{-1}W_{\rm fh}^{1/6}B_{\rm fh}^{1/9}$, where
\[
 W_{\rm fh}:=\bigl\{M(4a_{\rm fh})^4M(8a_{\rm fh})\bigr\}^{1/2}
 \bigl\{\chi_{\rm fh}^{-4}\varepsilon_\star^{-1/2}
 M(8a_{\rm fh})^{1/2}M(4a_{\rm fh})^{1/2}\bigr\}^{1/2},
\]
\[
 B_{\rm fh}:=M\bigl(9(a_{\rm fh}+\theta_1)\bigr)\cdot
 \chi_{\rm fh}^{-6}\varepsilon_\star^{-1/2}
 M(12a_{\rm fh})^{1/2}M(4a_{\rm fh})^{1/2}\cdot
 M(4a_{\rm fh})^{3/2}M(3a_{\rm fh}).
\]
\end{enumerate}
\end{proposition}

Corollary~\ref{cor:admissible-initial-laws} extends \eqref{eq:finite-n-mgf}
to admissible initial laws, including stationary starts.

\begin{proof}
\emph{Step 1 (renewal solution).}  Put $\tilde u_n:=e^{-n\Lambda}u_n$ and
$\tilde b_n:=e^{-n\Lambda}b_n$.  Multiplying \eqref{eq:operator-renewal} by $e^{-n\Lambda}$ gives
$\tilde u_n=\tilde b_n+\sum_{s=1}^n\tilde{\mathcal A}_s\tilde u_{n-s}$.  The
functions $\sum_{j=0}^n\mathcal R_{n-j}\tilde b_j$ satisfy the same recursion
with the same value $1$ at $n=0$, so induction on $n$ gives
$\tilde u_n=\sum_{j=0}^n\mathcal R_{n-j}\tilde b_j$.  All terms are
nonnegative.

\emph{Step 2 (forcing).}  On $\{\ell>j\}$ we have $|S_{j,K}(h)|\le c_h H_{\rm cyc}$,
and $\mathbf 1\{\ell>j\}\le e^{\theta_1(\ell-j)}$.  Since $\Lambda\ge0$, this gives
$0\le\tilde b_j\le b_j\le e^{-\theta_1j}\beta$.

\emph{Step 3 (weighted bound).}  By Minkowski's inequality in
$L^p(\psi^{1-p}\tilde\psi\,\nu_\star)$ and Lemma~\ref{lem:renewal-contraction}(ii),
\[
 \|\tilde u_n\|_{p,*}\le\sum_{j\ge0}\|\tilde b_j\|_{p,*}
 \le\sum_{j\ge0}e^{-\theta_1j}\|\beta\|_{p,*},
\]
which is (i).  Lemma~\ref{lem:renewal-contraction} applies because $2a_\lambda<a_0$.

\emph{Step 4 (return to $L^2(\nu_\star)$).}  Write
$f^2=(|f|^3\psi^{-2}\tilde\psi)^{2/3}\cdot\psi^{4/3}\tilde\psi^{-2/3}$ and apply
H\"older's inequality with exponents $3/2$ and $3$:
\[
 \|f\|_{L^2(\nu_\star)}\le W^{1/6}\|f\|_{3,*},
 \qquad
 W:=\int\psi^4\tilde\psi^{-2}\,d\nu_\star
 \le\Bigl(\int\psi^8\Bigr)^{1/2}\Bigl(\int\tilde\psi^{-4}\Bigr)^{1/2}\le W_{\rm fh}.
\]
The last inequality uses Lemma~\ref{lem:perron-pair-moments}(c) with $q=8$, part (d) with
$q=4$, part (a), and monotonicity of $M$.  Next, H\"older's inequality with
exponents $(3,3,3)$ gives
\[
 \|\beta\|_{3,*}^3=\int\beta^3\psi^{-2}\tilde\psi\,d\nu_\star
 \le\Bigl(\int\beta^9\Bigr)^{1/3}\Bigl(\int\psi^{-6}\Bigr)^{1/3}\Bigl(\int\tilde\psi^{3}\Bigr)^{1/3}
 \le B_{\rm fh}^{1/3}.
\]
Here $\int\beta^9\,d\nu_\star\le\Ebf_{\nu_\star,K}e^{9(a_\lambda+\theta_1)H_{\rm cyc}}$ by Jensen's
inequality and $\ell\le H_{\rm cyc}$; the other two factors come from
Lemma~\ref{lem:perron-pair-moments}(d) with $q=6$ and part (c) with $q=3$.  Combining
these with (i) for $p=3$ gives the first bound in \eqref{eq:finite-n-mgf}.  The
second follows from $\int u_n\,d\nu_\star\le\|u_n\|_{L^2(\nu_\star)}$.  The largest
moment exponents used are $12a_\lambda$ and $9(a_\lambda+\theta_1)$.
\end{proof}

The weighted renewal contraction gives an $L^2(\nu_\star)$ bound from
averaged cycle moments and then transfers it to admissible initial laws.
Weighted multiplicative-ergodic methods instead give pointwise prefactors under
stronger $V$-uniform drift conditions; see
\cite{KontoyiannisMeyn2003,KontoyiannisMeyn2005}.  For regenerative
concentration inequalities see \cite{Adamczak2008,AdamczakBednorz2015} and,
for Bernstein bounds using one-dependent blocks, \cite{Lemanczyk2021}.

\begin{lemma}[Convexity of the regenerative cumulant]
\label{lem:cumulant-convexity}
On every real rectangle on which the boundary operator is Hilbert--Schmidt,
$(\lambda,\theta)\mapsto\log\mathfrak r_{K,h}(\lambda,\theta)$ is convex and
strictly decreasing in $\theta$.  Consequently, the critical root
$\Lambda_{K,h}$ is convex.
\end{lemma}

\begin{proof}
For $(\lambda_t,\theta_t)=t(\lambda_1,\theta_1)+(1-t)(\lambda_2,\theta_2)$,
conditional H\"older's inequality for the endpoint-conditioned kernel gives
$m_t\le m_1^tm_2^{1-t}$ pointwise.  Repeated H\"older inequalities propagate
this bound to iterated kernels and then to their Hilbert--Schmidt norms.
Gelfand's formula therefore yields convexity of
$\log\mathfrak r_{K,h}$; this is the positive-kernel form of Kingman's
log-convexity principle \cite{Kingman1961}.  Since $\ell\ge m$,
\[
 \mathfrak r_{K,h}(\lambda,\theta+\delta)
 \le e^{-m\delta}\mathfrak r_{K,h}(\lambda,\theta),
\]
which gives strict decrease in $\theta$.  Hence the sublevel set
$\{(\lambda,\theta):\log\mathfrak r_{K,h}(\lambda,\theta)\le0\}$ is the
epigraph of $\Lambda_{K,h}$ and is convex.
\end{proof}

For $t\ge0$ and a common tilt window $[0,\lambda_\star]$ chosen in
\eqref{eq:common-tilt-window} below, define the restricted exponents by
\begin{equation}
\label{eq:restricted-exponents}
\begin{aligned}
 I_{K,h}^{+}(t)
 &:=\sup_{0\le\lambda\le\lambda_\star}
 \{\lambda t-\Lambda_{K,h}(\lambda)\},\\
 I_{K,h}^{-}(t)
 &:=\sup_{0\le\lambda\le\lambda_\star}
 \{\lambda t-\Lambda_{K,h}(-\lambda)\}.
\end{aligned}
\end{equation}
\begin{theorem}[Orbit-uniform regenerative stability and finite-horizon concentration]
\label{thm:orbit-regenerative-stability}
Assume the common regeneration, averaged cycle-moment, and measurable
marked-block conditions above.  Fix $\gamma\in(0,1)$ and put
\[
 \delta_\eta
 :=\{\widetilde\omega_{\partial,2}^{\rm av}(\eta)\}^{\gamma}.
\]
Choose
\begin{equation}
\label{eq:common-tilt-window}
 0<\lambda_\star=\lambda_\star(\gamma)
 \le\min\bigl\{\lambda_2/2,\ b_\gamma,\ \lambda_{\rm fh},\
                 \lambda_2\sqrt{b_\gamma/(2\rho)}\bigr\}.
\end{equation}
There are common constants
$c_\Lambda<\infty$, $A_\star:=A_{\rm fh}<\infty$, and
$C_\star=C_\star(\gamma)<\infty$ such that, uniformly in
$K\in\mathcal O_\eta(K_0)$ and the declared observable classes:

\emph{(i) Intrinsic cumulants and variance.}
The critical root \eqref{eq:cumulant-root} exists for every $K$ on the common
window $|\lambda|\le\lambda_\star$, without a smallness condition on $\eta$.
It is convex and $C^3$, and
\begin{equation}
\label{eq:cumulant-expansion}
 0\le\Lambda_{K,h}(\lambda)\le c_\Lambda\lambda^2,
 \qquad
 \Lambda_{K,h}(\lambda)
 =\frac12\sigma_{K,h}^2\lambda^2+O(|\lambda|^3),
\end{equation}
where
\begin{equation}
\label{eq:boundary-variance}
 \sigma_{K,h}^2
 =\frac{\Ebf_{\nu_\star,K}\widetilde R_{K,h,0}^2
 +2\Ebf_{\nu_\star,K}(\widetilde R_{K,h,0}\widetilde R_{K,h,1})}{\bar\ell_K},
 \qquad
 \bar\ell_K:=\Ebf_{\nu_\star,K}\ell_{K,0}.
\end{equation}

\emph{(ii) Orbit stability.}
If $C_{{\rm op},\gamma}\delta_\eta\le 1/(2R)$, with $R$ as in
Lemma~\ref{lem:critical-root-common-window}(ii), then
\begin{equation}
\label{eq:orbit-cumulant-stability}
\begin{aligned}
 \sup_{|\lambda|\le\lambda_\star}
 |\Lambda_{K,h}(\lambda)-\Lambda_{0,h}(\lambda)|
 &\le C_\star\delta_\eta,\\
 |\sigma_{K,h}^2-\sigma_{0,h}^2|
 &\le C_\star\delta_\eta,\\
 \sup_{t\ge0}|I_{K,h}^{\pm}(t)-I_{0,h}^{\pm}(t)|
 &\le C_\star\delta_\eta.
\end{aligned}
\end{equation}

\emph{(iii) Finite horizons.}
For every $|\lambda|\le\lambda_\star$ and $n\ge0$,
\begin{equation}
\label{eq:finite-horizon-L2}
 \left\|\Ebf_{K,\cdot}e^{\lambda S_{n,K}(h)}\right\|_{L^2(\nu_\star)}
 \le A_\star e^{n\Lambda_{K,h}(\lambda)}.
\end{equation}
In particular, under the regeneration initialization,
\begin{equation}
\label{eq:finite-n-mgf-nu}
 \Ebf_{K,\nu_\star}e^{\lambda S_{n,K}(h)}
 \le A_\star e^{n\Lambda_{K,h}(\lambda)},
\end{equation}
and, under the smallness condition in (ii),
\begin{equation}
\label{eq:scalar-concentration}
 \Pbf_{K,\nu_\star}\left\{
 \left|n^{-1}S_{n,K}(h)\right|\ge t\right\}
 \le2A_\star
 \exp\left[-n\{\min(I_{0,h}^{+}(t),I_{0,h}^{-}(t))
 -C_\star\delta_\eta\}_{+}\right].
\end{equation}
\end{theorem}

\begin{proof}
Lemma~\ref{lem:critical-root-common-window} constructs the critical root for
each $K$ directly from the rank-one operator at $\lambda=0$, and
Lemmas~\ref{lem:cumulant-convexity} and \ref{lem:critical-root-common-window}(i)
give convexity and nonnegativity, respectively.  To
identify the second derivative of the root, set
$P=\mathbf1\otimes\nu_\star$,
$B=\partial_\lambda\mathcal M_{K,h}(0,0)$, and
$C=\partial_{\lambda\lambda}\mathcal M_{K,h}(0,0)$.  Exact cycle centering gives
$\nu_\star B\mathbf1=\Ebf \widetilde R_{K,h,0}=0$.  Differentiating the normalized simple
eigenvalue equation at the rank-one operator gives
\[
 \partial_{\lambda\lambda}\mathfrak r_{K,h}(0,0)
 =\nu_\star C\mathbf1+2\nu_\star B(I-P)B\mathbf1
 =\Ebf \widetilde R_{K,h,0}^2+2\Ebf(\widetilde R_{K,h,0}\widetilde R_{K,h,1}),
\]
where the reduced-resolvent term is the adjacent-cycle covariance generated by
the shared boundary state.  Since
$\partial_\theta\mathfrak r_{K,h}(0,0)=-\bar\ell_K$ and
$\Lambda'_{K,h}(0)=0$, differentiating
$\mathfrak r_{K,h}\{\lambda,\Lambda_{K,h}(\lambda)\}=1$ twice gives
\eqref{eq:boundary-variance}.  This agrees with the elementary one-dependent
variance calculation
\[
 \operatorname{Var}\left(\sum_{j=0}^{N-1}\widetilde R_{K,h,j}\right)
 =N\Ebf \widetilde R_{K,h,0}^2+2(N-1)\Ebf(\widetilde R_{K,h,0}\widetilde R_{K,h,1}),
\]
and the two-state example shows that the adjacent-cycle term cannot be dropped.

For (ii), put $e_\eta=C_{{\rm op},\gamma}\delta_\eta$.  Fix real
$|\lambda|\le\lambda_\star$ and set $\theta=\Lambda_{K,h}(\lambda)$.
Lemma~\ref{lem:critical-root-common-window}(iii) and \eqref{eq:common-tilt-window}
give $0\le\theta\le 2\rho\lambda_\star^2/\lambda_2^2\le\min\{\rho/2,b_\gamma\}$.
Thus $\|\mathcal M_{K,h}-\mathcal M_{0,h}\|\le e_\eta$ at $(\lambda,\theta)$.
On $\Gamma=\{|z-f_0(\theta)|=1/6\}$, where
$f_0(\theta)=\Ebf_{\nu_\star,K_0}e^{-\theta\ell}$, the proof of
Lemma~\ref{lem:critical-root-common-window}(ii) bounds the resolvent at
$(0,\theta)$ by $R/2$ and the perturbation from $0$ to $\lambda$ by
$R^{-2}$.  The reference resolvent on $\Gamma$ is therefore bounded by
$R$, and $Re_\eta\le1/2$ bounds the $K$-resolvent there by $2R$.
The Riesz projection has rank one along the linear interpolation between
the operators.  Since $f_0(\theta)\ge1-\theta L_1\ge7/8$, $\Gamma$
encloses the principal eigenvalue for each operator.  The contour integral
of $z(z-\mathcal M)^{-1}\,dz/(2\pi i)$ has rank at most one and trace equal
to that eigenvalue, so the difference of the two integrals has rank at most
two.  The resolvent identity,
$|\Gamma|=2\pi/6$, and $\sup_\Gamma|z|\le7/6$ give
\[
 |\mathfrak r_{K,h}(\lambda,\theta)-\mathfrak r_{0,h}(\lambda,\theta)|
 \le 2(1/6)(7/6)\,2R^2e_\eta\le R^2e_\eta .
\]
At this $\theta$ the first radius is one and the second is at least
$f_0(\theta)-1/6>1/3$.
Since increasing $\theta$ by $t\ge0$ decreases the log radius by at least
$mt$, it follows that
$m|\Lambda_{K,h}(\lambda)-\Lambda_{0,h}(\lambda)|
\le|\log\mathfrak r_{0,h}(\lambda,\theta)|\le3R^2e_\eta$.

For the variance, write $\Delta$ for the difference between $K$ and $K_0$.
Applying Cauchy's estimates to \eqref{eq:operator-stability} on the
coordinate circles of radius $d=b_\gamma/2$ about the origin gives
\[
 \|\Delta B\|\le e_\eta/d,\qquad \|\Delta C\|\le 2e_\eta/d^2,\qquad
 |\Delta\bar\ell|\le e_\eta/d .
\]
The last bound uses $\bar\ell=-\nu_\star(\partial_\theta\mathcal M)\mathbf1$
at the origin.  The cycle moment \eqref{eq:cycle-exponential-moment} bounds
$\|B\|$ and $\|C\|$ uniformly by Jensen's inequality for the conditional
kernels.  Subtracting the two expressions
$\sigma^2=\{\nu_\star C\mathbf1+2\nu_\star B(I-P)B\mathbf1\}/\bar\ell$
and using $\bar\ell\ge m$ yields $|\Delta\sigma^2|\le C_\star\delta_\eta$.
Finally $|\sup a-\sup b|\le\sup|a-b|$ gives the restricted-exponent bound.

The finite-horizon estimate is Proposition~\ref{prop:finite-horizon-renewal}.
It follows from the critical Perron tilt and the exact-time renewal contraction,
not from pointwise bounds on the Perron eigenfunction.  Chernoff optimization
under $\nu_\star$, followed by
\eqref{eq:orbit-cumulant-stability}, proves
\eqref{eq:scalar-concentration}.
\end{proof}

\begin{corollary}[Admissible initial laws and pointwise prefactors]
\label{cor:admissible-initial-laws}
For an initial law $\mu$, let $\tau_1$ be the end of the first successful
split block after time zero.  Put
$H_{\rm init}:=\tau_1+\sum_{t=0}^{\tau_1}V(X_t)$ and fix $\theta'>0$.

\emph{(i) Initial-law classes.}  If
\begin{equation}
\label{eq:admissible-initial-law-moment}
 \Psi(\mathfrak M)
 :=\sup_{\mu\in\mathfrak M}\sup_{K\in\mathcal O_\eta(K_0)}
 \Ebf_{\mu,K}
 \exp\{2\lambda_\star c_h H_{\rm init}+2\theta'\tau_1\}<\infty,
\end{equation}
then, for $\mu\in\mathfrak M$,
\begin{equation}
\label{eq:initial-law-mgf}
 \Ebf_{\mu,K}e^{\lambda S_{n,K}(h)}
 \le A_{\rm init}e^{n\Lambda_{K,h}(\lambda)},
 \qquad |\lambda|\le\lambda_\star,
\end{equation}
where
$A_{\rm init}:=\Psi(\mathfrak M)^{1/2}
\{1+A_\star/(1-e^{-\theta'})\}$.  The concentration bound
\eqref{eq:scalar-concentration} holds with $A_\star$ replaced by
$A_{\rm init}$.

\emph{(ii) Pointwise starts.}  For each fixed $K$ and each $x$ for which the
following moment is finite,
\begin{equation}
\label{eq:pointwise-prefactor}
 A_K(x):=
 \left\{\Ebf_{K,x}
 e^{2\lambda_\star c_h H_{\rm cyc}+2\theta'\ell}\right\}^{1/2}
 \left(1+\frac{A_\star}{1-e^{-\theta'}}\right),
\end{equation}
we have
$\Ebf_{K,x}e^{\lambda S_{n,K}(h)}
 \le A_K(x)e^{n\Lambda_{K,h}(\lambda)}$.
If $2\lambda_\star c_h+2\theta'\le a_0$, then $A_K(x)<\infty$ for
$\nu_\star$-almost every $x$, for each fixed $K$.  More generally, if a
measurable function $F_\star$ satisfies
\[
 F_\star(x)\ge
 \sup_{K\in\mathcal O_\eta(K_0)}
 \Ebf_{K,x}e^{2\lambda_\star c_hH_{\rm cyc}+2\theta'\ell},
 \qquad F_\star<\infty\quad\nu_\star\text{-a.e.},
\]
then
\[
 \sup_K A_K(x)\le F_\star(x)^{1/2}
 \left(1+\frac{A_\star}{1-e^{-\theta'}}\right)
\]
on a common full-measure set.  Uniformity on
$\operatorname{supp}\nu_\star$ follows under
\begin{equation}
\label{eq:uniform-cycle-moment}
 \sup_{K\in\mathcal O_\eta(K_0)}\sup_{x\in\operatorname{supp}\nu_\star}
 \Ebf_{K,x}e^{a_0H_{\rm cyc}}<\infty.
\end{equation}

\emph{(iii) Stationary starts.}  If $a:=2\lambda_\star c_h+2\theta'<a_0$, then
\[
 \Psi_{\rm stat}:=\sup_{K\in\mathcal O_\eta(K_0)}
 \Ebf_{\pi_K,K}\exp\{2\lambda_\star c_hH_{\rm init}+2\theta'\tau_1\}<\infty .
\]
The bounds in (i) hold uniformly for the pairs $(\pi_K,K)$ with
$\Psi_{\rm stat}$ in place of $\Psi(\mathfrak M)$.
\end{corollary}

\begin{proof}
By the strong Markov property at $\tau_1$,
\[
 \Ebf_\mu e^{\lambda S_n}
 =\Ebf_\mu[e^{\lambda S_n};\tau_1>n]
 +\sum_{k=1}^{n}\Ebf_\mu
 \bigl[e^{\lambda F}\mathbf1_{\{\tau_1=k\}}
 u_{n-k}(X_{\tau_1})\bigr],
\]
where $F$ is the centered reward of the first fragment and
$|F|\le c_h H_{\rm init}$.  The fragment and terminal regeneration draw need not
be independent.  Nevertheless $X_{\tau_1}\sim\nu_\star$, and
Cauchy--Schwarz gives
\[
 \Ebf_\mu[e^{\lambda F}\mathbf1_{\{\tau_1=k\}}
 u_{n-k}(X_{\tau_1})]
 \le\{\Ebf_\mu[e^{2\lambda F};\tau_1=k]\}^{1/2}
 \|u_{n-k}\|_{L^2(\nu_\star)}.
\]
Insert \eqref{eq:finite-horizon-L2}, multiply the first factor by
$e^{\theta'\tau_1}$, and sum the resulting geometric series.  This proves
part (i); part (ii) is the same argument with $\mu=\delta_x$.  The almost-everywhere
statement follows from Tonelli.

For (iii), start at a skeleton epoch with $X_0\sim\pi_K$ and draw the
outgoing split mark according to $p_x=\varepsilon_\star\mathbf1_{C_{\rm reg}}(x)$.
The failed-block subkernel is $Q(x,dy)=K^m(x,dy)-p_x\nu_\star(dy)$.
Stationarity gives $\pi_K=\pi_KQ+(\pi_Kp)\nu_\star$.  Iterating and using
$\pi_KQ^j\mathbf1=\Pbf_{\pi_K,K}(\tau_1>jm)\to0$ gives
$\pi_K=(\pi_Kp)\sum_{j\ge0}\nu_\star Q^j$.
Under the Palm law a successful block ends at time zero and the next block
starts from $\nu_\star$ with a fresh mark.  Put $T=\ell/m$.  Since
$\nu_\star Q^j\mathbf1=\Pbf_{\nu_\star,K}(T>j)$, normalization gives
$(\pi_Kp)^{-1}=\Ebf_{\nu_\star,K}T$.

At each skeleton origin $jm$, $0\le j<T$, the next success is at $\ell$.
The remaining cost, including the terminal state, is
$H^{(j)}=\ell-jm+\sum_{t=jm}^{\ell}V(X_t)\le H_{\rm cyc}$.
Applying the preceding measure identity to $x\mapsto\Ebf_{K,x}e^{aH_{\rm init}}$
and using the Markov property after $j$ failed blocks gives the skeleton
Palm inversion
\[
 \Ebf_{\pi_K,K}e^{aH_{\rm init}}
 =\frac{\Ebf_{\nu_\star,K}\sum_{j=0}^{T-1}e^{aH^{(j)}}}
        {\Ebf_{\nu_\star,K}T}
 \le\frac{\Ebf_{\nu_\star,K}[\ell e^{aH_{\rm cyc}}]}{\Ebf_{\nu_\star,K}\ell}.
\]
Since $\tau_1\le H_{\rm init}$, the left side bounds the moment in (iii).
Uniformity follows from $\Ebf_{\nu_\star,K}\ell\ge m$,
$\ell e^{aH_{\rm cyc}}\le e^{a_0H_{\rm cyc}}/\{e(a_0-a)\}$,
and \eqref{eq:cycle-exponential-moment}.  The proof of (i) now applies to
each matched pair with this common bound.
\end{proof}

\paragraph{Empirical occupation and transition measures.}
Put $V_2(x,y):=V(x)+V(y)$.  For either
\[
 (\widehat\Pi_n,\Pi_K,\mathcal H,W)
 =(L_n,\pi_K,\mathcal F,V)
 \quad\text{or}\quad
 (\widehat\Gamma_n,F_K,\mathcal G,V_2),
\]
let
$d_{\mathcal H}(\mu,\nu)=\sup_{h\in\mathcal H}|(\mu-\nu)h|$ and
$\overline W=\sup_K\Pi_KW$.  Assume the hypotheses of
Theorem~\ref{thm:orbit-regenerative-stability}(ii) for
$\mathcal H\cup\{W\}$, in particular $C_{{\rm op},\gamma}\delta_\eta\le(2R)^{-1}$, and
let $\mathfrak M$ satisfy \eqref{eq:admissible-initial-law-moment}.
Here $W=V$ or $V_2$ satisfies the corresponding reward envelope and
Lipschitz bound by the definition of $\bar c_V$.
Suppose $\mathcal H$ has an internal $\varepsilon$-net in
$\|h\|_W=\sup |h|/W$ of finite size $N_W(\varepsilon,\mathcal H)$.
Applying \eqref{eq:initial-law-mgf} and \eqref{eq:orbit-cumulant-stability}
to the net and to $W$ gives, for $M>\overline W$ and $t\ge0$,
\begin{equation}
\label{eq:empirical-process-bound}
\begin{aligned}
&\sup_{\substack{K\in\mathcal O_\eta(K_0)\\\mu\in\mathfrak M}}
 \Pbf_{\mu,K}\left\{
 d_{\mathcal H}(\widehat\Pi_n,\Pi_K)
 >t+\varepsilon(M+\overline W)\right\}\\
&\quad\le
2A_{\rm init}N_W(\varepsilon,\mathcal H)
\exp[-n\{\underline I_{0,\mathcal H}(t)-C_\star\delta_\eta\}_{+}]\\
&\qquad+
A_{\rm init}
\exp[-n\{I_{0,W}^{+}(M-\overline W)-C_\star\delta_\eta\}_{+}],
\end{aligned}
\end{equation}
where
$\underline I_{0,\mathcal H}(t)
=\inf_{h\in\mathcal H}\min\{I_{0,h}^{+}(t),I_{0,h}^{-}(t)\}$.
The supremum event may be read in outer probability.  On
$\widehat\Pi_n W\le M$, replacing $h$ by a net point changes its centered
empirical average by at most $\varepsilon(M+\overline W)$.  The last term
bounds $\Pbf_{\mu,K}(\widehat\Pi_n W>M)$ by a one-sided Chernoff estimate.

\begin{lemma}[Finite-state Perron comparison]
\label{lem:finite-state-perron-comparison}
On a finite state space, take $m$ with $p_\star=\min_{a,b}K_0^m(a,b)>0$
and put $\alpha_m=\alpha(K_0^m)$.  Suppose
$\sup_a\TV\{K(a,\cdot),K_0(a,\cdot)\}\le\eta\le p_\star/(2m)$.
For a bounded transition reward $g$ (including
$g(a,b)=f(a)$), write $B=\|g\|_\infty$.  At real tilt $\lambda$, let
$r_K,w_K>0$ be the Perron root and a positive right eigenvector of
$M_K(a,b)=K(a,b)e^{\lambda g(a,b)}$; subscript $0$ denotes the reference.
Put $L_K=\log r_K-\lambda F_Kg$ and
$D_\lambda=\max_a w_0(a)^{-1}\osc_b\{e^{\lambda g(a,b)}w_0(b)\}$.
For every initial law $\mu$ and $n\ge0$,
\[
 \begin{aligned}
 \Ebf_{\mu,K}e^{\lambda S_{n,K}(g)}
 &\le \frac{\max w_K}{\min w_K}\,e^{nL_K}
 \le \frac{2e^{2m|\lambda|B}}{p_\star}\,e^{nL_K},\\
 |L_K-L_0|&\le\eta\left[
 e^{|\lambda|B}D_\lambda+
 |\lambda|\osc(g)\left(1+\frac{m}{1-\alpha_m}\right)\right].
 \end{aligned}
\]
Write $d_g(\lambda)$ for the coefficient of $\eta$ in the second bound and
$L_{K,g}(\lambda)$ for $L_K$ when the reward and tilt vary.
Then $L_K=\lim_{n\to\infty}n^{-1}\log\Ebf_{\mu,K}e^{\lambda S_{n,K}(g)}$
and $L_K=\Lambda_{K,g}(\lambda)$ on the common tilt window.
\end{lemma}

\begin{proof}
The $m$-step row-TV difference is at most $m\eta$, so
$K^m(a,b)\ge p_\star/2$ and $M_K$ is primitive.  The uncentered mgf is
$\mu^\top M_K^n\mathbf1$.  Applying this positive matrix power to
$w_K/\max w_K\le\mathbf1\le w_K/\min w_K$
gives the first inequality and identifies the limiting cumulant.
The row sums give $e^{-|\lambda|B}\le r_K\le e^{|\lambda|B}$.  At a minimum
coordinate of $w_K$, the bound $M_K^m(a,b)\ge e^{-m|\lambda|B}p_\star/2$
implies $r_K^m\min w_K\ge e^{-m|\lambda|B}(p_\star/2)\max w_K$.

For the reference eigenvector, row-TV control gives the coordinatewise bounds
\[
 (r_0-\eta D_\lambda)w_0\le M_Kw_0\le(r_0+\eta D_\lambda)w_0 .
\]
Multiplication by a positive left Perron vector of $M_K$ yields
$|r_K-r_0|\le\eta D_\lambda$.  By the row-sum lower bound,
$|\log r_K-\log r_0|\le e^{|\lambda|B}\eta D_\lambda$.
Inserting $\pi_KK_0^m$ between $\pi_KK^m$ and $\pi_0K_0^m$ gives
$(1-\alpha_m)\TV(\pi_K,\pi_0)\le m\eta$.  Inserting $\pi_K(dx)K_0(x,dy)$
between the stationary flows gives
$|F_Kg-F_0g|\le\osc(g)\{\eta+\TV(\pi_K,\pi_0)\}$.  These inequalities
give the bound for $L_K-L_0$.

Use the global split of the $m$-skeleton.  For a block from $x$ to $y$ with
reward $R$, the tilt density $e^{\lambda R}w_K(y)/(r_K^mw_K(x))$ integrates
to one since $M_K^mw_K=r_K^mw_K$.  Under the tilt each block succeeds with
conditional probability at least
$\varepsilon_\star e^{-2m|\lambda|B}\min w_K/\max w_K>0$.
The first success thus occurs almost surely.  Multiplying the block
densities up to that success and summing over its possible times gives
\[
 w_K(x)=\Ebf_{K,x}\!\left[e^{\lambda R_g^{(2)}-\ell\log r_K}
                 w_K(X_{\tau_1})\right]
       =\bigl(\mathcal M_{K,g}(\lambda,L_K)w_K\bigr)(x),
\]
since $\widetilde R_{K,g}=R_g^{(2)}-\ell F_Kg$.  The positive eigenvector gives
spectral radius one, so the unique critical root on the common window is $L_K$.
\end{proof}

\begin{corollary}[Finite-state row and transition-cell good events]
\label{cor:row-cell-good-events}
Let $E=\{1,\ldots,d\}$ and let
$\mathcal O_\eta^{\rm fs}(K_0)$ be a row-TV neighborhood contained in the
common primitive class above.  Suppose
\[
 p_{\min}:=\min_i\pi_0(i)>0,
 \qquad
 k_{\min}:=\min_{(i,j)\in\mathcal E_{\rm pub}}K_0(i,j)>0,
\]
and take $\eta\le\min\{p_\star/(2m),\,p_{\min}(1-\alpha_m)/(2m),\,k_{\min}/2\}$.
Then $\pi_K(i)\ge p_{\min}/2$ for every $i$ and $K(i,j)\ge k_{\min}/2$
on the public edge set.  Put
$f_{\min}=p_{\min}k_{\min}/4$.  For
$0<\rho<p_{\min}/2$ and $0<\xi<f_{\min}$, define
\begin{equation}
\label{eq:row-cell-good-event}
 \mathcal G_{n,\rho,\xi}
 :=\left\{\min_i\widehat\pi_n(i)\ge\rho\right\}
 \cap
 \left\{\min_{(i,j)\in\mathcal E_{\rm pub}}
 \widehat F_n(i,j)\ge\xi\right\}.
\end{equation}
For any fixed $b>0$, uniformly over all initial laws,
\begin{equation}
\label{eq:row-cell-probability}
 \inf_{\substack{K\in\mathcal O_\eta^{\rm fs}(K_0)\\ \mu\in\mathcal P(E)}}
 \Pbf_{\mu,K}(\mathcal G_{n,\rho,\xi})
 \ge1-\Delta_{\rm row}(n;\rho,\eta)
       -\Delta_{\rm cell}(n;\xi,\eta),
\end{equation}
where, for a row or cell indicator $h$, set
\[
 J_h(t)=\sup_{0\le s\le b}\{st-L_{0,h}(-s)-\eta d_h(-s)\},
 \qquad
 B_h(t)=1\wedge\{(2e^{2mb}/p_\star)e^{-nJ_h(t)}\}.
\]
The two error terms are
\[
 \begin{aligned}
 \Delta_{\rm row}(n;\rho,\eta)&:=\sum_{i\in E}B_{\mathbf1_{\{i\}}}(p_{\min}/2-\rho),\\
 \Delta_{\rm cell}(n;\xi,\eta)&:=
 \sum_{(i,j)\in\mathcal E_{\rm pub}}B_{\mathbf1_{\{(i,j)\}}}(f_{\min}-\xi).
 \end{aligned}
\]
Both sums decay exponentially in $n$ when all the corresponding $J_h(t)$ are positive.
\end{corollary}

\begin{proof}
For $0\le s\le b$, Lemma~\ref{lem:finite-state-perron-comparison} bounds
$e^{-nst}\Ebf_{\mu,K}e^{-sS_{n,K}(h)}$ by
$(2e^{2mb}/p_\star)\exp[-n\{st-L_{0,h}(-s)-\eta d_h(-s)\}]$.
Chernoff's inequality and optimization give $B_h(t)$ for every $\mu$.
If $\widehat\pi_n(i)<\rho$, then the centered state indicator has a lower
deviation of at least $p_{\min}/2-\rho$.
Sum over the $d$ states.  On the public
edge set, $F_K(i,j)\ge f_{\min}$; hence
$\widehat F_n(i,j)<\xi$ implies a transition-indicator lower deviation of at
least $f_{\min}-\xi$.  A second union bound proves
\eqref{eq:row-cell-probability}.
\end{proof}
\subsection{Conditional bridges and guarded adaptive calibration}
\label{subsec:bridges-adaptation}

Conditional comparisons introduce a past bridge as well as a future trace.  We
first construct the comparison directly; this is needed on general state
spaces where point conditioning may have probability zero.

Fix $r\in\{0,\ldots,n-1\}$.  A bridge configuration
$s=(K,D)$ consists of a declared regular version
$\mathsf B_{K,r,x}$ of the past-bridge law of
$(X_0,\ldots,X_r)$ ending at $x$, a post-anchor law
$\vartheta_{K,D}$ for $X_{r+1}$, and future evolution with kernel $K$.  The
spliced law $Q_s^{(n)}$ is obtained by drawing the past bridge, then the
post-anchor state, and then the future.  For two configurations $s,s'$ with the
same split time, couple their past bridges, post-anchor laws, and futures and
put
\begin{equation}
\label{eq:bridge-profiles}
 \beta_t(s,s'):=\Ebf c(X_t,Y_t),\quad0\le t\le r,
 \qquad
 \phi_h(s,s'):=\Ebf c(X_{r+1+h},Y_{r+1+h}),\quad h\ge0.
\end{equation}
Let $\chi_t=\beta_t$ for $t\le r$ and
$\chi_t=\phi_{t-r-1}$ for $t\ge r+1$, and define
\begin{equation}
\label{eq:bridge-envelopes}
 \mathfrak B_{L,n}(s,s';c)
 :=\frac1n\sum_{t=0}^{n-1}\chi_t,
 \qquad
 \mathfrak B_{\Gamma,n}(s,s';c)
 :=\frac1n\sum_{t=0}^{n-1}(\chi_t+\chi_{t+1}).
\end{equation}

\begin{lemma}[Reverse-time representation of stationary bridges]\label{lem:reverse-time-bridges}
If the chain is stationary and
$K^\leftarrow$ is a reverse kernel satisfying
\[
 \pi_K(dx)K(x,dy)=\pi_K(dy)K^\leftarrow(y,dx),
\]
then, for $\pi_K$-almost every anchor $x$, the past bridge
$\Law_{\pi_K,K}(X_0,\ldots,X_r\mid X_r=x)$ is the reversed path of a chain
started from $x$ with kernel $K^\leftarrow$.  For two stationary laws,
choose anchors where the declared bridges have these reverse-path
representations.  Any coupling of their reverse chains with profile
$\Ebf c(Z_h,Z_h')\le \chi_h^\leftarrow$ yields
\begin{equation}
\label{eq:reverse-profile}
 \beta_{r-h}(s,s')\le \chi_h^\leftarrow,
 \qquad0\le h\le r.
\end{equation}
For $s=(K,D)$ and $s'=(K_0,D')$ with the same such anchor $x$, suppose
\[
 W_{1,c}\{K_0^\leftarrow(z,\cdot),K_0^\leftarrow(z',\cdot)\}
 \le\alpha_0^\leftarrow c(z,z'),
 \qquad \alpha_0^\leftarrow<1,
\]
and
$\eta_c^\leftarrow(K,K_0)
:=\sup_zW_{1,c}\{K^\leftarrow(z,\cdot),K_0^\leftarrow(z,\cdot)\}<\infty$.
Then there is a coupling for which
\begin{equation}
\label{eq:reverse-geometric}
 \beta_{r-h}(s,s')
 \le \eta_c^\leftarrow(K,K_0)
 \frac{1-(\alpha_0^\leftarrow)^h}{1-\alpha_0^\leftarrow}.
\end{equation}
\end{lemma}

\begin{proof}
Iterating the balance identity gives the reverse-path representation.
Reading a coupling of the reverse chains backward gives \eqref{eq:reverse-profile}.
For \eqref{eq:reverse-geometric}, from $(z,z')$ use a measurable optimal
coupling of $K^\leftarrow(z,\cdot)$ and $K_0^\leftarrow(z',\cdot)$
\cite[Cor.~5.22]{Villani2009OptimalTransport}.  The triangle inequality
through $K_0^\leftarrow(z,\cdot)$ bounds its expected cost by
$\eta_c^\leftarrow+\alpha_0^\leftarrow c(z,z')$.  Thus
$b_h:=\Ebf c(Z_h,Z_h')$ satisfies
$b_{h+1}\le\eta_c^\leftarrow+\alpha_0^\leftarrow b_h$.  The common anchor
gives $b_0=0$, and iteration proves \eqref{eq:reverse-geometric}.
\end{proof}

\begin{proposition}[Conditional bridge perturbation and empirical releases]\label{prop:conditional-bridge-release}
Under the spliced coupling above,
\begin{equation}
\label{eq:bridge-W1}
\begin{aligned}
 W_{1,W_{1,c}}\{\Law_{Q_s}(L_n),\Law_{Q_{s'}}(L_n)\}
 &\le \mathfrak B_{L,n}(s,s';c),\\
 W_{1,W_{1,c_2}}\{\Law_{Q_s}(\widehat\Gamma_n),
 \Law_{Q_{s'}}(\widehat\Gamma_n)\}
 &\le \mathfrak B_{\Gamma,n}(s,s';c).
\end{aligned}
\end{equation}
If $\Psi$ is Lipschitz in the two empirical arguments with constants
$L_{\Psi,0}$ and $L_{\Psi,1}$, then
\begin{equation}
\label{eq:bridge-functional}
 W_1\{\Law_{Q_s}\Psi(L_n,\widehat\Gamma_n),
 \Law_{Q_{s'}}\Psi(L_n,\widehat\Gamma_n)\}
 \le L_{\Psi,0}\mathfrak B_{L,n}
 +L_{\Psi,1}\mathfrak B_{\Gamma,n}.
\end{equation}
Moreover, if $Q_{K,D}^{(n)}\ll P_{\mu_K,K}^{(n)}$ and
$\|dQ/dP\|_\infty\le e^{\mathfrak h_{K,D,n}}$, then every probability bound
under $P_{\mu_K,K}^{(n)}$ is multiplied by
$e^{\mathfrak h_{K,D,n}}$ under $Q_{K,D}^{(n)}$.
\end{proposition}

\begin{proof}
Disintegrate each spliced law at the anchor.  Couple the two declared past
bridges, couple the post-anchor laws, and, conditionally on the resulting
post-anchor pair, use the declared future coupling.  Measurable gluing produces
a coupling of the full path laws with coordinate costs exactly
$\chi_t(s,s')$.

Couple occupation atoms at equal time indices.  Pathwise,
\[
 W_{1,c}(L_n^X,L_n^Y)
 \le\frac1n\sum_{t=0}^{n-1}c(X_t,Y_t).
\]
For transition measures, couple the atoms
$(X_t,X_{t+1})$ and $(Y_t,Y_{t+1})$ to obtain
\[
 W_{1,c_2}(\widehat\Gamma_n^X,\widehat\Gamma_n^Y)
 \le\frac1n\sum_{t=0}^{n-1}
 \{c(X_t,Y_t)+c(X_{t+1},Y_{t+1})\}.
\]
Taking expectations gives \eqref{eq:bridge-W1}; composing with
$\Psi$ gives \eqref{eq:bridge-functional}.  Finally,
$Q(A)\le e^{\mathfrak h}P(A)$ proves the dominated-law transfer.  For a
stationary structural bridge, the preceding reverse-time lemma supplies the
past profile, while the reference trace or hybrid construction supplies the
future profile.
\end{proof}

\begin{corollary}[Finite-state bridge bound]\label{cor:finite-state-bridge}
Let $E$ be finite, let
$\eta=\sup_i\TV\{K(i,\cdot),K_0(i,\cdot)\}$, and suppose the reference
Dobrushin coefficient satisfies $\alpha_0<1$.  Compare the two conditional
laws with common anchor $X_r=x$ and common post-anchor value $j$, one under
$(\pi_K,K)$ and one under $(\pi_0,K_0)$, assuming this conditioning event
has positive probability under both laws.  Let
\[
 \delta_{r,x}^{\rm br}
 :=\TV\{\Law_{\pi_K,K}(X_0,\ldots,X_r\mid X_r=x),
 \Law_{\pi_0,K_0}(X_0,\ldots,X_r\mid X_r=x)\}
\]
and $f_h=\eta\{1-\alpha_0^h\}/(1-\alpha_0)$.  Then
\begin{equation}
\label{eq:finite-bridge-flow}
\begin{aligned}
 &W_1\Bigl\{\Law_{K}(\widehat F_n\mid X_r=x,X_{r+1}=j),
 \Law_{K_0}(\widehat F_n\mid X_r=x,X_{r+1}=j)\Bigr\}\\
 &\qquad\le\frac2n\left[r\delta_{r,x}^{\rm br}
 +\sum_{h=0}^{n-r-2}(f_h+f_{h+1})\right].
\end{aligned}
\end{equation}
If $K_0^\leftarrow$ has Dobrushin coefficient $\alpha_0^\leftarrow<1$, set
$\eta^\leftarrow=\sup_z\TV\{K^\leftarrow(z,\cdot),K_0^\leftarrow(z,\cdot)\}$
for the declared reverse kernels.  Then the past contribution
$2r\delta_{r,x}^{\rm br}/n$ in \eqref{eq:finite-bridge-flow} may be replaced by
\[
 \frac{2r}{n}\min\!\left\{\delta_{r,x}^{\rm br},
             \frac{2\eta^\leftarrow}{1-\alpha_0^\leftarrow}\right\}.
\]
If instead the kernel is fixed and the post-anchor values are $j$ and $j'$, the
pasts coincide and
\begin{equation}
\label{eq:local-flow-bound}
 W_1\{\Law(\widehat F_n\mid X_r=x,X_{r+1}=j),
 \Law(\widehat F_n\mid X_r=x,X_{r+1}=j')\}
 \le\frac4{n(1-\alpha_0)}.
\end{equation}
\end{corollary}

\begin{proof}
Maximally couple the two past bridges.  They disagree with probability
$\delta_{r,x}^{\rm br}$.  On disagreement, at most $r$ past transitions
differ, and each differing transition changes the flow by at most $2/n$ in
$\ell^1$.  Under reverse contraction, \eqref{eq:reverse-geometric} instead
bounds every past vertex mismatch probability by
$\eta^\leftarrow/(1-\alpha_0^\leftarrow)$.  The union bound for the two
vertices of each of the $r$ edges gives the alternative past bound.
The crossing edge $(x,j)$ is common.  Starting both futures at $j$,
maximal one-step couplings give $u_{h+1}\le\eta+\alpha_0u_h$, $u_0=0$,
hence $u_h\le f_h$.  Summing over future edges proves \eqref{eq:finite-bridge-flow}.
For the local comparison, the past bridge is identical
under $j$ and $j'$; force the two post-anchor states and propagate the future
mismatch as $\alpha_0^h$, which yields \eqref{eq:local-flow-bound}.
\end{proof}

The row and cell probability bounds transfer to active conditional laws in the
same way.  If every conditioning event has probability at least
$f_{\rm act}>0$, then
\begin{equation}
\label{eq:conditional-good-event}
 \inf_{K,D}Q_{K,D}^{(n)}(\mathcal G_{n,\rho,\xi})
 \ge1-
 \frac{\Delta_{\rm row}(n;\rho,\eta)
 +\Delta_{\rm cell}(n;\xi,\eta)}{f_{\rm act}}.
\end{equation}
Thus the same public row threshold used by the adaptive mechanism is satisfied
with exponentially high probability under every active conditional law.

\paragraph{Conditional accuracy of the Dobrushin statistic.}
For a flow $F$, write $F(i):=\sum_jF(i,j)$.  Let
$\mathfrak G_\rho=\{F:\min_iF(i)\ge\rho\}$ be the row-good set.
For $F\in\mathfrak G_\rho$, let $K_F$ denote row normalization and define
the guarded statistic
\begin{equation}
\label{eq:guarded-alpha}
 \widehat\alpha_{n,\rho}
 :=\min\{\alpha(K_{\widehat F_n}),\bar\alpha\}
 \quad\text{on }\mathfrak G_\rho,
 \qquad
 \widehat\alpha_{n,\rho}:=\bar\alpha
 \quad\text{otherwise},
\end{equation}
where $0<\alpha_\star<\bar\alpha<1$ and the active orbit satisfies
$\alpha(K)\le\alpha_\star$.
Wolfer \cite{Wolfer2020} gives single-trajectory confidence intervals for a
generalized Dobrushin coefficient.  Here the one-step coefficient enters the
noise scale, so we need uniform conditional $L^2$ accuracy.  The guard sets
a fallback scale on poorly visited rows.  In propose--test--release
\cite{DworkLei2009}, a private stability test determines whether to release.

\begin{lemma}[Conditional $L^2$ accuracy]\label{lem:conditional-dobrushin-accuracy}
For $F,G\in\mathfrak G_\rho$,
\begin{equation}
\label{eq:alpha-Lipschitz}
 \left|
 \min\{\alpha(K_F),\bar\alpha\}
 -\min\{\alpha(K_G),\bar\alpha\}
 \right|
 \le\frac2\rho\|F-G\|_1.
\end{equation}
Assume moreover that $\inf_{K,i}\pi_K(i)\ge2\rho$ on the active orbit
and that the active conditional laws have a common finite domination factor
(in finite state space this follows from a common positive lower bound on the
conditioning probabilities).  For each transition coordinate,
Theorem~\ref{thm:orbit-regenerative-stability} gives the direct bound
$\Lambda_{K,h}(\lambda)\le c_\Lambda\lambda^2$ on a common interval.
Chernoff optimization, a finite union over the coordinates, and the
dominated-law part of Proposition~\ref{prop:conditional-bridge-release}
therefore yield common constants $c_{F,\star}>0$ and
$C_F^{(0)}<\infty$ such that
\begin{equation}
\label{eq:direct-flow-tail}
 \sup_{K,D}Q_{K,D}^{(n)}
 \{\|\widehat F_n-F_K\|_1>t\}
 \le C_F^{(0)}e^{-nc_{F,\star}t^2},
 \qquad0<t\le2.
\end{equation}
Then
\begin{equation}
\label{eq:alpha-L2}
 r_{n,\rho}
 :=\sup_{K,D}
 \left[\Ebf_{Q_{K,D}^{(n)}}
 |\widehat\alpha_{n,\rho}-\alpha(K)|^2\right]^{1/2}
 \le\frac{C_{\alpha,\rho}}{\sqrt n}
 +\bar\alpha\sqrt{\Delta_{\rm row}^{\rm act}(n;\rho)},
\end{equation}
where $\Delta_{\rm row}^{\rm act}(n;\rho):=
\sup_{K,D}Q_{K,D}^{(n)}\{\min_i\widehat\pi_n(i)<\rho\}$.
Since $\min_i\pi_K(i)\ge2\rho$, this event implies
$\|\widehat F_n-F_K\|_1>\rho$.  Thus \eqref{eq:direct-flow-tail} gives
$\Delta_{\rm row}^{\rm act}(n;\rho)\le C_F^{(0)}e^{-nc_{F,\star}\rho^2}$ and
$r_{n,\rho}=O(n^{-1/2})$ uniformly over the active conditional laws.
\end{lemma}

\begin{proof}
For each row $i$, if $F(i),G(i)\ge\rho$, then
\[
 \sum_j\left|
 \frac{F(i,j)}{F(i)}-\frac{G(i,j)}{G(i)}\right|
 \le\frac2\rho\sum_j|F(i,j)-G(i,j)|.
\]
For stochastic matrices $P,Q$,
$|\alpha(P)-\alpha(Q)|
\le\max_i\|P(i,\cdot)-Q(i,\cdot)\|_1$; clipping is nonexpansive.  This proves
\eqref{eq:alpha-Lipschitz}.

On the row-good event,
$|\widehat\alpha_{n,\rho}-\alpha(K)|
\le2\|\widehat F_n-F_K\|_1/\rho$.  On its complement the difference is at
most $\bar\alpha$.  Therefore
\[
 \Ebf|\widehat\alpha_{n,\rho}-\alpha(K)|^2
 \le\frac4{\rho^2}\Ebf\|\widehat F_n-F_K\|_1^2
 +\bar\alpha^2\Delta_{\rm row}^{\rm act}(n;\rho).
\]
For $X_n=\|\widehat F_n-F_K\|_1\in[0,2]$, integrate the tail:
\[
 \Ebf X_n^2
 =2\int_0^2t\,Q(X_n>t)\,dt
 \le2C_F^{(0)}\int_0^\infty te^{-nc_{F,\star}t^2}\,dt
 =\frac{C_F^{(0)}}{nc_{F,\star}}.
\]
Taking square roots proves \eqref{eq:alpha-L2}.  The direct
$K$-specific exponent in \eqref{eq:direct-flow-tail}, rather than a
reference exponent clipped by an orbit penalty, is what supplies the positive
quadratic lower curvature at the origin.
\end{proof}

\paragraph{Faithful local comparison.}
Under a fixed $K$, couple two conditional paths that differ only in their
post-transition states $j$ and $j'$.  Couple the pasts identically, use maximal
coupling in the future, and use the identity coupling after meeting.  Put
\[
 I_h:=\mathbf1\{X_{r+1+h}\ne Y_{r+1+h}\},
 \qquad
 M:=\sum_{h\ge0}I_h.
\]
The indicators are nested and
\begin{equation}
\label{eq:faithful-moments}
 \Ebf M\le\frac1{1-\alpha(K)},
 \qquad
 \Ebf M^2\le\frac{1+\alpha(K)}{\{1-\alpha(K)\}^2}.
\end{equation}
Indeed,
$M^2=\sum_{h\ge0}(2h+1)\mathbf1\{M>h\}$ and
$\Pbf(M>h)\le\alpha(K)^h$.  Since
\begin{equation}
\label{eq:flow-meeting}
 \|\widehat F_n(X)-\widehat F_n(Y)\|_1\le\frac4nM,
\end{equation}
the local mean and $L^2$ flow envelopes are
\begin{equation}
\label{eq:flow-moments}
 b_{F,{\rm loc}}(n;K)=\frac4{n\{1-\alpha(K)\}},
 \qquad
 v_{F,{\rm loc}}(n;K)
 =\frac{4\sqrt{1+\alpha(K)}}{n\{1-\alpha(K)\}}.
\end{equation}

\begin{proposition}[Guarded adaptive calibration and oracle accuracy at exponential rate]\label{prop:guarded-adaptive-calibration}
Let
\[
 \overline v_{F,{\rm loc}}(n)
 :=\frac{4\sqrt{1+\alpha_\star}}
 {n(1-\alpha_\star)},
 \qquad
 \beta_{n,\rho}
 :=\frac4n+2r_{n,\rho}\overline v_{F,{\rm loc}}(n),
\]
and put
\begin{equation}
\label{eq:scale-movement}
 \overline b_{\alpha,\rho}(n)
 :=\frac{8}{\rho n(1-\alpha_\star)}
 +2\bar\alpha\Delta_{\rm row}^{\rm act}(n;\rho),
 \qquad
 \tau_{\rm scale}(n,\rho)
 :=\frac{A_q}{1-\bar\alpha}
 \overline b_{\alpha,\rho}(n),
\end{equation}
where $A_q$ is the scale-derivative constant of the noise density in the random-scale smoothing theorem of Section~2.  If
$\tau_{\rm scale}(n,\rho)<\tau_{\rm priv}$ and
\begin{equation}
\label{eq:adaptive-baseline}
 s_n\ge
 \frac{C_q\beta_{n,\rho}}
 {\tau_{\rm priv}-\tau_{\rm scale}(n,\rho)},
\end{equation}
then
\begin{equation}
\label{eq:adaptive-release}
 Y_{F,n}^{\rm raw}
 =\widehat F_n+\frac{s_n}{1-\widehat\alpha_{n,\rho}}Z
\end{equation}
has total-variation privacy level $\tau_{\rm priv}$ for every active local
comparison, uniformly over the finite-state orbit.  Every public repair has the
same guarantee.  With oracle scale
$\sigma_n^{\rm or}(K)=s_n/\{1-\alpha(K)\}$, for every fixed
$\varepsilon>0$,
\begin{equation}
\label{eq:oracle-equivalence}
 \sup_{K,D}Q_{K,D}^{(n)}\left\{
 \left|
 \frac{s_n/(1-\widehat\alpha_{n,\rho})}
 {\sigma_n^{\rm or}(K)}-1
 \right|>\varepsilon\right\}
 \le C_\varepsilon e^{-c_\varepsilon n}.
\end{equation}
Moreover, equality in \eqref{eq:adaptive-baseline} gives
\[
 s_n=\frac{4C_q}{\tau_{\rm priv}n}\{1+O(n^{-1/2})\}.
\]
\end{proposition}

\begin{proof}
Couple the two empirical flows and their guarded Dobrushin values as
$(U,A)$ and $(V,B)$.  The random-scale smoothing theorem gives
\begin{equation}
\label{eq:random-scale-driver}
\begin{aligned}
\TV\{\Law(Y_U),\Law(Y_V)\}
\le{}&\frac{C_q}{s_n}
\Ebf[\{1-\min(A,B)\}\|U-V\|_1]\\
&+\frac{A_q}{1-\bar\alpha}\Ebf|A-B|.
\end{aligned}
\end{equation}
Decompose the first expectation around $1-\alpha(K)$.  By
\eqref{eq:flow-moments},
$(1-\alpha(K))b_{F,{\rm loc}}(n;K)=4/n$.  Cauchy--Schwarz,
\eqref{eq:alpha-L2}, and the faithful second moment give
\[
 \Ebf[\{1-\min(A,B)\}\|U-V\|_1]
 \le\frac4n+2r_{n,\rho}\overline v_{F,{\rm loc}}(n)
 =\beta_{n,\rho}.
\]
On the row-good event, row normalization and the Dobrushin functional are
$2/\rho$-Lipschitz.  The local flow discrepancy is bounded by
$4M/n$, and the active orbit has gap at least $1-\alpha_\star$; the row-bad
event contributes at most $2\bar\alpha\Delta_{\rm row}^{\rm act}$.  Hence
$\Ebf|A-B|\le\overline b_{\alpha,\rho}(n)$.  Substitution in
\eqref{eq:random-scale-driver} and
\eqref{eq:adaptive-baseline} gives the privacy bound.

For the oracle-scale approximation,
\[
 \left|
 \frac{s_n/(1-\widehat\alpha_{n,\rho})}
 {s_n/(1-\alpha(K))}-1
 \right|
 \le\frac{|\widehat\alpha_{n,\rho}-\alpha(K)|}{1-\bar\alpha}.
\]
The fixed-threshold conditional concentration in the preceding lemma gives
\eqref{eq:oracle-equivalence}.  Finally, the bound in Lemma~\ref{lem:conditional-dobrushin-accuracy} is of
root-$n$ order, the row-bad term decays exponentially, and
$\overline v_{F,{\rm loc}}(n)$ is proportional to $n^{-1}$.  Substitution in
the definitions of $\beta_{n,\rho}$ and $\tau_{\rm scale}(n,\rho)$ yields
the displayed expansion of $s_n$.
\end{proof}

The three headline theorems now separate the probability demands imposed by
privacy.  Theorem~\ref{thm:trace-perturbation} constructs the reference trace
and converts local and structural path perturbations into statistic-law bounds.
Theorem~\ref{thm:privacy-amplification} identifies the resulting reduction in
the required release noise and explains why an orbit-uniform conclusion can be
reference-centered.  Theorem~\ref{thm:orbit-regenerative-stability} introduces
the stronger orbit-uniform probability theory only when the cycle laws,
cumulants, finite-horizon exponents, bridge probabilities, and adaptive scale
statistics themselves vary with the kernel.
\section{Limit laws and concentration under privacy}
\label{sec:limit-laws-privacy}

Section~\ref{sec:probabilistic-theory} constructs the mechanism-facing
probability theory: trace perturbation, privacy amplification, orbit-uniform
regenerative cumulants, conditional bridges, and guarded adaptive calibration.
We now fix one reference kernel $K_0$, one initial law $\mu_0$, and write
\[
        \Pbf_0:=\Pbf_{\mu_0,K_0}.
\]
The protected orbit determines the scale used by the mechanism, but every limit
in this section is pointwise under $\Pbf_0$; no uniform limit theorem over an
orbit or an observable class is asserted.

The substantive issue is jointness.  The statistic being released and the
quantity used to calibrate its random scale are computed from the same
occupation and transition empirical measures.  Their dependence persists in
the released law.  At a critical relative rate, scale adaptation contributes a
product of the calibration fluctuation and the independent mechanism noise,
and this term is generally non-Gaussian.  The same scale also changes the
curvature and restricted Chernoff exponents of the finite-sample concentration
bound.

\subsection{Joint regenerative limits for statistic and calibration}
\label{subsec:joint-regenerative-limit-focused}

Let $\pi_0$ be the invariant probability of $K_0$ and put
\[
        F_0(dx,dy):=\pi_0(dx)K_0(x,dy).
\]
Use the split chain and half-open cycle convention of
Section~\ref{subsec:orbit-regenerative-stability}.  Let
\[
        \tau_0^{\rm reg}<\tau_1^{\rm reg}<\cdots,
        \qquad
        \ell_j:=\tau_{j+1}^{\rm reg}-\tau_j^{\rm reg},
        \qquad
        \bar\ell_0:=\Ebf_{\rm reg}\ell_0<\infty
\]
be the post-regeneration epochs, cycle lengths, and mean cycle length.  The
first post-regeneration epoch is finite $\Pbf_0$-almost surely for every initial
law in the declared class.

Fix state observables $f_1,\ldots,f_{d_s}$ and transition observables
$g_1,\ldots,g_{d_t}$, and write $d=d_s+d_t$.  Define
\begin{equation}
\label{eq:joint-moment-vector}
H(x,y):=
\begin{pmatrix}
 f_1(x)\\[-0.2em]
 \vdots\\[-0.2em]
 f_{d_s}(x)\\[0.2em]
 g_1(x,y)\\[-0.2em]
 \vdots\\[-0.2em]
 g_{d_t}(x,y)
\end{pmatrix},
\quad
\mathbf u_0:=
\begin{pmatrix}
 \pi_0f_1\\[-0.2em]
 \vdots\\[-0.2em]
 \pi_0f_{d_s}\\[0.2em]
 F_0g_1\\[-0.2em]
 \vdots\\[-0.2em]
 F_0g_{d_t}
\end{pmatrix},
\quad
\mathbf U_n:=\frac1n\sum_{t=0}^{n-1}H(X_t,X_{t+1}).
\end{equation}
Collect the centered cycle rewards $\widetilde R_{0,h,j}$ for these observables
in the vector
\begin{equation}
\label{eq:joint-cycle-vector}
        \boldsymbol\Xi_j
        :=\sum_{t=\tau_j^{\rm reg}}^{\tau_{j+1}^{\rm reg}-1}
        \{H(X_t,X_{t+1})-\mathbf u_0\},
\end{equation}
and let
\begin{equation}
\label{eq:maximal-partial-cycle}
        M_j:=\max_{0\le r\le\ell_j}
        \left\|
        \sum_{t=\tau_j^{\rm reg}}^{\tau_j^{\rm reg}+r-1}
        \{H(X_t,X_{t+1})-\mathbf u_0\}
        \right\|.
\end{equation}
Assume $\Ebf_{\rm reg}M_0^2<\infty$.  The exponential cycle-cost condition of
Theorem~\ref{thm:orbit-regenerative-stability}, together with a $V$-envelope
for $H$, is a sufficient condition.

Let
\[
        W_n:=\Psi(\mathbf U_n)\in\mathbb R^{d_{\rm out}},
        \qquad
        \vartheta_0:=\Psi(\mathbf u_0),
\]
where $\Psi$ is Hadamard differentiable at $\mathbf u_0$ with derivative
$\dot\Psi_0$.  Let $\widetilde a_n=\mathcal A_n(\mathbf U_n)$ be a preliminary
calibration statistic.  Suppose $c_n\to\infty$, $a_{\rm cal},b_0\in\mathbb R$, and a
continuous, not necessarily linear map
$\dot{\mathcal A}_0:\mathbb R^d\to\mathbb R$ satisfy
\begin{equation}
\label{eq:calibration-local-expansion}
 c_n\left[
 \mathcal A_n\{\mathbf u_0+n^{-1/2}z_n\}-a_{\rm cal}
 \right]
 \longrightarrow b_0+\dot{\mathcal A}_0(z)
 \qquad\text{whenever }z_n\to z.
\end{equation}
Let $\widehat a_n$ be the guarded statistic used by the mechanism and assume
\begin{equation}
\label{eq:guard-inactive-probability}
        \Pbf_0(\widehat a_n\ne\widetilde a_n)\longrightarrow0.
\end{equation}
When the population value lies on a clipping boundary, the clipping map is
included in $\mathcal A_n$ and in its directional derivative rather than in
\eqref{eq:guard-inactive-probability}.

\begin{theorem}[Joint regenerative limit]
\label{thm:joint-regenerative-limit-focused}
Under the preceding conditions,
\begin{equation}
\label{eq:joint-limit-focused}
\left(
 \sqrt n\{W_n-\vartheta_0\},
 c_n\{\widehat a_n-a_{\rm cal}\}
\right)
\Longrightarrow
(G_0,H_0),
\end{equation}
where
\[
        G_0=\dot\Psi_0(\mathbb G_0),
        \qquad
        H_0=b_0+\dot{\mathcal A}_0(\mathbb G_0),
        \qquad
        \mathbb G_0\sim N_d(0,\boldsymbol\Sigma_0),
\]
and
\begin{equation}
\label{eq:joint-boundary-covariance}
\boldsymbol\Sigma_0
=\frac{1}{\bar\ell_0}
\left\{
 \Ebf_{\rm reg}(\boldsymbol\Xi_0\boldsymbol\Xi_0^\top)
 +\Ebf_{\rm reg}(\boldsymbol\Xi_0\boldsymbol\Xi_1^\top)
 +\Ebf_{\rm reg}(\boldsymbol\Xi_1\boldsymbol\Xi_0^\top)
\right\}.
\end{equation}
\end{theorem}

\begin{proof}
The regenerative occupation identities give, coordinatewise,
\[
 \pi_0f_i
 =\frac{\Ebf_{\rm reg}\sum_{t=\tau_0^{\rm reg}}^{\tau_1^{\rm reg}-1}f_i(X_t)}
 {\bar\ell_0},
 \qquad
 F_0g_j
 =\frac{\Ebf_{\rm reg}\sum_{t=\tau_0^{\rm reg}}^{\tau_1^{\rm reg}-1}
 g_j(X_t,X_{t+1})}{\bar\ell_0},
\]
so $\Ebf_{\rm reg}\boldsymbol\Xi_0=0$.  The half-open convention counts every
state reward once and retains the terminal transition of each cycle.

Under the common-boundary construction used in Section~3, the $j$th marked
cycle has a representation
\[
        \mathcal C_j=\Phi(B_j,\varepsilon_j,B_{j+1}),
        \qquad
        \boldsymbol\Xi_j=\phi(B_j,\varepsilon_j,B_{j+1}),
\]
where $(B_j)$ are i.i.d. with law $\nu_\star$, the interior randomizations
$(\varepsilon_j)$ are fresh across cycles, and the two families are independent.
Thus $(\boldsymbol\Xi_j)$ is stationary and one-dependent.  Example
\ref{ex:two-state-boundary-operator} shows that the adjacent-cycle terms in
\eqref{eq:joint-boundary-covariance} can be nonzero even when the original
chain is i.i.d.

The scalar adjacent-cycle covariance already appears in the regenerative CLT
of Bednorz, {\L}atuszy\'nski, and Lata{\l}a
\cite[Eq.~(25)]{BednorzLatuszynskiLatala2008}.  To obtain the joint
covariance for the statistic and its calibration, put
\[
 \mathscr F_j:=\sigma(B_i,\varepsilon_i:i\le j-1;B_j),
 \qquad
 R_j:=\Ebf_{\rm reg}(\boldsymbol\Xi_j\mid\mathscr F_j),
\]
and
\[
        D_{j+1}:=\boldsymbol\Xi_j-R_j+R_{j+1}.
\]
Since $B_{j+1}$ is independent of $\mathscr F_j$ and
$\Ebf_{\rm reg}R_{j+1}=0$, $(D_j,\mathscr F_j)$ is a stationary ergodic
martingale-difference sequence, and
\begin{equation}
\label{eq:cycle-coboundary}
        \boldsymbol\Xi_j=D_{j+1}+R_j-R_{j+1}.
\end{equation}
A direct expansion gives
\begin{equation}
\label{eq:martingale-cycle-covariance}
\Ebf_{\rm reg}(D_1D_1^\top)
=
 \Ebf_{\rm reg}(\boldsymbol\Xi_0\boldsymbol\Xi_0^\top)
 +\Ebf_{\rm reg}(\boldsymbol\Xi_0\boldsymbol\Xi_1^\top)
 +\Ebf_{\rm reg}(\boldsymbol\Xi_1\boldsymbol\Xi_0^\top)
=: \boldsymbol\Omega_0.
\end{equation}
Square integrability gives the conditional Lindeberg condition by truncation,
and the ergodic theorem gives convergence of the conditional covariance
averages.  The martingale functional central limit theorem therefore yields
\cite{Billingsley1999Convergence}
\[
 \left\{
 J^{-1/2}\sum_{j=0}^{\lfloor Jt\rfloor-1}D_{j+1}:t\ge0
 \right\}
 \Longrightarrow
 \{\boldsymbol B_{\boldsymbol\Omega_0}(t):t\ge0\}.
\]
The coboundary in \eqref{eq:cycle-coboundary} is negligible uniformly on
compact time intervals.  Indeed,
$\Ebf\|R_0\|^2\le\Ebf\|\boldsymbol\Xi_0\|^2$, and for fixed $T$,
\[
 J^{-1/2}\max_{0\le j\le JT}\|R_j\|\longrightarrow0
 \quad\text{in probability}
\]
by the truncated-second-moment union bound.  Hence the same functional limit
holds with $D_{j+1}$ replaced by $\boldsymbol\Xi_j$.

Let $N(n)=\max\{j:\tau_j^{\rm reg}\le n\}$.  The post-regeneration cycle
lengths are i.i.d. and have mean $\bar\ell_0$, so renewal inversion gives
\[
        \frac{N(n)}n\longrightarrow\frac1{\bar\ell_0}
        \qquad\text{almost surely}.
\]
The random-time-change theorem and continuity of Brownian paths now imply
\begin{equation}
\label{eq:cycle-random-time-clt}
 \frac1{\sqrt n}\sum_{j=0}^{N(n)-1}\boldsymbol\Xi_j
 \Longrightarrow N_d(0,\boldsymbol\Omega_0/\bar\ell_0).
\end{equation}

The chronological sum decomposes as
\[
 \sum_{t=0}^{n-1}\{H(X_t,X_{t+1})-\mathbf u_0\}
 =D_n^{\rm init}+\sum_{j=0}^{N(n)-1}\boldsymbol\Xi_j+D_n^{\rm term}.
\]
The initial fragment divided by $\sqrt n$ converges almost surely to zero
because the first regeneration epoch is finite.  Moreover
$\|D_n^{\rm term}\|\le M_{N(n)}$.  Choose $C>1/\bar\ell_0$.  Then
\[
\begin{aligned}
 \Pbf_0\{\|D_n^{\rm term}\|>\varepsilon\sqrt n\}
 &\le \Pbf_0\{N(n)>Cn\}
 +(Cn+1)\Pbf_{\rm reg}\{M_0>\varepsilon\sqrt n\},
\end{aligned}
\]
and the second term converges to zero because
\[
 n\Pbf_{\rm reg}\{M_0>\varepsilon\sqrt n\}
 \le\varepsilon^{-2}\Ebf_{\rm reg}
 [M_0^2\mathbf1\{M_0>\varepsilon\sqrt n\}]
 \longrightarrow0.
\]
Combining this with \eqref{eq:cycle-random-time-clt} gives
\[
        \sqrt n(\mathbf U_n-\mathbf u_0)
        \Longrightarrow\mathbb G_0
        \sim N_d(0,\boldsymbol\Sigma_0).
\]

Set $\mathbb G_n=\sqrt n(\mathbf U_n-\mathbf u_0)$ and define
\[
 \psi_n(z)=\sqrt n[\Psi\{\mathbf u_0+n^{-1/2}z\}-\Psi(\mathbf u_0)],
\]
\[
 \phi_n(z)=c_n[\mathcal A_n\{\mathbf u_0+n^{-1/2}z\}-a_{\rm cal}].
\]
Hadamard differentiability and \eqref{eq:calibration-local-expansion} imply
that, whenever $z_n\to z$,
\[
        (\psi_n(z_n),\phi_n(z_n))
        \longrightarrow
        \{\dot\Psi_0(z),b_0+\dot{\mathcal A}_0(z)\}.
\]
The extended continuous-mapping theorem
\cite{vanDerVaart1998Asymptotic} gives the joint limit with
$\widetilde a_n$ in place of $\widehat a_n$; condition
\eqref{eq:guard-inactive-probability} and Slutsky's theorem complete the proof.
\end{proof}

\begin{remark}[Initial laws and unbounded observables]
Stationary initialization is not required.  The delayed initial reward is
negligible at the root-$n$ scale because the first regeneration epoch is finite
almost surely.  Unbounded state and transition observables are allowed whenever
\eqref{eq:maximal-partial-cycle} has a square moment.  The stronger exponential
cycle-cost condition is used only for the concentration theorem below.
\end{remark}

\subsection{Random multipliers and adaptive phase transitions}
\label{subsec:random-multiplier-phases}

Let $Z_n$ have the fixed law of a random vector $Z$ in the release space and be
independent of the complete Markov path.  Let $\widehat\omega_n>0$ be a
path-measurable random multiplier and $\omega_0>0$ a constant such that
\begin{equation}
\label{eq:random-multiplier-joint-limit}
 \left(
  \sqrt n\{W_n-\vartheta_0\},
  c_n(\widehat\omega_n-\omega_0)
 \right)
 \Longrightarrow(G_0,J_0).
\end{equation}
Let $s_n>0$ be deterministic and public, and define on the same probability
space
\begin{equation}
\label{eq:adaptive-oracle-releases}
 Y_n^{\rm ad}:=W_n+s_n\widehat\omega_nZ_n,
 \qquad
 Y_n^{\rm or}:=W_n+s_n\omega_0Z_n.
\end{equation}
Put
\begin{equation}
\label{eq:phase-ratios}
        \ell_n:=\sqrt n\,s_n,
        \qquad
        \gamma_n:=\frac{\sqrt n\,s_n}{c_n},
        \qquad
        R_n^{\rm ad}:=Y_n^{\rm ad}-\vartheta_0-s_n\omega_0Z_n.
\end{equation}
The first ratio controls the direct privacy-noise contribution; the second
controls the additional effect of estimating the multiplier.

\begin{theorem}[Phase transitions for random multipliers]
\label{thm:random-multiplier-phases}
Assume \eqref{eq:random-multiplier-joint-limit} with deterministic
$c_n>0$ satisfying $c_n\to\infty$.

\emph{(i) Direct privacy scale.}  If $\ell_n\to0$, then
$\sqrt n(Y_n^{\rm ad}-\vartheta_0)\Rightarrow G_0$.  If
$\ell_n\to\ell\in(0,\infty)$, then
\[
        \sqrt n(Y_n^{\rm ad}-\vartheta_0)
        \Longrightarrow G_0+\ell\omega_0Z.
\]
If $s_n\to0$ and $\ell_n\to\infty$, then
$(Y_n^{\rm ad}-\vartheta_0)/s_n\Rightarrow\omega_0Z$; if
$s_n\to s\in(0,\infty)$, then
$Y_n^{\rm ad}\Rightarrow\vartheta_0+s\omega_0Z$.

\emph{(ii) Adaptation around the oracle release.}  If $\gamma_n\to0$, then
$\sqrt nR_n^{\rm ad}\Rightarrow G_0$.  If
$\gamma_n\to\gamma\in(0,\infty)$, then
\begin{equation}
\label{eq:critical-adaptive-limit}
        \sqrt nR_n^{\rm ad}
        \Longrightarrow G_0+\gamma J_0Z.
\end{equation}
If $\gamma_n\to\infty$, then
\begin{equation}
\label{eq:adaptation-dominated-limit}
        \frac{c_n}{s_n}R_n^{\rm ad}
        \Longrightarrow J_0Z.
\end{equation}

\emph{(iii) Adaptive--oracle discrepancy.}  Without a phase condition,
\begin{equation}
\label{eq:adaptive-oracle-limit}
        \frac{c_n}{s_n}(Y_n^{\rm ad}-Y_n^{\rm or})
        \Longrightarrow J_0Z.
\end{equation}
\end{theorem}

\begin{proof}
Put
\[
        \mathcal L_n:=\sqrt n(W_n-\vartheta_0),
        \qquad
        \mathcal J_n:=c_n(\widehat\omega_n-\omega_0).
\]
Independence of $Z_n$ from the path gives
\[
        (\mathcal L_n,\mathcal J_n,Z_n)
        \Longrightarrow(G_0,J_0,Z),
\]
with $Z$ independent of $(G_0,J_0)$.  The exact identity
\begin{equation}
\label{eq:direct-phase-identity}
 \sqrt n(Y_n^{\rm ad}-\vartheta_0)
 =\mathcal L_n+\ell_n\omega_0Z_n+\gamma_n\mathcal J_nZ_n
\end{equation}
proves the first two direct-scale conclusions because $c_n\to\infty$ implies
$\gamma_n\to0$ whenever $\ell_n$ has a finite limit.  If
$s_n\to0$ and $\ell_n\to\infty$, then
\[
 \frac{Y_n^{\rm ad}-\vartheta_0}{s_n}
 =\frac{\mathcal L_n}{\ell_n}+\widehat\omega_nZ_n
 \Longrightarrow\omega_0Z.
\]
If $s_n\to s>0$, consistency of $W_n$ and $\widehat\omega_n$ gives the final
direct-scale limit.

For adaptation around the oracle fluctuation,
\begin{equation}
\label{eq:adaptive-phase-identity}
        \sqrt nR_n^{\rm ad}
        =\mathcal L_n+\gamma_n\mathcal J_nZ_n.
\end{equation}
This proves the first two conclusions in part (ii).  When
$\gamma_n\to\infty$,
\[
        \frac{c_n}{s_n}R_n^{\rm ad}
        =\gamma_n^{-1}\mathcal L_n+\mathcal J_nZ_n,
\]
which proves \eqref{eq:adaptation-dominated-limit}.  Finally, the random
location cancels exactly:
\[
        \frac{c_n}{s_n}(Y_n^{\rm ad}-Y_n^{\rm or})
        =\mathcal J_nZ_n.
\]
The joint convergence above proves \eqref{eq:adaptive-oracle-limit}.
\end{proof}

\begin{table}[t]
\centering
\small
\caption{Scale sequences realizing the phases of
Theorem~\ref{thm:random-multiplier-phases} when the multiplier is estimated at
rate $c_n=\sqrt n$.  The local rows are privacy-calibrated mechanisms.
For the structural rows, the smoothing bound in
Remark~\ref{rem:scale-disclosure} gives a sufficient calibration criterion.}
\label{tab:mechanism-phase-map}
\begin{tabular}{@{}p{4.1cm}p{1.6cm}p{1.5cm}p{1.5cm}p{5.6cm}@{}}
\toprule
Calibration & $s_n$ & $\ell_n$ & $\gamma_n$ & Limit regime \\
\midrule
Local comparison, fixed privacy level
& $\asymp n^{-1}$ & $\to0$ & $\to0$
& Direct privacy noise and adaptive-scale error are both negligible at the
root-$n$ scale. \\
Local comparison, $\tau_n\asymp n^{-1/2}$
& $\asymp n^{-1/2}$ & $\to\ell\in(0,\infty)$ & $\to0$
& Direct critical regime: $G_0+\ell\omega_0Z$. \\
Structural comparison, fixed feasible privacy level
& $\to s\in(0,\infty)$ & $\to\infty$ & $\to s$
& The release is noise dominated; the critical adaptive term appears only in
the oracle-coupled residual $\sqrt nR_n^{\rm ad}$. \\
Structural comparison, $\tau_n\to0$, under
the calibration criterion of Remark~\ref{rem:scale-disclosure}
& $\to\infty$ & $\to\infty$ & $\to\infty$
& Adaptation-dominated regime of
\eqref{eq:adaptation-dominated-limit}. \\
\bottomrule
\end{tabular}
\end{table}

The first row is the ordinary finite-state calibration from
Proposition~\ref{prop:guarded-adaptive-calibration}:
$s_n=4C_q\{\tau n\}^{-1}\{1+O(n^{-1/2})\}$.  Thus its direct privacy
perturbation and scale-estimation correction are invisible in the usual
root-$n$ limit.  The two local rows are privacy-calibrated mechanisms.  Under a
fixed kernel, a local change moves the guarded Dobrushin statistic by
$O(n^{-1})$; see \eqref{eq:scale-movement}.  Hence the scale term is
$O(n^{-1})$, and every level $\tau_n$ with $n\tau_n\to\infty$ is attainable.

The structural rows describe the phase limits for the indicated choices of
$s_n$.  To certify a target level by random-scale smoothing, the location and
scale terms together must fit the budget.  For a fixed pair whose limiting
multipliers differ, increasing the common baseline leaves a positive
scale-disclosure floor, as shown below.

The quantity $R_n^{\rm ad}=Y_n^{\rm ad}-\vartheta_0-s_n\omega_0Z_n$ subtracts
the unknown center and the oracle noise on the coupled probability space.  It
isolates the adaptive-scale contribution and is not, by itself, an observable
statistic or inferential pivot.  The adaptive--oracle difference in
\eqref{eq:adaptive-oracle-limit} is likewise a coupled benchmark: it uses the
oracle multiplier $\omega_0$ and the shared mechanism noise $Z_n$.

\begin{remark}[Scale disclosure under structural comparisons]
\label{rem:scale-disclosure}
Let $P_0$ and $P_1$ be two structural path laws, let $W_n$ be $\mathbb R^r$-valued
and tight under both, and suppose $\widehat\omega_n>0$ is path-measurable with
$\widehat\omega_n\to\omega_i$ in $P_i$-probability, where
$0<\omega_0\ne\omega_1<\infty$.  Let $Z$ be a nondegenerate $\mathbb R^r$-valued
noise vector independent of the path, let $s_n\to\infty$ be deterministic, and
put $Y_n=W_n+s_n\widehat\omega_nZ$.  Then
\begin{equation}
\label{eq:scale-disclosure-floor}
 \liminf_{n\to\infty}
 \TV\{\Law_{P_0}(Y_n),\Law_{P_1}(Y_n)\}
 \ge
 \TV\{\Law(\omega_0Z),\Law(\omega_1Z)\}>0.
\end{equation}
For standard Gaussian $Z$ in dimension one, the right side is
$\sup_{t>0}2|\Phi(t/\omega_0)-\Phi(t/\omega_1)|$.

\emph{Proof.}
The map $y\mapsto y/s_n$ is a measurable bijection, so it preserves total
variation.  Tightness gives $W_n/s_n\to0$ in probability, and independence of
$Z$ together with Slutsky's theorem gives
$Y_n/s_n\Rightarrow\omega_iZ$ under $P_i$.  For finite Borel measures on
$\mathbb R^r$, regularity permits the total-variation supremum to be taken over
continuous $f$ with $0\le f\le1$.  Taking limits for each such $f$ and then the
supremum proves the first inequality.  If
$\Law(\omega_0Z)=\Law(\omega_1Z)$, then $Z\overset d=cZ$ for some $c\ne1$.
Replacing $c$ by $c^{-1}$ if necessary, take $0<c<1$; iteration gives
$Z\overset d=c^kZ\to0$, contradicting nondegeneracy.\hfill$\square$

The scale term in Lemma~\ref{lem:random-scale-smoothing} is unchanged by a
common baseline:
\[
 |\log\{s_n\omega(A)\}-\log\{s_n\omega(B)\}|
 =|\log\omega(A)-\log\omega(B)|.
\]
For a target $\tau_n$, the lemma gives a sufficient criterion.  On the
declared structural couplings the location term plus
\[
 \tau_{{\rm scale},n}
 :=A_q\sup\Ebf\bigl|\log\widehat\omega_n-
                          \log\widehat\omega_n'\bigr|
\]
must be at most $\tau_n$ to certify the level by this bound.
A public multiplier makes $\tau_{{\rm scale},n}=0$.

For illustration, let
$K_\alpha=\alpha I+(1-\alpha)\mathbf1\mathbf1^\top/d$.  Its Dobrushin
coefficient is $\alpha$, so the guarded multiplier
$(1-\widehat\alpha_n)^{-1}$ has limit $(1-\alpha)^{-1}$.  A row-TV class of
radius $\eta$ around $K_{\alpha_0}$ contains
$K_{\alpha_1}$ with
$\alpha_1=\alpha_0+\eta/(1-1/d)$.  At $d=4$, $\alpha_0=0.3$, and
$\eta=0.01$, the one-dimensional Gaussian floor in
\eqref{eq:scale-disclosure-floor} is about $0.0093$.  For shrinking radii $\eta_n$ and fixed $\alpha_0<1$, the
population log-multiplier discrepancy is
$-\log\{1-\eta_n/[(1-1/d)(1-\alpha_0)]\}=O(\eta_n)$.
The fixed-pair limit~\eqref{eq:scale-disclosure-floor} gives no lower
bound uniform over these shrinking classes.  To certify a shrinking target
by random-scale smoothing one must bound both terms on the declared classes.

The obstruction is for the raw release.  A public repair can remove scale
information.  For instance, clipping centered Gaussian noise to a fixed
symmetric interval puts asymptotically equal mass at its two endpoints as
the noise scale diverges.
\end{remark}

\begin{corollary}[Hadamard directionally differentiable scale maps]
\label{cor:directional-scale-map}
Suppose Theorem~\ref{thm:joint-regenerative-limit-focused} holds.  Let $D$
be a Borel set containing $a_{\rm cal}$ with $\Pbf_0(\widehat a_n\in D)=1$
for every $n$.  Let $h_{\rm sc}:D\to(0,\infty)$ be Borel measurable and
Hadamard directionally differentiable at $a_{\rm cal}$.  If
\[
        \widehat\omega_n=h_{\rm sc}(\widehat a_n),
        \qquad
        \omega_0=h_{\rm sc}(a_{\rm cal}),
\]
then \eqref{eq:random-multiplier-joint-limit} holds with
\[
        J_0=\dot h_{{\rm sc},a_{\rm cal}}(H_0).
\]
If $h_{\rm sc}$ is differentiable, this reduces to
$J_0=h_{\rm sc}'(a_{\rm cal})H_0$.
\end{corollary}

\begin{proof}
The directional delta method
\cite{FangSantos2019Directional} applied to
$c_n(\widehat a_n-a_{\rm cal})\Rightarrow H_0$ gives
\[
 c_n\{h_{\rm sc}(\widehat a_n)-h_{\rm sc}(a_{\rm cal})\}
 \Longrightarrow\dot h_{{\rm sc},a_{\rm cal}}(H_0).
\]
Applying the extended continuous-mapping theorem jointly with the first
coordinate of \eqref{eq:joint-limit-focused} proves the claim.
\end{proof}

The general multiplier formulation is important for the principal finite-state
application.  The reciprocal-gap map $a\mapsto(1-a)^{-1}$ is smooth on the
guarded range, but the empirical Dobrushin functional that produces $a$ is a
maximum of absolute row differences and is generally only Hadamard
directionally differentiable at ties.  The directional calibration limit is
therefore formed before the smooth reciprocal-gap map is applied.

\subsection{Cumulants and concentration under privacy}
\label{subsec:private-concentration-focused}

Let $\varphi$ be a scalar state observable, scalar transition observable, or a
fixed scalar projection of a finite-dimensional additive vector, and write
\begin{equation}
\label{eq:additive-centered-statistic}
 W_n=\vartheta_0+\frac1nS_n(\varphi),
\end{equation}
where $S_n(\varphi)$ is centered under $(\pi_0,F_0)$.  The fixed-law part of
Theorem~\ref{thm:orbit-regenerative-stability} gives constants
$\lambda_\star>0$, $c_\Lambda<\infty$, $A_0\ge1$, and a convex $C^3$ function
$\Lambda_0$ on $[-\lambda_\star,\lambda_\star]$ such that
\begin{equation}
\label{eq:fixed-law-cumulant-input}
 \Lambda_0(0)=\Lambda_0'(0)=0,
 \qquad
 \Lambda_0''(0)=\sigma_{0,\varphi}^2,
 \qquad
 0\le\Lambda_0(\lambda)\le c_\Lambda\lambda^2,
\end{equation}
and
\begin{equation}
\label{eq:fixed-law-mgf-input}
        \Ebf_0e^{\lambda S_n(\varphi)}
        \le A_0e^{n\Lambda_0(\lambda)},
        \qquad |\lambda|\le\lambda_\star.
\end{equation}
For arbitrary initial laws, use Corollary~\ref{cor:admissible-initial-laws}.

Let $Z$ be centered, scalar, and independent of the path.  Put
\[
        \psi_Z(u):=\log\Ebf e^{uZ},
        \qquad
        \mathcal D_Z:=\{u:\psi_Z(u)<\infty\},
\]
and assume $\mathcal D_Z$ contains an open interval about zero.  For a
deterministic scale $s\ge0$, define
\begin{equation}
\label{eq:private-cumulant-definitions}
\begin{aligned}
 \mathcal D_{n,s}^{+}
 &:=\{\lambda\in[0,\lambda_\star]:\lambda ns\in\mathcal D_Z\},\\
 \mathcal D_{n,s}^{-}
 &:=\{\lambda\in[0,\lambda_\star]:-\lambda ns\in\mathcal D_Z\},\\
 \Lambda_{n,s}^{+}(\lambda)
 &:=\Lambda_0(\lambda)+\frac1n\psi_Z(\lambda ns),\\
 \Lambda_{n,s}^{-}(\lambda)
 &:=\Lambda_0(-\lambda)+\frac1n\psi_Z(-\lambda ns),\\
 I_{n,s}^{\pm}(t)
 &:=\sup_{\lambda\in\mathcal D_{n,s}^{\pm}}
 \{\lambda t-\Lambda_{n,s}^{\pm}(\lambda)\}.
\end{aligned}
\end{equation}

\begin{theorem}[Private cumulant and concentration bounds]
\label{thm:private-concentration-focused}
Let $\sigma_n^{\rm or}\ge0$ be deterministic and let
$\widehat\sigma_n\ge0$ be finite and measurable with respect to
$\mathcal G_n:=\sigma(X_0,\ldots,X_n)$.  Put
$Y_n^{\rm or}=W_n+\sigma_n^{\rm or}Z$ and
$Y_n^{\rm ad}=W_n+\widehat\sigma_nZ$.

\emph{(i) Oracle scale.}  For $t\ge0$,
\begin{equation}
\label{eq:oracle-private-tails}
 \Pbf_0\{\pm(Y_n^{\rm or}-\vartheta_0)\ge t\}
 \le A_0e^{-nI_{n,\sigma_n^{\rm or}}^{\pm}(t)}.
\end{equation}

\emph{(ii) Public guard.}  If
$0\le\widehat\sigma_n\le\overline\sigma_n$ almost surely for a deterministic
public scale, then
\begin{equation}
\label{eq:guarded-private-tails}
 \Pbf_0\{\pm(Y_n^{\rm ad}-\vartheta_0)\ge t\}
 \le A_0e^{-nI_{n,\overline\sigma_n}^{\pm}(t)}.
\end{equation}

\emph{(iii) Oracle-refined adaptive bound.}  Suppose $\sigma_n^{\rm or}>0$.
For $0<\varepsilon<1$, let
\[
 \mathcal E_{n,\varepsilon}
 :=\left\{\left|\widehat\sigma_n/\sigma_n^{\rm or}-1\right|
 \le\varepsilon\right\},
 \qquad
 \mathcal C_n(\varepsilon):=\Pbf_0(\mathcal E_{n,\varepsilon}^c).
\]
Then
\begin{equation}
\label{eq:adaptive-private-tails}
 \Pbf_0\{\pm(Y_n^{\rm ad}-\vartheta_0)\ge t\}
 \le A_0e^{-nI_{n,(1+\varepsilon)\sigma_n^{\rm or}}^{\pm}(t)}
 +\mathcal C_n(\varepsilon),
\end{equation}
and, charging calibration failure once,
\begin{equation}
\label{eq:adaptive-private-two-sided}
\begin{aligned}
 \Pbf_0\{|Y_n^{\rm ad}-\vartheta_0|\ge t\}
 \le{}&A_0e^{-nI_{n,(1+\varepsilon)\sigma_n^{\rm or}}^{+}(t)}
 +A_0e^{-nI_{n,(1+\varepsilon)\sigma_n^{\rm or}}^{-}(t)}\\
 &+\mathcal C_n(\varepsilon).
\end{aligned}
\end{equation}
\end{theorem}

\begin{proof}
For the oracle release, independence gives, for
$\lambda\in\mathcal D_{n,\sigma_n^{\rm or}}^+$,
\[
\begin{aligned}
 \Ebf_0e^{\lambda n(Y_n^{\rm or}-\vartheta_0)}
 &=\Ebf_0e^{\lambda S_n(\varphi)}
   \Ebf e^{\lambda n\sigma_n^{\rm or}Z}\\
 &\le A_0\exp\left[
 n\Lambda_0(\lambda)+\psi_Z(\lambda n\sigma_n^{\rm or})
 \right].
\end{aligned}
\]
The lower-tail calculation uses $-\lambda$.  Markov's inequality followed by
optimization over the corresponding domain proves
\eqref{eq:oracle-private-tails}.

For the adaptive release, condition on the path sigma-field $\mathcal G_n$:
\begin{equation}
\label{eq:conditional-noise-mgf}
 \Ebf[e^{\lambda n\widehat\sigma_nZ}\mid\mathcal G_n]
 =\exp\{\psi_Z(\lambda n\widehat\sigma_n)\}.
\end{equation}
Because $Z$ is centered, convexity of $\psi_Z$ implies that
$u\mapsto\psi_Z(u)$ and $u\mapsto\psi_Z(-u)$ are nondecreasing for $u\ge0$.
Under the public guard,
\[
 \psi_Z(\pm\lambda n\widehat\sigma_n)
 \le\psi_Z(\pm\lambda n\overline\sigma_n)
\]
whenever the right side is finite.  Combining this pathwise inequality with
\eqref{eq:fixed-law-mgf-input} and optimizing proves
\eqref{eq:guarded-private-tails}.  This conditioning step is what makes the
argument valid although $W_n$ and $\widehat\sigma_n$ are dependent.

On $\mathcal E_{n,\varepsilon}$,
$\widehat\sigma_n\le(1+\varepsilon)\sigma_n^{\rm or}$.  Repeat
\eqref{eq:conditional-noise-mgf} on that event and drop the event indicator only
after this pathwise scale replacement.  For every admissible $\lambda$,
\[
\begin{aligned}
 &\Pbf_0\{Y_n^{\rm ad}-\vartheta_0\ge t,
          \mathcal E_{n,\varepsilon}\}\\
 &\quad\le A_0\exp\left[-n\left\{
 \lambda t-\Lambda_0(\lambda)
 -\frac1n\psi_Z(\lambda n(1+\varepsilon)\sigma_n^{\rm or})
 \right\}\right].
\end{aligned}
\]
Optimization and addition of
$\Pbf_0(\mathcal E_{n,\varepsilon}^c)$ prove the one-sided upper bound; the
lower tail is identical.  Intersect both tail events with the same good event
and add its complement only once to obtain
\eqref{eq:adaptive-private-two-sided}.
\end{proof}

\begin{corollary}[Variance curvature and the adaptive variance]
\label{cor:private-variance-curvature}
Assume $v_Z=\operatorname{Var}(Z)<\infty$.  Then
\begin{equation}
\label{eq:oracle-private-curvature}
 \left\{\Lambda_{n,\sigma_n^{\rm or}}^{+}\right\}''(0)
 =\sigma_{0,\varphi}^2+n(\sigma_n^{\rm or})^2v_Z.
\end{equation}
If the displayed variances are finite, then
\begin{equation}
\label{eq:adaptive-variance-identity}
 \operatorname{Var}_0(Y_n^{\rm ad})
 =\operatorname{Var}_0(W_n)+v_Z\Ebf_0\widehat\sigma_n^2.
\end{equation}
Consequently, if $\sigma_n^{\rm or}>0$ for all sufficiently large $n$ and
\[
 n\operatorname{Var}_0(W_n)\to\sigma_{0,\varphi}^2,
 \qquad
 n(\sigma_n^{\rm or})^2\to q_\sigma,
 \qquad
 \Ebf_0\left|\widehat\sigma_n/\sigma_n^{\rm or}-1\right|^2\to0,
\]
then
\[
 n\operatorname{Var}_0(Y_n^{\rm ad})
 \longrightarrow\sigma_{0,\varphi}^2+q_\sigma v_Z.
\]
\end{corollary}

\begin{proof}
Differentiate the private cumulant in
\eqref{eq:private-cumulant-definitions} twice at zero and use
$\psi_Z''(0)=v_Z$ to obtain \eqref{eq:oracle-private-curvature}.  Conditional on
$\mathcal G_n$, the release has mean $W_n$ and variance
$v_Z\widehat\sigma_n^2$; the law of total variance gives
\eqref{eq:adaptive-variance-identity}.  The final limit follows by writing
$\widehat\sigma_n=\sigma_n^{\rm or}R_n$ and using $\Ebf_0R_n^2\to1$.
\end{proof}

For Gaussian $Z$, the privacy term in the cumulant is exactly quadratic:
\[
 \frac1n\psi_Z(\lambda n\sigma_n^{\rm or})
 =\frac12n(\sigma_n^{\rm or})^2v_Z\lambda^2.
\]
Thus $n(\sigma_n^{\rm or})^2$ is the concentration-phase parameter.  A
vanishing value leaves the restricted exponent unchanged, a finite positive
limit adds a fixed quadratic penalty, and divergence of this parameter moves
the release to a privacy-dominated concentration scale.  When a local privacy
scale is proportional to $\{n\tau_{{\rm priv},n}\}^{-1}$ and
$\tau_{{\rm priv},n}$ is proportional to $n^{-\chi}$, the transition occurs at
$\chi=1/2$.

The next section uses \eqref{eq:joint-limit-focused},
\eqref{eq:critical-adaptive-limit}, and
\eqref{eq:oracle-private-curvature} to compare admissible release coordinates.
The probabilistic calibration fixes the scale; the decoder then determines how
that scale is converted into privacy-induced covariance.
\section{Markovian examples and admissible release design}
\label{sec:release-design-examples}

Sections~\ref{sec:probabilistic-theory}--\ref{sec:limit-laws-privacy}
separate the two probability questions that determine a private Markov
release.  The trace and regenerative theory determine a valid privacy scale;
the fixed-law limit theory determines the first-order contribution of that
scale.  A third choice remains: the coordinate system in which noise is added
and the public map that returns the raw output to an admissible release class.
Admissible coordinates reshape both the privacy envelope and the released
perturbation.  The results below distinguish common-scale covariance
contraction from comparisons after mechanism-specific privacy calibration.
They are not assertions of statistical efficiency in the Le~Cam sense.

\subsection{Admissible coordinates and privacy-induced covariance}
\label{subsec:admissible-coordinate-design}

Let $\Theta\subset\mathbb R^r$ be locally contained in
$\theta_0+\mathsf T$, where $\mathsf T$ is a linear subspace, and suppose
\[
        a_n(W_n-\theta_0)\Longrightarrow G_0,
        \qquad G_0\in\mathsf T\quad\text{almost surely},
        \qquad a_n\to\infty.
\]
Let $Z_n\Rightarrow Z$, independently of the data for every $n$, with
$\Ebf Z=0$ and $\operatorname{Cov}(Z)=\Omega_Z$, and suppose
$a_n\sigma_n\to\lambda\in[0,\infty)$.

A direct design adds noise in the ambient coordinates and applies a public
repair $R$.  A score design uses a local coordinate map $S$ and an admissible
decoder $H$ satisfying $H\circ S=\operatorname{id}$ near $\theta_0$.

\begin{theorem}[Admissible coordinates and privacy-induced covariance]
\label{thm:admissible-coordinate-covariance}
Assume that $R$ is differentiable at $\theta_0$, equals the identity on
$\Theta$ near $\theta_0$, and satisfies
\[
        DR(\theta_0)h=h\qquad(h\in\mathsf T).
\]
Put $P_R=DR(\theta_0)$.  If $S$ and $H$ are differentiable at $\theta_0$ and
$s_0=S(\theta_0)$, and if
\[
        DH(s_0)DS(\theta_0)h=h\qquad(h\in\mathsf T),
\]
then
\begin{align}
 a_n\{R(W_n+\sigma_nZ_n)-\theta_0\}
 &\Longrightarrow G_0+\lambda P_RZ,                                    \label{eq:direct-coordinate-limit}\\
 a_n\bigl[H\{S(W_n)+\sigma_nZ_n\}-\theta_0\bigr]
 &\Longrightarrow G_0+\lambda DH(s_0)Z.                               \label{eq:score-coordinate-limit}
\end{align}
When the limiting variables have finite second moments, the covariance added
by privacy is, respectively,
\[
        \lambda^2P_R\Omega_ZP_R^\top
        \quad\text{and}\quad
        \lambda^2DH(s_0)\Omega_ZDH(s_0)^\top.
\]
Thus the score design adds no more privacy-induced covariance whenever
\[
        DH(s_0)\Omega_ZDH(s_0)^\top
        \preceq P_R\Omega_ZP_R^\top.
\]
\end{theorem}

\begin{proof}
Differentiability of $R$ and the stated tangent identity give
\[
 a_n\{R(W_n+\sigma_nZ_n)-\theta_0\}
 =P_R\{a_n(W_n-\theta_0)+a_n\sigma_nZ_n\}+o_{\Pbf}(1),
\]
and the first limit follows by joint convergence.  For the score construction,
expand $S$ at $\theta_0$ and $H$ at $s_0$; the stated derivative identity
reduces the data fluctuation to $G_0$ and yields
\eqref{eq:score-coordinate-limit}.  Independence and centering of $Z$
eliminate the cross-covariance.
\end{proof}

\begin{remark}[Common scale, matched privacy, and deterministic bias]
\label{rem:matched-privacy-bias-focused}
A floor, guard, clipping threshold, or ridge parameter may change the
zero-noise target, the modulus used to calibrate privacy, and the decoder
derivative simultaneously.  A common-scale comparison isolates the coordinate
contraction.  A matched-privacy comparison must instead substitute each
mechanism's own pre-noise envelope and public guard.  The two conclusions need
not agree.  The interior no-floor comparison below is the common-scale
endpoint; without a floor the score map has no finite global modulus, so that
comparison has no global-modulus calibrated counterpart.
\end{remark}

\subsection{Transition flows: softmax and projection}
\label{subsec:transition-flow-design}

Let $E=\{1,\ldots,d\}$, put $m=d^2$, and let
$F_0\in\operatorname{int}(\Delta_m)$ be the stationary transition flow.  Write
\[
        \mathsf H=\{h\in\mathbb R^m:\mathbf1^\top h=0\},
        \qquad
        P_{\mathsf H}=I_m-m^{-1}\mathbf1\mathbf1^\top.
\]
Theorem~\ref{thm:joint-regenerative-limit-focused}, applied to transition
indicators, gives
\[
        \sqrt n(\widehat F_n-F_0)\Longrightarrow\mathbb G_{F,0},
        \qquad \mathbb G_{F,0}\in\mathsf H\quad\text{almost surely}.
\]

\begin{theorem}[Projection and exact log-score/softmax releases]
\label{thm:flow-projection-softmax}
Let $Z\sim N_m(0,I_m)$ be independent of the chain and suppose
$\sqrt n\,\sigma_n\to\lambda\in[0,\infty)$.  Define
\[
        F_n^{\rm proj}=\Pi_{\Delta_m}(\widehat F_n+\sigma_nZ)
\]
and, whenever $\widehat F_n$ is strictly positive,
\[
        F_n^{\rm sm}=\softmax\{\log\widehat F_n+\sigma_nZ\},
\]
extending the second map by any fixed public rule on the complementary event.
If that event has probability tending to zero, then
\begin{align}
 \sqrt n(F_n^{\rm proj}-F_0)
 &\Longrightarrow \mathbb G_{F,0}+\lambda P_{\mathsf H}Z,              \label{eq:projection-flow-limit}\\
 \sqrt n(F_n^{\rm sm}-F_0)
 &\Longrightarrow \mathbb G_{F,0}+\lambda J_{F_0}Z,                   \label{eq:softmax-flow-limit}
\end{align}
where
\[
        J_{F_0}=\operatorname{diag}(F_0)-F_0F_0^\top.
\]
Moreover,
\[
        J_{F_0}^2\prec P_{\mathsf H}
        \qquad\text{on }\mathsf H.
\]
Consequently, when $\lambda>0$, the exact log-score/softmax design has strictly
smaller privacy-induced limiting covariance at the same first-order noise scale
in every nonzero tangent direction.
\end{theorem}

\begin{proof}
Because $F_0$ is interior, Euclidean projection onto the simplex is locally
projection onto the mass-one affine hyperplane, with derivative
$P_{\mathsf H}$.  For the score construction, put
$D_0=\operatorname{diag}(F_0)$.  The derivatives of componentwise logarithm
and softmax are $D_0^{-1}$ and $J_{F_0}$, and for $h\in\mathsf H$,
\[
        J_{F_0}D_0^{-1}h=h-F_0(\mathbf1^\top h)=h.
\]
The two limits follow from
Theorem~\ref{thm:admissible-coordinate-covariance}.  On $\mathsf H$,
$J_{F_0}$ is positive definite and all its eigenvalues lie in $(0,1)$, which
gives $J_{F_0}^2\prec P_{\mathsf H}$.
\end{proof}

The common-scale theorem does not by itself compare mechanisms calibrated
separately to the same privacy level.  The next result performs the
first-order output-level accounting.

\begin{proposition}[Output-level accounting under Euclidean first-order calibration]
\label{prop:flow-output-accounting}
Let $J=J_{F_0}$, let $J_{\mathsf H}=J|_{\mathsf H}$, and let
$0<\mu_{\min}\le\mu_{\max}$ be its extreme eigenvalues.
\begin{enumerate}[label={\rm(\roman*)}]
\item For $F,G\in\operatorname{int}\Delta_m$, $\sigma>0$, and
$Z\sim N_m(0,I_m)$,
\[
 \TV\{\Law\,\softmax(\log F+\sigma Z),
       \Law\,\softmax(\log G+\sigma Z)\}
 =2\Phi\left(\frac{\|P_{\mathsf H}(\log F-\log G)\|_2}{2\sigma}\right)-1.
\]
\item On a compact neighborhood $N\subset\operatorname{int}\Delta_m$ of
$F_0$,
\[
 \|P_{\mathsf H}(\log F-\log G)\|_2
 =\|J_{\mathsf H}^{-1}(F-G)\|_2
   +O\{r_N\|F-G\|_2\},
 \qquad r_N=\sup_{F\in N}\|F-F_0\|_2.
\]
Thus, to first order at $F_0$, the softmax output has the same privacy geometry
and covariance as a direct Gaussian release shaped by $J$.
\item Let
\[
 b_{\rm pr}=\sup\Ebf\|\Delta\|_2,
 \qquad
 b_{\rm sm}=\sup\Ebf\|J_{\mathsf H}^{-1}\Delta\|_2,
\]
where the suprema use the same comparison pairs and couplings.  Under the
corresponding first-order Gaussian calibrations,
$\sigma_{\rm sm}=L\sigma_{\rm pr}$ with
\[
 L=\frac{b_{\rm sm}}{b_{\rm pr}}
 \in[\mu_{\max}^{-1},\mu_{\min}^{-1}].
\]
For a unit $J_{\mathsf H}$-eigenvector $v$ with eigenvalue $\mu$,
\[
 v^\top\Sigma_{\rm sm}v=(L\mu)^2v^\top\Sigma_{\rm pr}v.
\]
Hence the Euclidean envelope rules out a strict Loewner improvement after
separate first-order calibration.  If $F_0$ is uniform, the two covariance
contributions coincide.  Otherwise the directional ratios straddle one for an
interior value of $L$; at the endpoints one may obtain only a weak ordering.
\end{enumerate}
\end{proposition}

\begin{proof}
Softmax is invariant under addition of a multiple of $\mathbf1$ and is a Borel
bijection from $\mathsf H$ to $\operatorname{int}\Delta_m$, with inverse
$F\mapsto P_{\mathsf H}\log F$.  Total variation is invariant under this
bijection, and the projected score is Gaussian on $\mathsf H$, which proves
(i).  The mean-value theorem and
$J\operatorname{diag}(F_0)^{-1}h=h$ for $h\in\mathsf H$ prove (ii).  Finally,
\[
 \mu_{\max}^{-1}\|\Delta\|_2
 \le\|J_{\mathsf H}^{-1}\Delta\|_2
 \le\mu_{\min}^{-1}\|\Delta\|_2,
\]
and the covariance matrices are
$\sigma_{\rm sm}^2J^2$ and $\sigma_{\rm pr}^2P_{\mathsf H}$, proving (iii).
\end{proof}

For log-loss, unregularized projection is not a finite-risk benchmark.  Fix
$0<\delta<F_{\min}:=\min_aF_0(a)$ and let
\[
 \Delta_m^\delta=\{p\in\Delta_m:p_a\ge\delta\ \text{for every }a\},
\]
with Euclidean projection $\Pi_{\Delta_m^\delta}$.

\begin{proposition}[Forward log-loss and small-noise scalar risk]
\label{prop:flow-risk-comparison}
Let $F\in\operatorname{int}\Delta_m$, $\sigma>0$, and
$Z\sim N_m(0,I_m)$.
\begin{enumerate}[label={\rm(\roman*)}]
\item If $G=\softmax(\log F+\sigma Z)$, then
\[
 \Ebf\,\KL(F\|G)=\Ebf\log\sum_bF_be^{\sigma Z_b}\le\frac{\sigma^2}{2}.
\]
Unregularized Euclidean projection reaches the simplex boundary with positive
probability, and therefore
\[
 \Ebf\,\KL\{F\|\Pi_{\Delta_m}(F+\sigma Z)\}=\infty.
\]
\item Put $D=\operatorname{diag}(F_0)$.  As $\sigma\downarrow0$,
\begin{align*}
 \Ebf\,\KL\{F_0\|\Pi_{\Delta_m^\delta}(F_0+\sigma Z)\}
 &=\frac{\sigma^2}{2}\operatorname{tr}(D^{-1}P_{\mathsf H})+O(\sigma^3),\\
 \Ebf\,\KL\{F_0\|\softmax(\log F_0+\sigma Z)\}
 &=\frac{\sigma^2}{2}(1-\|F_0\|_2^2)+O(\sigma^4),\\
 \Ebf\|\Pi_{\Delta_m^\delta}(F_0+\sigma Z)-F_0\|_2^2
 &=\sigma^2(m-1)+O(\sigma^3),\\
 \Ebf\|\softmax(\log F_0+\sigma Z)-F_0\|_2^2
 &=\sigma^2\operatorname{tr}(J^2)+O(\sigma^4).
\end{align*}
\item In the calibration of Proposition~\ref{prop:flow-output-accounting}, the
ratios of the leading quadratic-KL and Euclidean coefficients are
\[
 \frac{L^2(1-\|F_0\|_2^2)}
 {(1-m^{-1})\sum_aF_0(a)^{-1}},
 \qquad
 \frac{L^2\operatorname{tr}(J^2)}{m-1}.
\]
\end{enumerate}
\end{proposition}

\begin{proof}
For (i), write $S=\sum_bF_be^{\sigma Z_b}$.  Then
$\KL(F\|G)=-\sigma\sum_aF_aZ_a+\log S$, and Jensen's inequality gives the
bound after taking expectations.  Euclidean projection sets a coordinate to
zero on an event of positive Gaussian probability.  For (ii), away from an
exponentially small boundary event, positive projection equals
$F_0+\sigma P_{\mathsf H}Z$; Taylor expansion of forward KL gives the first and
third displays.  The softmax expansion has derivative $J$, and its cubic
expectation vanishes by Gaussian symmetry; bounded higher derivatives give the
$O(\sigma^4)$ remainders.  For (iii), $J=D-F_0F_0^\top$ and
$D^{-1}F_0=\mathbf1$ give $JD^{-1}J=J$, since $J\mathbf1=0$.  Thus
$\operatorname{tr}(D^{-1}J^2)=\operatorname{tr}(J)=1-\|F_0\|_2^2$.
The remaining identities are
$\operatorname{tr}(D^{-1}P_{\mathsf H})=(1-m^{-1})\sum_aF_0(a)^{-1}$
and $\operatorname{tr}(P_{\mathsf H})=m-1$.
\end{proof}

For the $d=4$ family used in Appendix~\ref{app:simulation}, the local
comparison under the displayed faithful Dobrushin coupling has first-order
flow increment
\begin{equation}
\label{eq:local-flow-increment}
 n\Delta
 =e_{xj}-e_{xj'}+N(e_{jj}-e_{j'j'})+e_{jU}-e_{j'U},
 \qquad \Pbf(N=k)=(1-\alpha)\alpha^k,
\end{equation}
where $U$ is uniform on the four states.  For a structural tangent $B$ whose
rows lie in the row-TV unit tangent polytope, put
$c_i(B)=\sum_rB(r,i)$.  The stationary-flow derivative per unit tangent radius
is
\begin{equation}
\label{eq:structural-flow-increment}
 \dot F_B(i,k)
 =\frac{c_i(B)K_0(i,k)}{4(1-\alpha)}+\frac{B(i,k)}4.
\end{equation}
The local envelopes below maximize the expected norms of
\eqref{eq:local-flow-increment}; the structural envelopes maximize the norms of
\eqref{eq:structural-flow-increment} over the $12^4$ products of row-extreme
directions.  For the paper's standing $\ell^1$ calibration, the raw log-score modulus is
$\|D_0^{-1}\Delta\|_1$; Proposition~\ref{prop:flow-output-accounting}
uses the quotient-score Euclidean norm $\|J_{\mathsf H}^{-1}\Delta\|_2$.
Pointwise,
\[
 F_{\max}^{-1}\le
 \frac{\|D_0^{-1}\Delta\|_1}{\|\Delta\|_1}
 \le F_{\min}^{-1}.
\]
Since $J_{F_0}=D_0-F_0F_0^\top$ is a rank-one downdate of $D_0$,
interlacing gives $\mu_{\max}\le F_{\max}$, with equality when the largest
flow value is attained at least twice.  Thus the Euclidean conclusion in
Proposition~\ref{prop:flow-output-accounting}(iii) has no general $\ell^1$
analogue.  In the symmetric family below, both the largest and smallest flow
values have multiplicity, so the corresponding endpoint intervals coincide.

Table~\ref{tab:flow-first-order-risk} reports the resulting \emph{small-noise
leading coefficients}.  The local columns use sufficient scales from the
displayed coupling, not privacy-optimal Wasserstein envelopes.  The structural
columns are the exact first-order maxima over the displayed tangent class.

\begin{table}[t]
\centering
\small
\caption{Small-noise leading risk ratios (softmax/positive projection).  The
first block uses the $\ell^1$ envelope that is the paper's standing privacy
calibration; the second uses the Euclidean envelope of
Proposition~\ref{prop:flow-output-accounting}.  Each threshold is the value of
$L$ below which softmax has the smaller leading coefficient.}
\label{tab:flow-first-order-risk}
\resizebox{\textwidth}{!}{%
\begin{tabular}{c c c c c c c c c c}
\toprule
 & & \multicolumn{2}{c}{Thresholds for $L$}
 & \multicolumn{3}{c}{Local (Dobrushin coupling)}
 & \multicolumn{3}{c}{Structural (tangent class)}\\
\cmidrule(lr){3-4}\cmidrule(lr){5-7}\cmidrule(lr){8-10}
$\alpha$ & $[\mu_{\max}^{-1},\mu_{\min}^{-1}]$
& quad.\ KL & Eucl. & $L$ & quad.\ KL & Eucl. & $L$ & quad.\ KL & Eucl.\\
\midrule
\multicolumn{10}{l}{\emph{$\ell^1$ coupling envelopes (standing calibration)}}\\
0.1 & $[12.31,17.78]$ & 16.22 & 15.82 & 16.84 & 1.078 & 1.134 & 16.55 & 1.041 & 1.095\\
0.2 & $[10.00,20.00]$ & 16.80 & 15.32 & 17.78 & 1.120 & 1.346 & 17.14 & 1.041 & 1.252\\
0.3 & $[8.42,22.86]$  & 17.71 & 14.61 & 18.82 & 1.130 & 1.660 & 17.78 & 1.008 & 1.481\\
\addlinespace
\multicolumn{10}{l}{\emph{Euclidean coupling envelopes (Proposition~\ref{prop:flow-output-accounting})}}\\
0.1 & $[12.31,17.78]$ & 16.22 & 15.82 & 16.85 & 1.079 & 1.135 & 14.75 & 0.827 & 0.869\\
0.2 & $[10.00,20.00]$ & 16.80 & 15.32 & 17.53 & 1.089 & 1.309 & 14.14 & 0.709 & 0.852\\
0.3 & $[8.42,22.86]$  & 17.71 & 14.61 & 18.27 & 1.065 & 1.564 & 13.81 & 0.608 & 0.894\\
\bottomrule
\end{tabular}}
\end{table}

Under the $\ell^1$ envelopes used throughout the paper, softmax has larger
leading quadratic-KL and Euclidean risks in both comparison classes; the
structural quadratic-KL ratios are nevertheless close to one.  Under the
Euclidean envelopes of Proposition~\ref{prop:flow-output-accounting}, softmax
has smaller structural leading risks and larger local ones.  Thus the
separately calibrated ranking depends on the envelope norm as well as the
comparison class.  Finite-noise comparisons, including their dependence on the
public positivity floor, are reported in Appendix~\ref{app:numerical-supplement}.

\subsection{Stable autoregression}
\label{subsec:focused-ar-example}

For the stable AR$(p)$ companion recursion $Y_{t+1}=F_\phi Y_t+G\varepsilon_{t+1}$,
choose a quadratic Lyapunov norm
$\|y\|_\star=(y^\top P y)^{1/2}$ with $\alpha_{\rm AR}=\|F_0\|_\star<1$.
On a public structural class with $\sup_t(\Ebf\|Y_t\|_\star^2)^{1/2}
\le\overline M_Y$ uniformly, put
$\eta_{\rm AR}(F,\nu)=\|F-F_0\|_\star\overline M_Y
+\|G\|_\star W_{1,|\cdot|}(\nu,\nu_0)$.
Start the chains together and optimally couple the innovations at each step.
Inserting $F_0Y_t$ gives $u_{t+1}\le\alpha_{\rm AR}u_t+\eta_{\rm AR}(F,\nu)$
for $u_t=\Ebf\|Y_t-Y_t^0\|_\star$, hence
\begin{equation}
\label{eq:focused-ar-trace}
        \Ebf\|Y_t-Y_t^0\|_\star
        \le \eta_{\rm AR}(F,\nu)
        \frac{1-\alpha_{\rm AR}^t}{1-\alpha_{\rm AR}}.
\end{equation}
Fix a public clipping radius $R>0$ and ridge parameter $\lambda_{\rm ridge}>0$.
Project $Y_t$ onto the radius-$R$ ball in
$\|\cdot\|_\star$ to obtain $a_t$.  Average the moment pairs
$(a_ta_t^\top,a_t e_1^\top a_{t+1})$ over $0\le t<n$ to obtain
$(\widehat\Sigma,\widehat r)$, where $e_1$ is the first coordinate vector.
Put $c_P=\lambda_{\min}(P)^{-1/2}$, $g_P=(e_1^\top P^{-1}e_1)^{1/2}$ and
$d_t=\|Y_t-Y_t^0\|_\star$.  Projection is nonexpansive, so subtracting
one factor at a time bounds the product differences by $2c_P^2R\,d_t$ in
Frobenius norm and $c_Pg_PR(d_t+d_{t+1})$ in Euclidean norm.  Thus
$L_\Phi=R(2c_P^2+c_Pg_P)$ in the sum norm.  The ridge statistic is
$\widetilde\phi_n=\Psi_{\rm ridge}(\widehat\Sigma,\widehat r)$, where
$\Psi_{\rm ridge}(A,b)=(A+\lambda_{\rm ridge} I_p)^{-1}b$.  Since $\widehat\Sigma\succeq0$ and
$\|\widehat r\|_2\le B_R:=c_Pg_PR^2$, the resolvent identity gives
\[
 \|\Psi_{\rm ridge}(A,b)-\Psi_{\rm ridge}(A',b')\|_1
 \le\sqrt p\{\lambda_{\rm ridge}^{-1}\|b-b'\|_2+
 B_R\lambda_{\rm ridge}^{-2}\|A-A'\|_F\}.
\]
Taking $L_{\rm ridge}=\sqrt p\max\{\lambda_{\rm ridge}^{-1},B_R\lambda_{\rm ridge}^{-2}\}$,
Theorem~\ref{thm:trace-perturbation} gives
\begin{equation}
\label{eq:focused-ar-envelope}
 W_1\{\Law_{F,\nu}(\widetilde\phi_n),
       \Law_{F_0,\nu_0}(\widetilde\phi_n)\}
 \le
 \frac{L_{\rm ridge}L_{\Phi}}n
 \sum_{t=0}^{n-1}\{\chi_{\rm AR}(t)+\chi_{\rm AR}(t+1)\},
\end{equation}
where $\chi_{\rm AR}$ is the right side of \eqref{eq:focused-ar-trace}.

Parameterize the stable region by reflection coefficients
$\kappa\in(-1,1)^p$ and the smooth Levinson--Durbin map
$\mathcal L_p(\kappa)=\phi$
\cite{BarndorffNielsenSchou1973,Monahan1984,BrockwellDavis1991}.  The admissible score is
componentwise $\operatorname{artanh}(\kappa)$ and the decoder is componentwise
$\tanh$ followed by $\mathcal L_p$.

\begin{corollary}[Binary-softmax AR coordinates]
\label{cor:focused-ar-score-design}
Suppose the public stabilization and guard are asymptotically inactive,
\[
        \sqrt n(\widehat\kappa_n-\kappa_0)\Longrightarrow G_{\kappa,0},
        \qquad \sqrt n\,\sigma_n\to\lambda\in[0,\infty),
\]
and let $Z\sim N_p(0,I_p)$ be independent of the data.  Put
\[
        D_{\kappa_0}=\operatorname{diag}
        (1-\kappa_{0,1}^2,\ldots,1-\kappa_{0,p}^2).
\]
Then projection in reflection coordinates and the bounded score design have
limits
\begin{align*}
 \sqrt n(\widehat\phi_n^{\rm pr}-\phi_0)
 &\Longrightarrow D\mathcal L_p(\kappa_0)
       \{G_{\kappa,0}+\lambda Z\},\\
 \sqrt n(\widehat\phi_n^{\rm sm}-\phi_0)
 &\Longrightarrow D\mathcal L_p(\kappa_0)
       \{G_{\kappa,0}+\lambda D_{\kappa_0}Z\}.
\end{align*}
At a common first-order noise scale, the score design adds no more covariance
than projection.  For $\lambda>0$, the variance added to reflection coordinate
$i$ is strictly smaller for the score design exactly when $\kappa_{0,i}\ne0$.
In the AR coefficients $\phi$, the corresponding covariance gap (projection
minus score) is positive semidefinite.  For $\lambda>0$ its rank is
$\#\{i:\kappa_{0,i}\ne0\}$, so it is positive definite exactly when every
reflection coefficient is nonzero.
\end{corollary}

\begin{proof}
Apply Theorem~\ref{thm:admissible-coordinate-covariance} in reflection
coordinates and then the delta method for $\mathcal L_p$.  In reflection
coordinates the difference between the privacy-induced covariances is
\[
 \lambda^2(I_p-D_{\kappa_0}^2)
 =\lambda^2\operatorname{diag}\{\kappa_{0,i}^2(2-\kappa_{0,i}^2)\}_{i=1}^p.
\]
Writing $A=D\mathcal L_p(\kappa_0)$, the gap in AR coefficient coordinates is
$\lambda^2 A(I_p-D_{\kappa_0}^2)A^\top$.  Since $A$ is nonsingular,
congruence preserves both positive semidefiniteness and rank.  When
$G_{\kappa,0}$ has finite second moments, independence gives the same gap
for the total limiting covariances.
\end{proof}

\subsection{Subcritical branching with immigration}
\label{subsec:focused-bpi-example}

Let $X_{t+1}=O_t+\zeta_{t+1}$, where $O_t=\sum_{k=1}^{X_t}\xi_{t,k}$.
Write $K_{p,\iota}$ for the kernel with i.i.d.\ offspring of law $p$ and
independent i.i.d.\ immigration of law $\iota$.  Both chains start from $x_0$.
On the public class $m(p)\le\bar m<1$,
$\Ebf_\iota\zeta\le\bar\zeta$, the mean recursion gives
$\sup_t\Ebf_{p,\iota}X_t\le\overline M_X:=x_0+\bar\zeta/(1-\bar m)$.
Put $\delta_p=W_1(p,p_0)$ and $\delta_\iota=W_1(\iota,\iota_0)$.
At population $x$, couple the $x$ offspring pairs optimally and independently,
and couple the immigration counts optimally and independently of the offspring.
Then
\[
 W_1\{K_{p,\iota}(x,\cdot),K_{p_0,\iota_0}(x,\cdot)\}
 \le x\delta_p+\delta_\iota .
\]
For unequal populations $x,x'$, use the same reference offspring sequence for
the sums up to $x$ and $x'$.  With $m_0=m(p_0)$, this gives
$\Ebf(|O_t-O_t^0|\mid X_t=x,X_t^0=x')\le x\delta_p+m_0|x-x'|$.
Thus $u_t:=\Ebf|X_t-X_t^0|$ satisfies
\[
 u_{t+1}\le m_0u_t+\eta_{\rm BPI},\qquad
 u_t\le e_t:=\eta_{\rm BPI}\frac{1-m_0^t}{1-m_0},\qquad
 \eta_{\rm BPI}:=\overline M_X\delta_p+\delta_\iota .
\]
Theorem~\ref{thm:trace-perturbation} now bounds Lipschitz occupation averages.
With observed immigration, average $O_t=X_{t+1}-\zeta_{t+1}$ and $X_t$ over
$0\le t<n$ to obtain $\bar O_n$ and $\bar X_n$.  For a public floor
$b_\star>0$, put
\[
 \widetilde m_n=\Psi(\bar O_n,\bar X_n),\qquad
 \Psi(a,b)=\Pi_{[0,\bar m]}\!\left(\frac{a}{b\vee b_\star}\right).
\]
The absolute coordinate slopes of this continuous, piecewise smooth map are
bounded by $1/b_\star$ and $\bar m/b_\star$ since $a/(b\vee b_\star)\le\bar m$
on the unsaturated region.  Thus $b_\star|\Psi(a,b)-\Psi(a',b')|
\le|a-a'|+\bar m|b-b'|$ on $\mathbb R_+^2$.  Applying this bound gives
\[
 W_1\{\Law(\widetilde m_n),\Law(\widetilde m_n^0)\}
 \le b_{m,n}:=\frac{1}{n b_\star}\sum_{t=0}^{n-1}
             \{\overline M_X\delta_p+(m_0+\bar m)e_t\}.
\]
For the adaptive release $Y_{m,n}^{\rm ad}=\widetilde m_n+
s_n Z/(1-\widetilde m_n)$, random-scale smoothing gives
\[
 \TV\{\Law(Y_{m,n}^{\rm ad}),\Law(Y_{m,n}^{0,\rm ad})\}
 \le
 \left\{\frac{C_q}{s_n}+\frac{A_q}{1-\bar m}\right\}b_{m,n}.
\]
Let $B_n$ be a public upper bound on $b_{m,n}$ over the structural orbit.
For $\tau>A_qB_n/(1-\bar m)$, a sufficient public choice is
\[
 s_n>0,\qquad s_n\ge
 \frac{C_qB_n}{\tau-A_qB_n/(1-\bar m)} .
\]
The scale term persists as $s_n$ increases.  For distinct positive limiting
multipliers, Remark~\ref{rem:scale-disclosure} gives a lower bound as $s_n\to\infty$.

For an interior $m_0\in(0,\bar m)$, define
\[
        S_m(m)=\log\frac{m}{\bar m-m},
        \qquad
        H_m(u)=\bar m\frac{e^u}{1+e^u},
        \qquad
        H_m'\{S_m(m_0)\}
        =m_0\left(1-\frac{m_0}{\bar m}\right)<1.
\]

\begin{corollary}[Bounded score coordinates for the offspring mean]
\label{cor:focused-bpi-score-design}
Suppose the public guard is asymptotically inactive,
\[
        \sqrt n(\widetilde m_n-m_0)\Longrightarrow G_{m,0},
        \qquad \sqrt n\,\sigma_n\to\lambda\in[0,\infty).
\]
Then interval projection and bounded score perturbation have limits
\begin{align*}
 \sqrt n\{\Pi_{[0,\bar m]}(\widetilde m_n+\sigma_nZ)-m_0\}
 &\Longrightarrow G_{m,0}+\lambda Z,\\
 \sqrt n\bigl[H_m\{S_m(\widetilde m_n)+\sigma_nZ\}-m_0\bigr]
 &\Longrightarrow G_{m,0}+\lambda
 m_0\left(1-\frac{m_0}{\bar m}\right)Z.
\end{align*}
For $\lambda>0$, the bounded score design has strictly smaller
privacy-induced variance at the same first-order noise scale.
\end{corollary}

\begin{proof}
At an interior point interval projection has derivative one.  Apply
Theorem~\ref{thm:admissible-coordinate-covariance} with $(S_m,H_m)$; the
decoder derivative lies strictly between zero and one.
\end{proof}

In this example the statistic and calibration statistic may both be
$\widetilde m_n$.  Corollary~\ref{cor:directional-scale-map} and
Theorem~\ref{thm:random-multiplier-phases} show that the critical adaptive term
in the oracle-coupled residual is proportional to
\[
        \frac{G_{m,0}}{(1-m_0)^2}Z,
\]
which is generally non-Gaussian.

The finite-state and AR numerical illustrations appear in Appendices~\ref{app:simulation}
and~\ref{app:simulation-ar2}.  The design conclusion is deliberately scoped:
log-score/softmax strictly contracts privacy-induced covariance at a common
noise scale and always returns an admissible positive release with finite
forward-KL risk.  No ordering of separately calibrated scalar risks holds
uniformly across comparison classes, envelope norms, public floors, and noise
levels.
\section{Concluding remarks}
\label{sec:focused-concluding-remarks}

This paper formulates privacy for statistics released from a Markov process as
indistinguishability of the output laws of one randomized mechanism under
declared structural or transition-conditioned path-law comparisons.  Fixed-
and random-scale location--scale mechanisms separate the probability problem
from the smoothing step: a pre-noise envelope for the statistic is first
obtained under the comparison laws, and smoothing converts that envelope into
a total-variation release guarantee.  Public post-processing then returns the
raw output to the required probabilistic or parameter class.

The central probability result is privacy amplification by Markov mixing.
Trace-admissible coupling measures the accumulated influence of a protected
perturbation before noise is added.  A local discrepancy is introduced once.
When its expected total trace is uniformly bounded, it contributes an
$O(n^{-1})$ scale to an empirical average.  A structural discrepancy is
introduced repeatedly and is attenuated
rather than eliminated.  The hybrid telescope makes the structural conclusion
uniform over a declared orbit while propagating every injected defect through
the fixed reference dynamics.  Stronger orbit-uniform regeneration enters only
when the cycle laws, cumulants, finite-horizon moment generating functions, and
calibration quantities associated with the alternative kernels themselves are
compared.  For a split with a random boundary state, adjacent transition
rewards can depend on their shared endpoint.  The boundary operator accounts
for this dependence.  A split with a deterministic boundary state gives a
scalar return--reward transform.

Under the fixed true law, the statistic and the random calibration multiplier
have a joint regenerative limit.  This produces separate direct-noise and
adaptation phase transitions, including a generally non-Gaussian critical
adaptive term, and it identifies how privacy changes the local cumulant
curvature and restricted concentration exponents.  Conditional bridges,
row- and transition-cell probability bounds, and faithful coupling make the
finite-state adaptive scale valid and oracle-accurate with exponentially small
failure probability.

The final design step is not neutral.  Admissible coordinates reshape both the
privacy envelope and the released perturbation.  For transition flows,
log-score/softmax strictly contracts the privacy-induced covariance at a
common noise scale and guarantees a positive release with finite forward-KL
risk.  After mechanism-specific calibration, no scalar-risk ordering holds
uniformly across comparison classes, envelope norms, public floors, and noise
levels.  Binary-softmax reflection coordinates for stable autoregression and
bounded score coordinates for a subcritical offspring mean illustrate the
same separation between coordinate contraction and calibration.  Markov dependence
is therefore both a source of propagation and, through forgetting,
regeneration, and curvature, a resource for calibrating useful admissible
releases.

Natural extensions include output divergences requiring stronger pathwise or
likelihood-ratio control, fixed-law inference when the population law ranges
over a non-singleton orbit, and propagation theory for chains with complete
connections or longer memory.

\appendix
\section{Finite-state transition-flow illustration}
\label{app:simulation}

We illustrate the finite-state calibration of
Section~\ref{sec:probabilistic-theory} for empirical transition flow.  The
privacy bound combines Gaussian smoothing on a public transition-cell good
event with the probability of its complement.

\subsection{Model, statistic, and public score release}
\label{subsec:appB-mechanism}

The state space is \(E=\{0,\ldots,d-1\}\), with \(d=4\).  For a path
\(X_0,\ldots,X_n\), put
\[
        \widehat F_n(i,j)
        =
        \frac1n\sum_{t=0}^{n-1}
        \mathbf1\{X_t=i,X_{t+1}=j\},
        \qquad 0\le i,j\le d-1.
\]
The empirical transition measure \(\widehat F_n\) is a probability vector on
ordered transition pairs.  Whenever a probability vector \(F\) has positive
row marginals, write
\[
        K_F(i,j)
        =
        \frac{F(i,j)}{\sum_{\ell=0}^{d-1}F(i,\ell)}.
\]

Fix the public additive regularization
\[
        \varepsilon=10^{-4}>0
\]
and define the score statistic
\[
        L_\varepsilon(F)(i,j)
        =
        \log\{F(i,j)+\varepsilon\}.
\]
The raw location--scale release in score coordinates and the final public
release are
\begin{equation}
\label{appB-score-release}
\begin{aligned}
        Y_{n,\varepsilon}^{\rm score}
        &=L_\varepsilon(\widehat F_n)+\sigma Z,
        \qquad Z\sim N_{d^2}(0,I_{d^2}),\\
        \widetilde F_n
        &=\softmax\bigl(Y_{n,\varepsilon}^{\rm score}\bigr),
        \qquad
        \softmax(y)_{ij}
        =
        \frac{e^{y_{ij}}}{\sum_{a,b}e^{y_{ab}}}.
\end{aligned}
\end{equation}
The softmax map is fixed public post-processing.  Hence it cannot increase the
total-variation distance between the raw score-output laws.  It also gives
\(\widetilde F_n(i,j)>0\) and therefore a well-defined released transition
matrix
\[
        \widetilde K_n:=K_{\widetilde F_n}.
\]
The softmax output need not satisfy flow balance, so \(\widetilde F_n\) is not
asserted to be the stationary transition flow of \(\widetilde K_n\).

For each \(\alpha\in[0,1)\), the reference transition matrix is
\begin{equation}
\label{appB-reference-kernel}
        K_0(\alpha)=(1-\alpha)U+\alpha I_d,
        \qquad U(i,j)=1/d.
\end{equation}
It is doubly stochastic, its invariant distribution is
\(\pi_0(i)=1/d\), and its Dobrushin coefficient is \(\alpha\).  The
experiment uses
\[
        n=5000,
        \qquad R=1000,
        \qquad \eta=0.01,
\]
with
\[
        \alpha\in\{0,0.1,0.2,0.3\}
\]
and the displayed smoothing-allocation grid
\[
        \tau_{\rm sm}\in
        \{0.05,0.10,0.15,0.20,0.25,0.30,0.35,0.40,0.45,0.50\}.
\]
The total privacy bound adds the exceptional-event term to $\tau_{\rm sm}$.

\subsection{A public transition-cell good-event bound}
\label{subsec:appB-good-event-bound}

Let
\[
        \mathcal O_{\eta}^{\rm fs}\{K_0(\alpha)\}
        =
        \left\{
        K:
        \max_i\TV\{K(i,\cdot),K_0(\alpha)(i,\cdot)\}
        \le\eta
        \right\}.
\]
For the reference flow,
\[
        f_{0,\min}(\alpha)
        :=\min_{i,j}\pi_0(i)K_0(\alpha)(i,j)
        =\frac{1-\alpha}{d^2}
        =\frac{1-\alpha}{16}.
\]
Define
\[
        C_{\rm plot}(\alpha)
        :=\frac1{f_{0,\min}(\alpha)}
        =\frac{16}{1-\alpha}.
\]
For the public cell threshold put
\begin{equation}
\label{appB-zeta}
        \zeta_\alpha
        :=\frac12f_{0,\min}(\alpha)-\varepsilon
        =\frac{1-\alpha}{32}-10^{-4}
\end{equation}
and
\[
        \mathcal C_{n,\alpha}
        :=
        \left\{
        \min_{i,j}\widehat F_n(i,j)\ge\zeta_\alpha
        \right\}.
\]
The threshold is positive throughout the simulated grid.  On
\(\mathcal C_{n,\alpha}\),
\begin{equation}
\label{appB-score-modulus}
        \|L_\varepsilon(F)-L_\varepsilon(G)\|_1
        \le
        \frac1{\zeta_\alpha+\varepsilon}\|F-G\|_1,
        \qquad
        \frac1{\zeta_\alpha+\varepsilon}
        =2C_{\rm plot}(\alpha).
\end{equation}
Thus the random derivative
\(\max_{i,j}\{\widehat F_n(i,j)+\varepsilon\}^{-1}\) does not enter the
calibration.

The cell threshold is also below a public population-flow floor on the whole
numerical orbit.  Indeed, the reference Dobrushin perturbation inequality gives
\[
        \pi_K(i)
        \ge
        \frac1d-\frac{\eta}{1-\alpha},
\]
while row-TV proximity gives
\[
        K(i,j)
        \ge
        \frac{1-\alpha}{d}-\eta.
\]
Consequently,
\begin{equation}
\label{appB-public-flow-floor}
        F_K(i,j)
        \ge
        \underline f_{\alpha,\eta}
        :=
        \left(\frac14-\frac{\eta}{1-\alpha}\right)
        \left(\frac{1-\alpha}{4}-\eta\right)
        >\zeta_\alpha
\end{equation}
for every \(K\in\mathcal O_{\eta}^{\rm fs}\{K_0(\alpha)\}\) on the
simulated grid.  Write
\begin{equation}
\label{appB-delta-cell}
 \delta_{\rm cell}(n;\alpha,\eta,\zeta_\alpha)
 :=\sup_{K\in\mathcal O_\eta^{\rm fs}\{K_0(\alpha)\},\,\mu\in\mathcal P(E)}
   \Pbf_{\mu,K}\!\left\{\min_{i,j}\widehat F_n(i,j)<\zeta_\alpha\right\}.
\end{equation}
By \eqref{appB-public-flow-floor}, $\widehat F_n(i,j)<\zeta_\alpha$ implies
$F_K(i,j)-\widehat F_n(i,j)>\underline f_{\alpha,\eta}-\zeta_\alpha$.
Applying the one-cell Chernoff estimate in the proof of
Corollary~\ref{cor:row-cell-good-events} at this margin and summing gives
\[
 \delta_{\rm cell}(n;\alpha,\eta,\zeta_\alpha)
 \le\sum_{i,j}B_{\mathbf1_{\{(i,j)\}}}
               (\underline f_{\alpha,\eta}-\zeta_\alpha).
\]
The sharper floor matters throughout the grid: the generic floor in the
corollary is $f_{\min}=(1-\alpha)/64$, and
$\zeta_\alpha-f_{\min}=(1-\alpha)/64-10^{-4}>0$.
For the numerical tables we use the uncentered tilt in
Lemma~\ref{lem:appA-explicit-cell-tail} below.  For a stationary law
conditioned on a transition of probability at least $f_{\rm act}$,
\eqref{eq:conditional-good-event} gives the upper bound
$\delta_{\rm cell}/f_{\rm act}$.

The mechanism is globally defined because \(\varepsilon>0\).  The good event
is used only to sharpen its public modulus.  If two active comparison laws
\(P_s,P_{s'}\) satisfy
\[
        W_1\{\Law_s(\widehat F_n),\Law_{s'}(\widehat F_n)\}
        \le b_{F,T}(n),
\]
then a coupling argument, the exact Gaussian smoothing constant
\(C_q=1/\sqrt{2\pi}\), and~\eqref{appB-score-modulus} give
\begin{equation}
\label{appB-good-event-privacy}
\begin{aligned}
&\TV\{\Law_s(\widetilde F_n),\Law_{s'}(\widetilde F_n)\}\\
&\qquad\le
\frac{C_qb_{F,T}(n)}
     {\sigma(\zeta_\alpha+\varepsilon)}
+
P_s(\mathcal C_{n,\alpha}^{c})
+
P_{s'}(\mathcal C_{n,\alpha}^{c}).
\end{aligned}
\end{equation}
Indeed, on the event that both coupled flows belong to
\(\mathcal C_{n,\alpha}\), use~\eqref{appB-score-modulus}; on its complement,
total variation is at most one.  The final softmax step is then handled by
Proposition~\ref{thm:repair-preserves-privacy}.

The Gaussian scale for relation $T$ is
\begin{equation}
\label{appB-plot-scale-template}
        \sigma_T^{\rm plot}
        =
        \frac{C_q}{\tau_{\rm sm}}
        \frac{b_{F,T}(n)}{\zeta_\alpha+\varepsilon}
        =
        \frac{\sqrt{2/\pi}}{\tau_{\rm sm}}
        C_{\rm plot}(\alpha)b_{F,T}(n).
\end{equation}
The resulting privacy bound is
\begin{equation}
\label{appB-total-level}
        \tau_{\rm total,T}
        =\tau_{\rm sm}+\delta_{T,n},
\end{equation}
where \(\delta_{T,n}\) is the sum of the two exceptional-event probabilities
in~\eqref{appB-good-event-privacy}.  Lemma~\ref{lem:appA-explicit-cell-tail}
and Table~\ref{tab:appA-explicit-failure} below evaluate this term at the
principal sample size.

\begin{lemma}[Explicit orbit-uniform lower tail for one transition cell]
\label{lem:appA-explicit-cell-tail}
Fix a cell $(i,j)$ and $\theta>0$.  Let $M_\theta$ be $K_0(\alpha)$ with its
$(i,j)$ entry multiplied by $e^{-\theta}$, and let $\rho_0(\theta)$ and
$w_\theta>0$ be its Perron root and a positive right eigenvector.  Put
\[
 v_b^{(a)}=w_\theta(b)e^{-\theta\mathbf1\{a=i,b=j\}},
 \qquad
 \bar\rho(\theta)=\max_a\left\{\rho_0(\theta)
 +\eta\frac{\osc(v^{(a)})}{w_\theta(a)}\right\}.
\]
Then, uniformly over
$K\in\mathcal O_\eta^{\rm fs}\{K_0(\alpha)\}$ and every initial law $\mu$,
\[
 \Pbf_{\mu,K}\{\widehat F_n(i,j)\le\zeta\}
 \le
 \frac{\max_bw_\theta(b)}{\min_bw_\theta(b)}
 \exp\left[n\{\theta\zeta+\log\bar\rho(\theta)\}\right].
\]
\end{lemma}

\begin{proof}
Let $M_{K,\theta}$ be $K$ with entry $(i,j)$ multiplied by $e^{-\theta}$.
The row-TV inequality gives
$(M_{K,\theta}w_\theta)(a)\le\rho_0(\theta)w_\theta(a)+\eta\osc(v^{(a)})
\le\bar\rho(\theta)w_\theta(a)$.
For $N_{ij}=n\widehat F_n(i,j)$, the Markov property and iteration yield
\[
 \Ebf_{\mu,K}e^{-\theta N_{ij}}=\mu^\top M_{K,\theta}^n\mathbf1
 \le \bar\rho(\theta)^n\,\frac{\max w_\theta}{\min w_\theta}.
\]
Multiplying by $e^{n\theta\zeta}$ gives the claim by Markov's inequality.
\end{proof}

The same proof works with any positive test vector $w$ and $q=e^{-\theta}\in(0,1)$:
take $v^{(a)}_b=w(b)q^{\mathbf1\{a=i,b=j\}}$ and use the upper multiplier
$\max_a\big[(\sum_bK_0(a,b)v^{(a)}_b+\eta\osc(v^{(a)}))/w(a)\big]$.  For Table~\ref{tab:appA-explicit-failure} we select
rational $q,w$ for each of the two cell types, evaluate the row ratios
exactly, and round the log and probability bounds upward.  The union bound
sums four diagonal and twelve off-diagonal terms.  At $n=5000$ the resulting
failure contributions are smaller than every displayed smoothing allocation.

\begin{table}[htbp]
\centering
\small
\caption{Explicit exceptional-event bounds at $n=5000$ and $\eta=0.01$.
The three bound columns are rounded upward.}
\label{tab:appA-explicit-failure}
\begin{tabular}{ccccc}
\toprule
$\alpha$ & $\zeta_\alpha$ & worst-cell log bound & $\delta_{{\rm orb},n}\le$ & $\delta_{{\rm loc},n}\le$\\
\midrule
0.0 & 0.031150 & $-14.7$ & $3.2\times10^{-6}$ & $4.0\times10^{-15}$\\
0.1 & 0.028025 & $-22.3$ & $4.6\times10^{-9}$ & $3.2\times10^{-20}$\\
0.2 & 0.024900 & $-17.3$ & $7.4\times10^{-7}$ & $1.4\times10^{-17}$\\
0.3 & 0.021775 & $-12.4$ & $9.3\times10^{-5}$ & $5.0\times10^{-15}$\\
\bottomrule
\end{tabular}
\end{table}

At the smallest plotted path lengths these probability bounds can exceed one.  Those portions are indexed by
the smoothing allocation $\tau_{\rm sm}$ alone; the full bound
$\tau_{\rm sm}+\delta_{T,n}$ is numerically useful at the $n=5000$ setting of
the principal experiment.

\subsection{Reference-centered structural comparison}
\label{subsec:appB-orbit}

\begin{figure}[htbp]
\centering
\safeincludegraphics[width=0.82\textwidth]{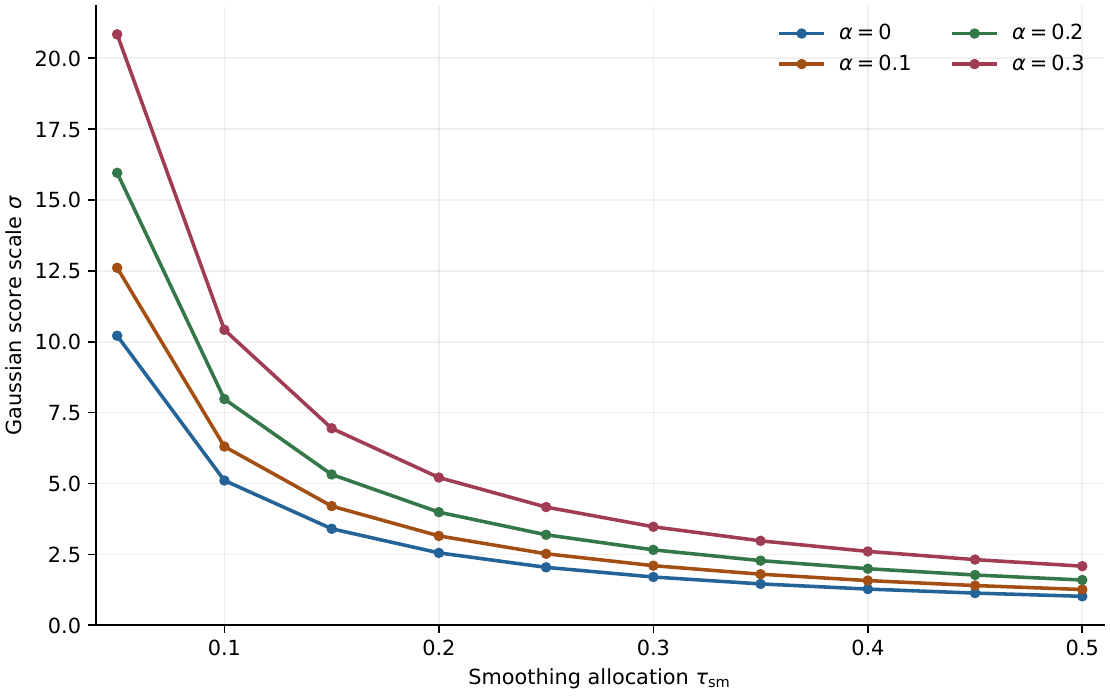}
\caption{Structural Gaussian score scales as a function of the smoothing
allocation $\tau_{\rm sm}$.  Larger $\alpha$ increases the propagation
factor and the public score modulus.}
\label{fig:sim9-sigma}
\end{figure}

The structural calibration curves use the reference-centered comparison
between the path laws under \(K_0(\alpha)\) and
\(K\in\mathcal O_\eta^{\rm fs}\{K_0(\alpha)\}\), with the same public
initial law.  The one-step Dobrushin coupling gives
\begin{equation}
\label{appB-orbit-envelope}
        b_{F,{\rm orb}}(n)
        \le
        \frac{4\eta}{1-\alpha}.
\end{equation}
This is the same-initial-law specialization of the path-statistic perturbation
theory in Section~\ref{sec:probabilistic-theory}; it is not the pairwise diameter of the whole orbit.
The structural exceptional-event contribution is bounded by
\[
        \delta_{{\rm orb},n}
        \le
        2\delta_{\rm cell}
        (n;\alpha,\eta,\zeta_\alpha).
\]
Equations~\eqref{appB-plot-scale-template} and~\eqref{appB-orbit-envelope}
give the structural scales in Figure~\ref{fig:sim9-sigma}.

\begin{figure}[htbp]
\centering
\safeincludegraphics[width=0.95\textwidth]{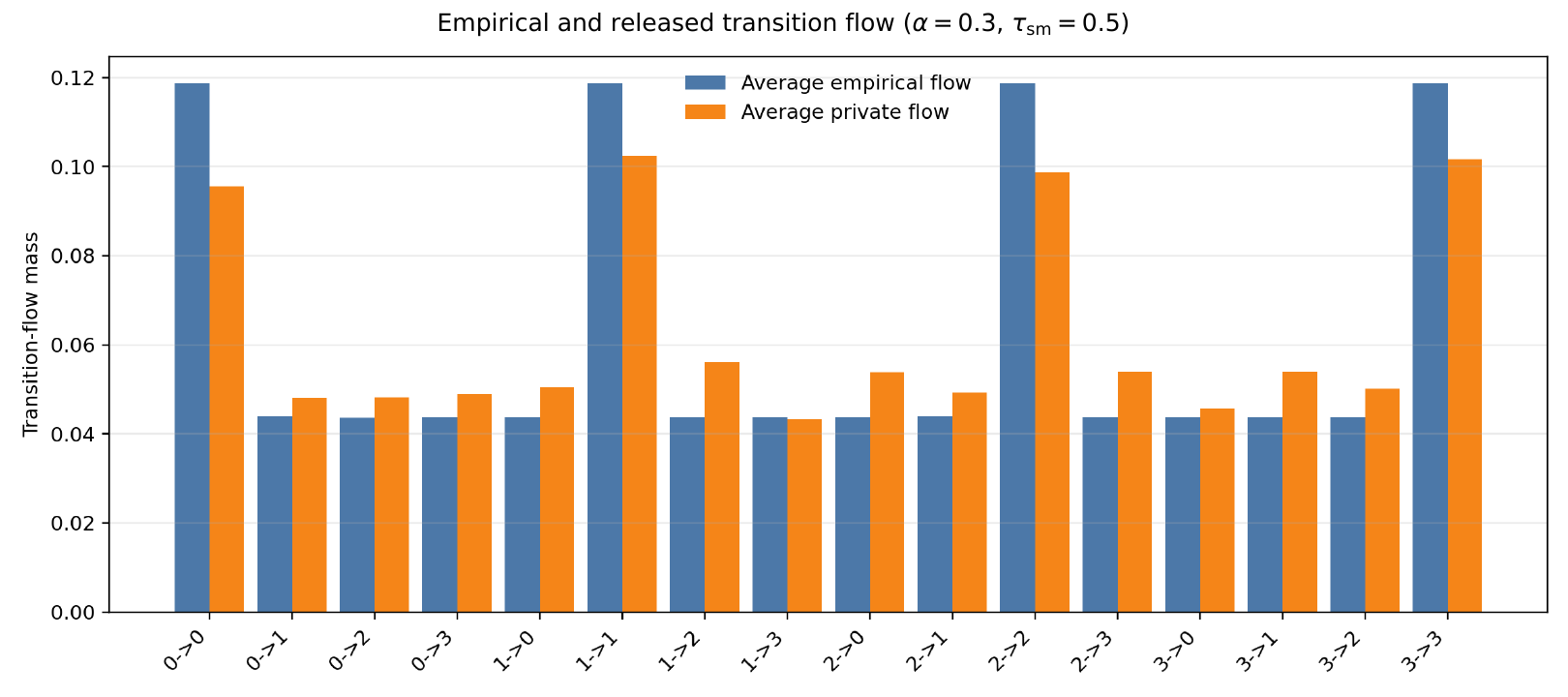}
\caption{Average empirical and public softmax transition-pair releases for
\((\alpha,\tau_{\rm sm})=(0.3,0.5)\), with \(\eta=0.01\), \(n=5000\),
\(R=1000\), and \(\varepsilon=10^{-4}\).}
\label{fig:sim9-flow-bar}
\end{figure}

For fixed \(\alpha\), the plotted scale is proportional to
\(1/\tau_{\rm sm}\).  For fixed \(\tau_{\rm sm}\), it increases with
\(\alpha\) through both the propagation factor \((1-\alpha)^{-1}\) and the
public score modulus.  The private averages in
Figure~\ref{fig:sim9-flow-bar} are less concentrated on self-transitions,
which is the visible effect of Gaussian score noise followed by softmax.

For each replication with nonempty empirical rows, define the worst-row distortion
\[
        D_{\max}
        :=
        \max_{0\le i\le d-1}
        \TV\{K_{\widehat F_n}(i,\cdot),
              K_{\widetilde F_n}(i,\cdot)\}.
\]
The reported quantity is the Monte Carlo mean of this within-replication statistic.

\begin{figure}[htbp]
\centering
\safeincludegraphics[width=0.82\textwidth]{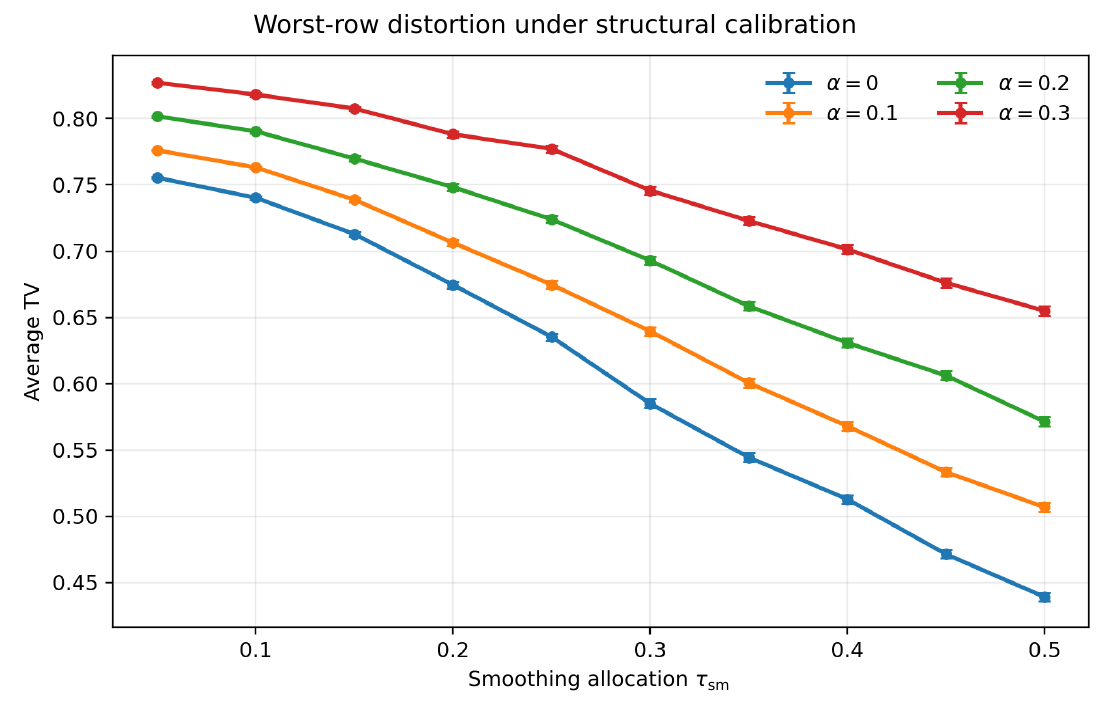}
\caption{Monte Carlo mean of the worst-row total-variation utility diagnostic
\(D_{\max}\) between the empirical and public softmax transition matrices.}
\label{fig:sim9-row-tv}
\end{figure}

\begin{table}[htbp]
\centering
\small
\caption{Monte Carlo mean of \(D_{\max}\), with standard error in
parentheses.}
\label{tab:sim9-row-tv}
\begin{tabular}{cccc}
\toprule
\(\alpha\) & \(\tau_{\rm sm}=.05\) & \(\tau_{\rm sm}=.25\) & \(\tau_{\rm sm}=.50\) \\
\midrule
0.0 & 0.755 (0.000) & 0.635 (0.003) & 0.439 (0.003) \\
0.1 & 0.776 (0.001) & 0.675 (0.003) & 0.507 (0.003) \\
0.2 & 0.802 (0.001) & 0.724 (0.003) & 0.571 (0.003) \\
0.3 & 0.827 (0.001) & 0.777 (0.002) & 0.655 (0.004) \\
\bottomrule
\end{tabular}
\end{table}

Across the allocations in Table~\ref{tab:sim9-row-tv}, mean worst-row
distortion ranges from $0.439$ to $0.827$.  The structural calibration
satisfies the stated privacy bound at a substantial cost to transition-row
accuracy in this experiment.

\subsection{Local transition comparison}
\label{subsec:appB-local}

Under the fixed reference kernel, compare the conditional path laws associated
with \((X_r,X_{r+1})=(x,j)\) and \((x,j')\).  The Dobrushin envelope is
\begin{equation}
\label{appB-local-envelope}
        b_{F,{\rm loc}}(n)
        \le
        \frac{4}{n(1-\alpha)}.
\end{equation}
Because the reference chain is stationary and all transition cells are
positive,
\[
        f_{\rm act}(\alpha)
        =\min_{x,j}\pi_0(x)K_0(\alpha)(x,j)
        =f_{0,\min}(\alpha).
\]
Applying the conditioning bound~\eqref{eq:conditional-good-event} to the cell event gives
\[
        \delta_{{\rm loc},n}
        \le
        \frac{2}{f_{\rm act}(\alpha)}
        \delta_{\rm cell}
        (n;\alpha,0,\zeta_\alpha).
\]
Together with~\eqref{appB-plot-scale-template}, this gives the local scales
and the softmax-output bound
\(\tau_{\rm sm}+\delta_{{\rm loc},n}\).

\begin{figure}[htbp]
\centering
\safeincludegraphics[width=0.82\textwidth]{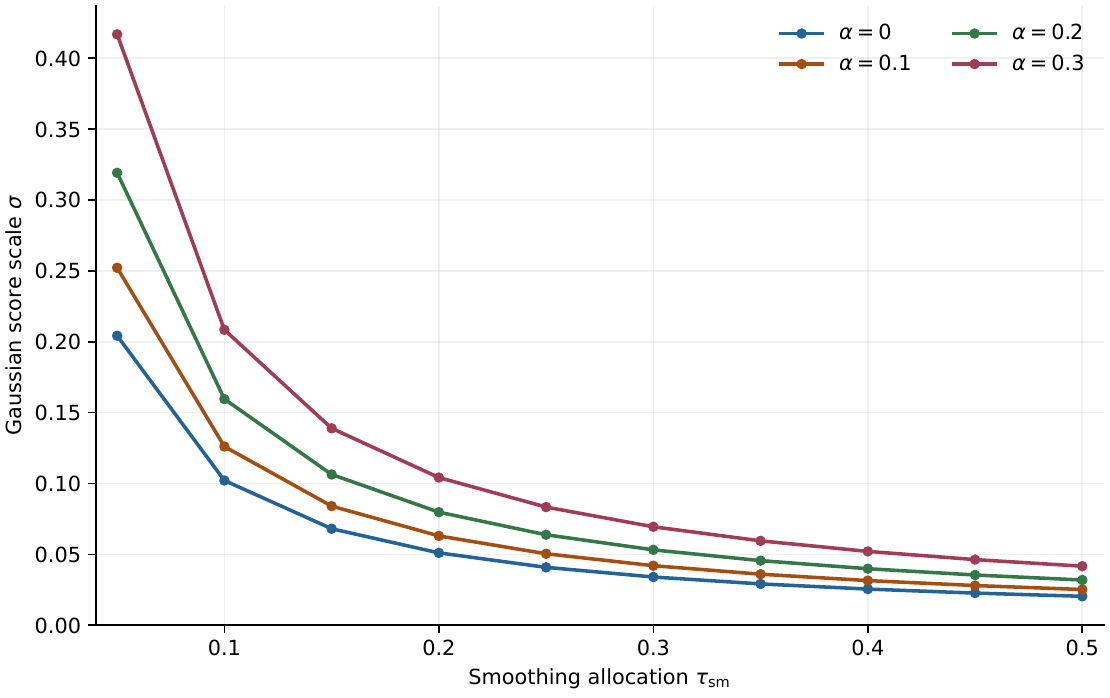}
\caption{Gaussian score scales for the local transition comparison as a
function of the smoothing allocation $\tau_{\rm sm}$.}
\label{fig:sim9-transition-sigma}
\end{figure}

\begin{figure}[htbp]
\centering
\safeincludegraphics[width=0.82\textwidth]{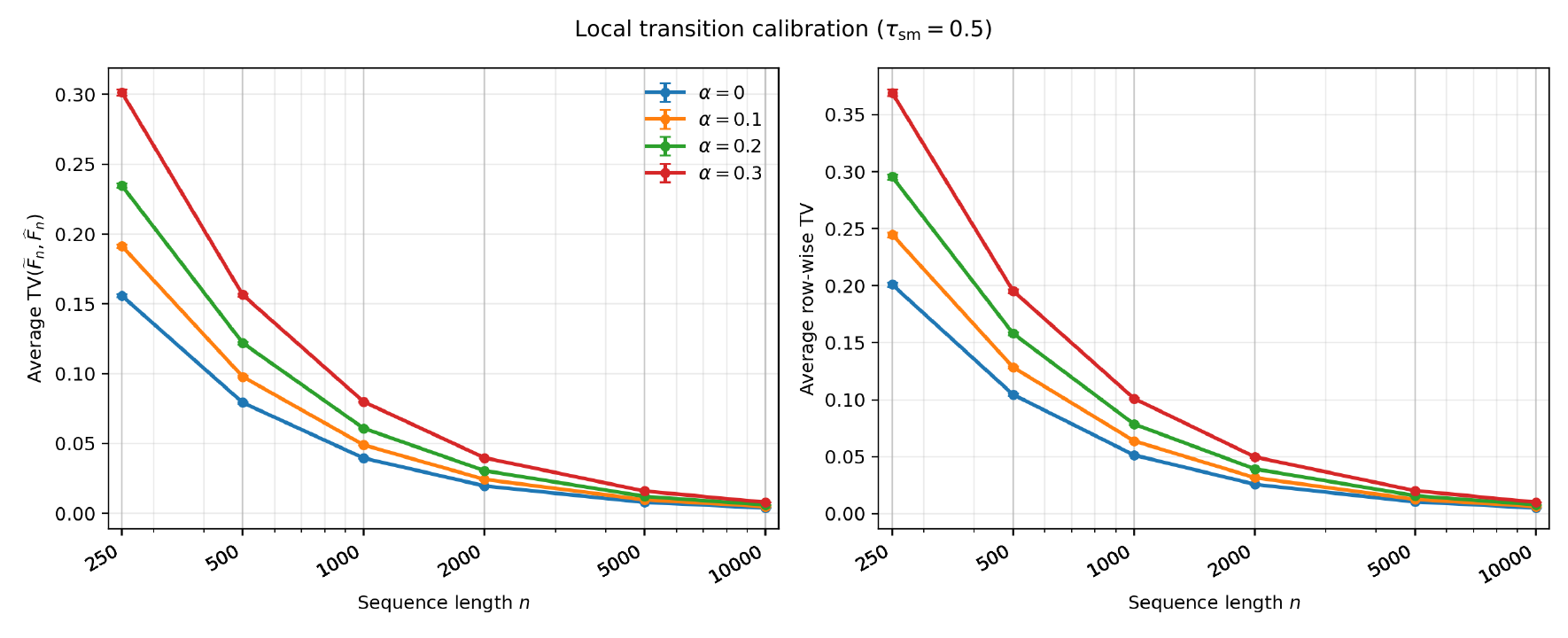}
\caption{Local-transition utility distortion as a function of path length,
with \(\tau_{\rm sm}=0.5\), \(\eta=0.01\), \(\varepsilon=10^{-4}\), and
\(R=1000\).}
\label{fig:sim9-transition-utility-n}
\end{figure}

The local scale is much smaller than the structural scale because of the factor
\(n^{-1}\) in~\eqref{appB-local-envelope}.  For example, at
\(\alpha=0.3\) and \(\tau_{\rm sm}=0.5\), the mean worst-row distortion
decreases from approximately \(0.369\) at \(n=250\) to \(0.020\) at
\(n=5000\), and to \(0.010\) at \(n=10000\).  There were no row-normalization failures in the plotted replications.

At zero privacy noise, the score design returns the regularized empirical
transition-pair distribution
\[
        \frac{\widehat F_n+\varepsilon\mathbf1}
             {1+d^2\varepsilon}.
\]
The role of this coordinate choice is utility and admissibility.  The privacy
verification is supplied by the public modulus and the probability event above.

\subsection{One mechanism protecting two separate relations}
\label{subsec:appB-combined}

For a single mechanism protecting both relations, take the additive envelope
\begin{equation}
\label{appB-combined-envelope}
        b_{F,{\rm comb}}(n)
        :=
        \frac{4\eta}{1-\alpha}
        +
        \frac{4}{n(1-\alpha)}.
\end{equation}
The sum bounds each individual envelope, as would their maximum.  For the
union of the two relations, take
\[
        \delta_{{\rm comb},n}
        =
        \max\{\delta_{{\rm orb},n},\delta_{{\rm loc},n}\}.
\]
The resulting verified level is
\(\tau_{\rm sm}+\delta_{{\rm comb},n}\).

If the kernel and the conditioned transition both vary within a single pair,
apply Proposition~\ref{prop:conditional-bridge-release} for the structural
bridge comparison and then add the local term.

\begin{figure}[htbp]
\centering
\safeincludegraphics[width=0.82\textwidth]{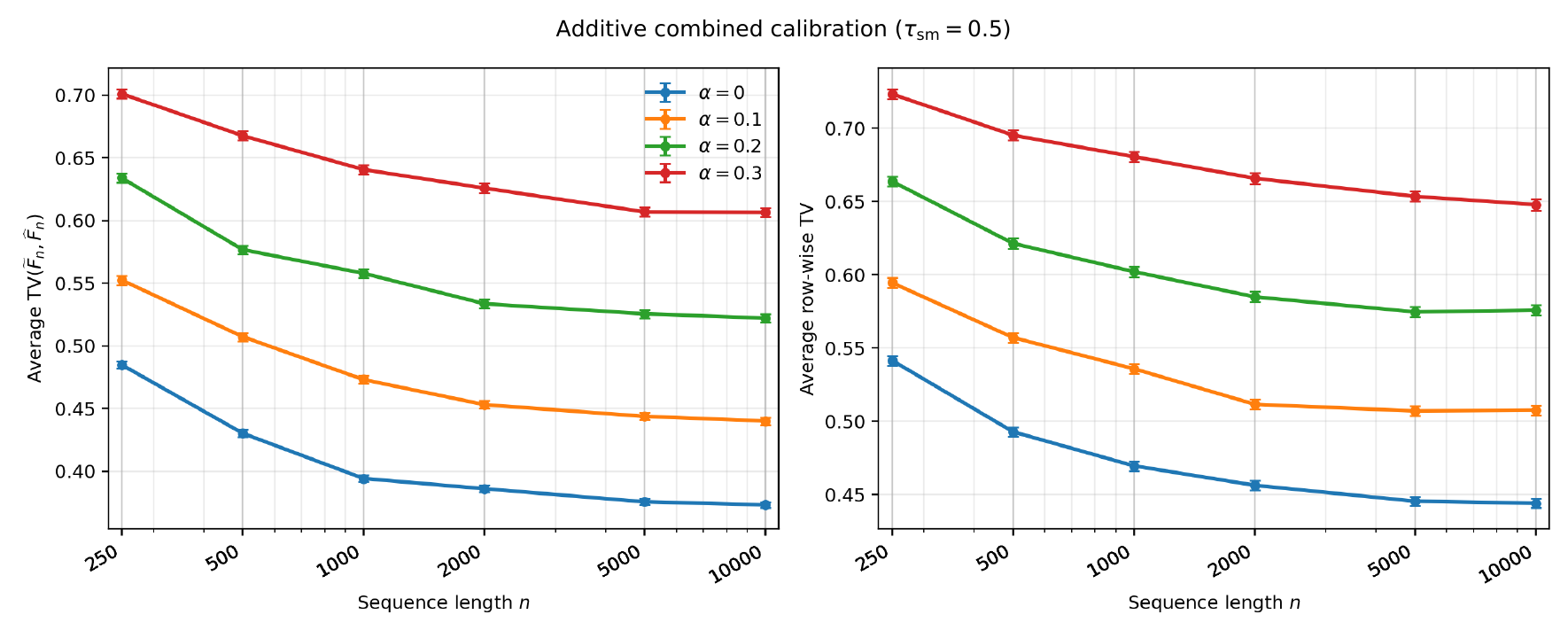}
\caption{Utility distortion for the combined calibration in
\eqref{appB-combined-envelope}, with \(\tau_{\rm sm}=0.5\), \(\eta=0.01\),
\(\varepsilon=10^{-4}\), and \(R=1000\).}
\label{fig:sim9-joint-utility-n}
\end{figure}

\begin{figure}[htbp]
\centering
\safeincludegraphics[width=0.82\textwidth]{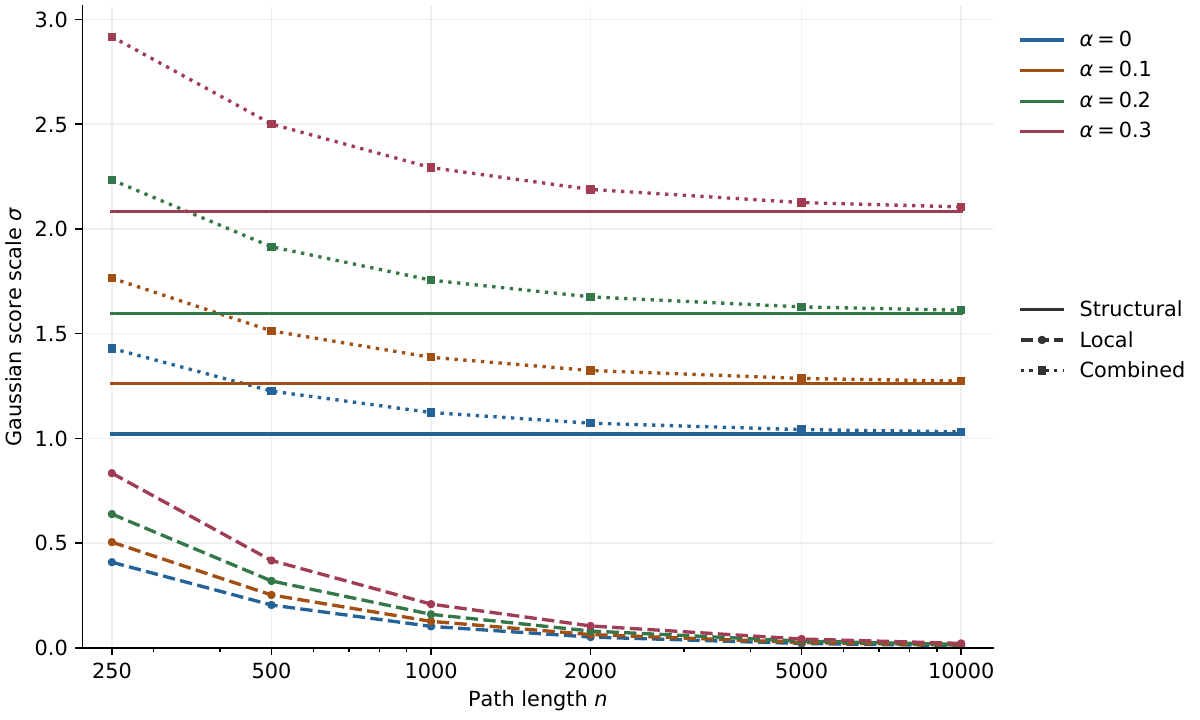}
\caption{Structural and local Gaussian score scales and their sum as
functions of path length.}
\label{fig:sim9-sigma-decomposition}
\end{figure}

The structural component does not vanish with \(n\) when \(\eta>0\), whereas
the local component is of order \(n^{-1}\).  At \(\alpha=0.3\),
\(\tau_{\rm sm}=0.5\), and \(n=5000\), the structural and local
components are approximately \(2.084\) and \(0.042\), respectively, and the
combined scale is approximately \(2.126\).  Thus the structural requirement
dominates at the sample size used in the experiment.

\clearpage
\section{\texorpdfstring{AR\((2)\) coefficient-release illustration}{AR(2) coefficient-release illustration}}
\label{app:simulation-ar2}

We release the coefficient vector of a stable AR\((2)\) process by adding
isotropic Gaussian noise to a projected-moment least-squares statistic and
applying a public spectral-radius repair.  As in the ridge analysis of
Section~\ref{subsec:focused-ar-example}, the coupling bound uses clipped
transition features.

\subsection{Model, Lyapunov geometry, and public structural class}
\label{subsec:appC-model}

The reference process is
\begin{equation}
\label{app:ar2-model}
        X_{t+1}
        =0.4X_t+0.2X_{t-1}+\varepsilon_{t+1},
        \qquad
        \varepsilon_t\stackrel{\rm iid}{\sim}N(0,1),
\end{equation}
with the common public initial state \(X_{-1}=X_0=0\).  Thus
\[
        \phi_0=(0.4,0.2)^\top,
        \qquad
        F_0=
        \begin{pmatrix}
        0.4&0.2\\
        1&0
        \end{pmatrix}.
\]
The experiment uses \(n=5000\), \(R=1000\),
\[
        \eta=0.001,
        \qquad
        \tau_{\rm priv}\in
        \{0.1,0.2,0.3,0.4,0.5,0.6,0.7,0.8,0.9\}.
\]

Let \(P\) solve
\[
        P-F_0^\top PF_0=I_2.
\]
For this model,
\[
        P=
        \begin{pmatrix}
        25/9&5/18\\
        5/18&10/9
        \end{pmatrix},
        \qquad
        \|y\|_\star=(y^\top Py)^{1/2}.
\]
The reference contraction coefficient is
\begin{equation}
\label{app:ar2-alpha}
        \alpha_{\rm AR}
        :=\|F_0\|_\star
        =
        \left\{
        \lambda_{\max}(P^{-1}F_0^\top PF_0)
        \right\}^{1/2}
        \approx0.803585.
\end{equation}

The innovation law remains \(N(0,1)\), and only the coefficient varies.  To
make the structural radius public, use the orbit-wide moment bound from
Section~\ref{subsec:focused-ar-example}.  Write $\bar s_0$ for a public upper bound on
$(\mathbb E\|Y_0\|_\star^2)^{1/2}$ and $\bar s_\varepsilon$ for one on
$(\mathbb E|\varepsilon_t|^2)^{1/2}$.  Here $\bar s_0=0$,
$\bar s_\varepsilon=1$, $G=e_1$, and $\bar\alpha_{\rm AR}=0.9$.
Minkowski's inequality gives
\[
 \sup_t(\mathbb E_\phi\|Y_t\|_\star^2)^{1/2}
 \le \overline M_Y:=\bar s_0+
       \frac{\|G\|_\star\bar s_\varepsilon}{1-\bar\alpha_{\rm AR}}
\]
for every $\phi$ with $\|F_\phi\|_\star\le\bar\alpha_{\rm AR}$.
The declared coefficient orbit is
\begin{equation}
\label{app:ar2-orbit}
        \mathcal O_{\eta}^{\rm AR}(\phi_0)
        =
        \left\{
        \phi:
        \|F_\phi\|_\star\le0.9,
        \quad
        \|F_\phi-F_0\|_\star\overline M_Y\le\eta
        \right\}.
\end{equation}
\subsection{Projected-moment least-squares statistic}
\label{subsec:appC-statistic}

Because the Gaussian state is unbounded, let \(C_R\) be metric projection in
the Lyapunov norm onto \(\{y:\|y\|_\star\le R\}\), with
\(R=r_{\rm clip}=4\).  Define the clipped empirical moment pair
\begin{equation}
\label{app:ar2-clipped-moments}
\begin{aligned}
        \widehat\Sigma_{n,R}
        &:=\frac1n\sum_{t=0}^{n-1}
        C_R(Y_t)C_R(Y_t)^\top,\\
        \widehat r_{n,R}
        &:=\frac1n\sum_{t=0}^{n-1}
        C_R(Y_t)e_1^\top C_R(Y_{t+1}),
        \qquad Y_t=(X_t,X_{t-1})^\top.
\end{aligned}
\end{equation}

For the projected-moment stabilizer, let
\[
        \mathcal S_{\lambda_{\rm floor}}
        :=\{A=A^\top:A\succeq\lambda_{\rm floor} I_2\},
        \qquad
        \mathcal B_B:=\{b:\|b\|_2\le B\},
\]
with
\[
        \lambda_{\rm floor}=0.5,
        \qquad B=1.
\]
Put
\begin{equation}
\label{app:ar2-projected-moments}
        \widetilde\Sigma_{n,R}
        :=\Pi_{\mathcal S_{\lambda_{\rm floor}}}(\widehat\Sigma_{n,R}),
        \qquad
        \widetilde r_{n,R}
        :=\Pi_{\mathcal B_B}(\widehat r_{n,R}),
\end{equation}
where the first projection is in Frobenius norm and the second in Euclidean
norm, and define the stabilized coefficient statistic
\begin{equation}
\label{app:ar2-stabilized-ls}
        \widehat\phi_n
        :=\widetilde\Sigma_{n,R}^{-1}\widetilde r_{n,R}.
\end{equation}
Both projections are nonexpansive.  For
\(A,A'\succeq\lambda_{\rm floor} I_2\) and
\(\|b\|_2,\|b'\|_2\le B\),
\[
\|A^{-1}b-A'^{-1}b'\|_2
\le
\lambda_{\rm floor}^{-1}\|b-b'\|_2
+B\lambda_{\rm floor}^{-2}\|A-A'\|_F.
\]
Hence, under
\(\|(A,b)\|_{\mathcal M}=\|A\|_F+\|b\|_2\), a valid modulus is
\begin{equation}
\label{app:ar2-ls-modulus}
        L_{\rm LS}
        :=
        \max\{\lambda_{\rm floor}^{-1},B\lambda_{\rm floor}^{-2}\}
        =4.
\end{equation}

Define
\[
        c_P=\lambda_{\min}(P)^{-1/2},
        \qquad
        g_P=(e_1^\top P^{-1}e_1)^{1/2}.
\]
The transition feature in~\eqref{app:ar2-clipped-moments} has modulus
\begin{equation}
\label{app:ar2-feature-modulus}
        L_{\Phi_{\rm LS}}
        =r_{\rm clip}(2c_P^2+c_Pg_P).
\end{equation}
For the numerical choices above,
\[
        c_P\approx0.968533,
        \qquad
        g_P\approx0.607644,
        \qquad
        L_{\Phi_{\rm LS}}\approx9.858543,
        \qquad
        L_{\rm LS}=4.
\]

\subsection{Pre-noise envelope and Gaussian release}
\label{subsec:appC-calibration}

The common initial state and the structural radius in~\eqref{app:ar2-orbit}
give the state-cost envelope
\[
        \mathbb E\|Y_t-Y_t^0\|_\star
        \le
        \eta\frac{1-\alpha_{\rm AR}^t}{1-\alpha_{\rm AR}}.
\]
Applying the transition-feature modulus and then the projected inverse map gives
\begin{equation}
\label{app:ar2-coefficient-bound}
        W_{1,2}
        \left\{
        \Law_{P_\phi}(\widehat\phi_n),
        \Law_{P_{\phi_0}}(\widehat\phi_n)
        \right\}
        \le
        \overline b_{\widehat\phi,{\rm AR}}
        :=
        \frac{2L_{\rm LS}L_{\Phi_{\rm LS}}\eta}
             {1-\alpha_{\rm AR}},
\end{equation}
where \(W_{1,2}\) is induced by the Euclidean norm.  This is the
projected-moment analogue of the stabilized coefficient release in
Section~\ref{subsec:focused-ar-example}.

For deterministic shifts,
\[
\TV\{N(u,\sigma^2I_m),N(v,\sigma^2I_m)\}
=
2\Phi\left(\frac{\|u-v\|_2}{2\sigma}\right)-1
\le
\frac{\|u-v\|_2}{\sqrt{2\pi}\,\sigma}.
\]
Averaging this inequality under a coupling and taking the coupling infimum gives
\begin{equation}
\label{app:ar2-euclidean-smoothing-sharp}
        \TV\{\mu*\varphi_{\sigma,m},\nu*\varphi_{\sigma,m}\}
        \le
        \frac1{\sqrt{2\pi}\,\sigma}W_{1,2}(\mu,\nu).
\end{equation}
We use $\sqrt{2/\pi}=2/\sqrt{2\pi}$ in the numerical calibration,
twice the sharp Gaussian smoothing constant.

The raw location--scale release is
\begin{equation}
\label{app:ar2-raw-release}
        Y_{\phi,n}^{\rm raw}
        =\widehat\phi_n+\sigma Z,
        \qquad Z\sim N_2(0,I_2).
\end{equation}
The numerical scale is
\begin{equation}
\label{app:ar2-sigma}
        \sigma(\tau_{\rm priv})
        =
        \frac{\sqrt{2/\pi}}{\tau_{\rm priv}}
        \frac{2L_{\rm LS}L_{\Phi_{\rm LS}}\eta}
             {1-\alpha_{\rm AR}}.
\end{equation}
For example, \(\tau_{\rm priv}=0.5\) gives
\(\sigma\approx0.6408\).  The same scale certifies the privacy level for every path length $n$.

\subsection{Public spectral-radius repair}
\label{subsec:appC-repair}

The raw coefficient may not define a stable AR\((2)\) process.  The public
admissible release class is
\[
        \mathcal C_{\rm rel}^{{\rm AR},{\rm spec}}(\bar\rho)
        =\{\phi:\rho(F_\phi)\le\bar\rho\},
        \qquad \bar\rho=0.99.
\]
For \(\phi=(\phi_1,\phi_2)^\top\), this class is equivalently
\begin{equation}
\label{app:ar2-schur-conditions}
        -\bar\rho^2\le\phi_2\le\bar\rho^2,
        \qquad
        \bar\rho\phi_1+\phi_2\le\bar\rho^2,
        \qquad
        \phi_2-\bar\rho\phi_1\le\bar\rho^2.
\end{equation}
Write \(Y_{\phi,n}^{\rm raw}=(y_1,y_2)^\top\) and define
\[
        h(u)=
        \begin{cases}
        \bar\rho^2/u,&u>0,\\
        +\infty,&u\le0,
        \end{cases}
\]
\begin{equation}
\label{app:ar2-gamma}
        \gamma_{\rm spec}(y)
        =
        \min\{1,h(y_2),h(-y_2),
        h(\bar\rho y_1+y_2),h(y_2-\bar\rho y_1)\}.
\end{equation}
The public repaired release is
\begin{equation}
\label{app:ar2-repaired-coordinates}
        \widehat\phi_{1,n}^{\rm priv}
        =\gamma_{\rm spec}(Y_{\phi,n}^{\rm raw})y_1,
        \qquad
        \widehat\phi_{2,n}^{\rm priv}
        =\gamma_{\rm spec}(Y_{\phi,n}^{\rm raw})y_2.
\end{equation}
If the raw coefficient lies in the public stability class, \(\gamma_{\rm spec}=1\); otherwise
it is shrunk radially to the boundary of the public class.  By
Proposition~\ref{thm:repair-preserves-privacy}, this fixed public repair preserves
the privacy level of the raw Gaussian release.

\subsection{Monte Carlo results}
\label{subsec:appC-results}

Table~\ref{tab:ar2-private-coefficients} reports the Monte Carlo means of the
nonprivate projected-moment statistic and the repaired public release.  The
last column is
\[
        \overline d_\phi
        =
        \frac1R\sum_{r=1}^R
        \|\widehat\phi_{n,r}^{\rm priv}-\widehat\phi_{n,r}\|_2.
\]

\begin{table}[htbp]
\centering
\caption{AR\((2)\) coefficient-release summaries.  The private columns report
the Monte Carlo mean of the repaired public coefficient.}
\label{tab:ar2-private-coefficients}
\begin{tabular}{ccccccc}
\toprule
\(\tau_{\rm priv}\)
& \(\sigma\)
& \(\overline{\widehat\phi_{1,n}}\)
& \(\overline{\widehat\phi_{2,n}}\)
& \(\overline{\widehat\phi^{\rm priv}_{1,n}}\)
& \(\overline{\widehat\phi^{\rm priv}_{2,n}}\)
& \(\overline d_\phi\) \\
\midrule
0.1 & 3.2038 & 0.3861 & 0.1980 & 0.0826 & -0.0867 & 1.0242 \\
0.2 & 1.6019 & 0.3861 & 0.1980 & 0.1960 & -0.0913 & 0.9389 \\
0.3 & 1.0679 & 0.3861 & 0.1980 & 0.2126 & 0.0181 & 0.8083 \\
0.4 & 0.8010 & 0.3861 & 0.1980 & 0.2870 & 0.0475 & 0.7128 \\
0.5 & 0.6408 & 0.3861 & 0.1980 & 0.3200 & 0.1039 & 0.6219 \\
0.6 & 0.5340 & 0.3861 & 0.1980 & 0.3188 & 0.1251 & 0.5479 \\
0.7 & 0.4577 & 0.3861 & 0.1980 & 0.3185 & 0.1366 & 0.4971 \\
0.8 & 0.4005 & 0.3861 & 0.1980 & 0.3548 & 0.1641 & 0.4453 \\
0.9 & 0.3560 & 0.3861 & 0.1980 & 0.3562 & 0.1771 & 0.3993 \\
\bottomrule
\end{tabular}
\end{table}

\begin{figure}[htbp]
\centering
\safeincludegraphics[width=0.82\textwidth]{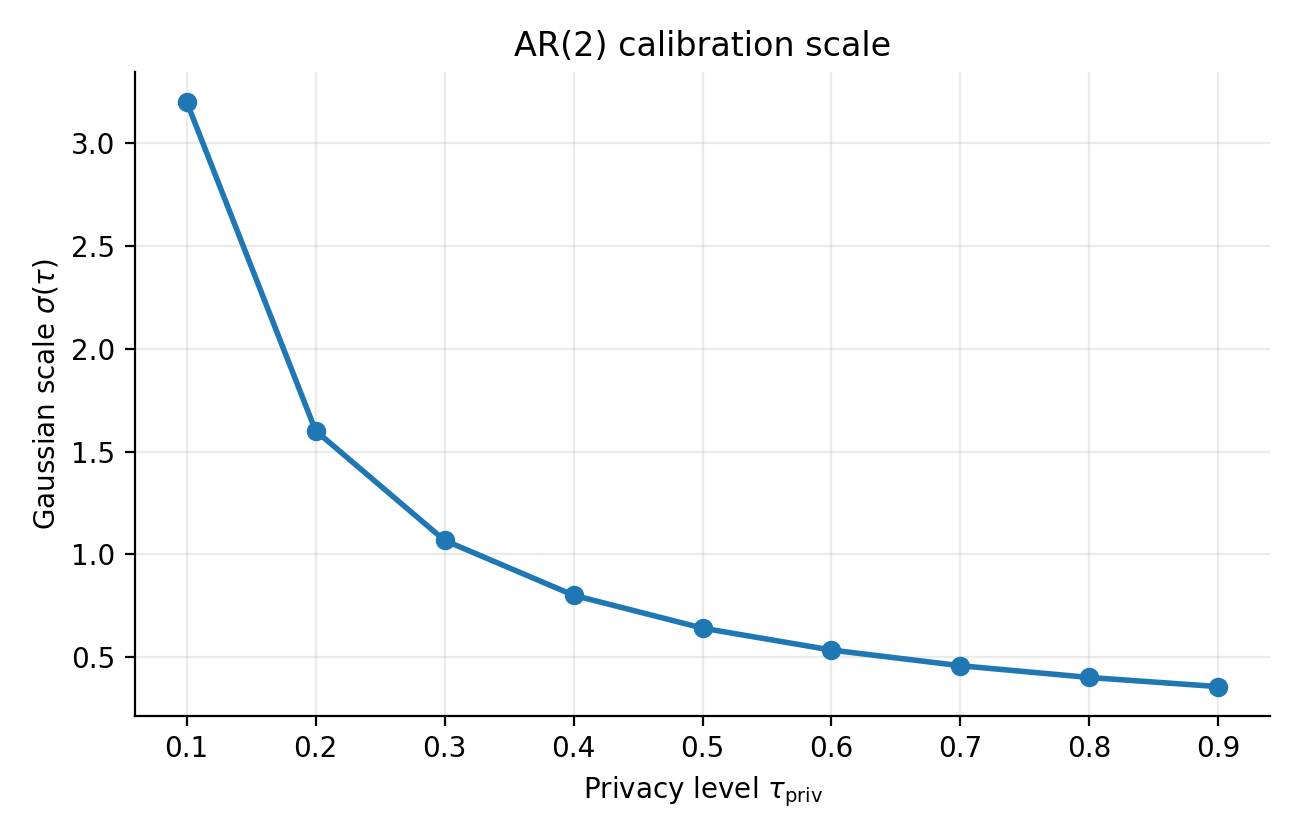}
\caption{Gaussian scale
\(\sigma(\tau_{\rm priv})\) for the AR\((2)\) coefficient release.}
\label{fig:ar2-sigma-vs-tau}
\end{figure}

\begin{figure}[htbp]
\centering
\safeincludegraphics[width=0.82\textwidth]{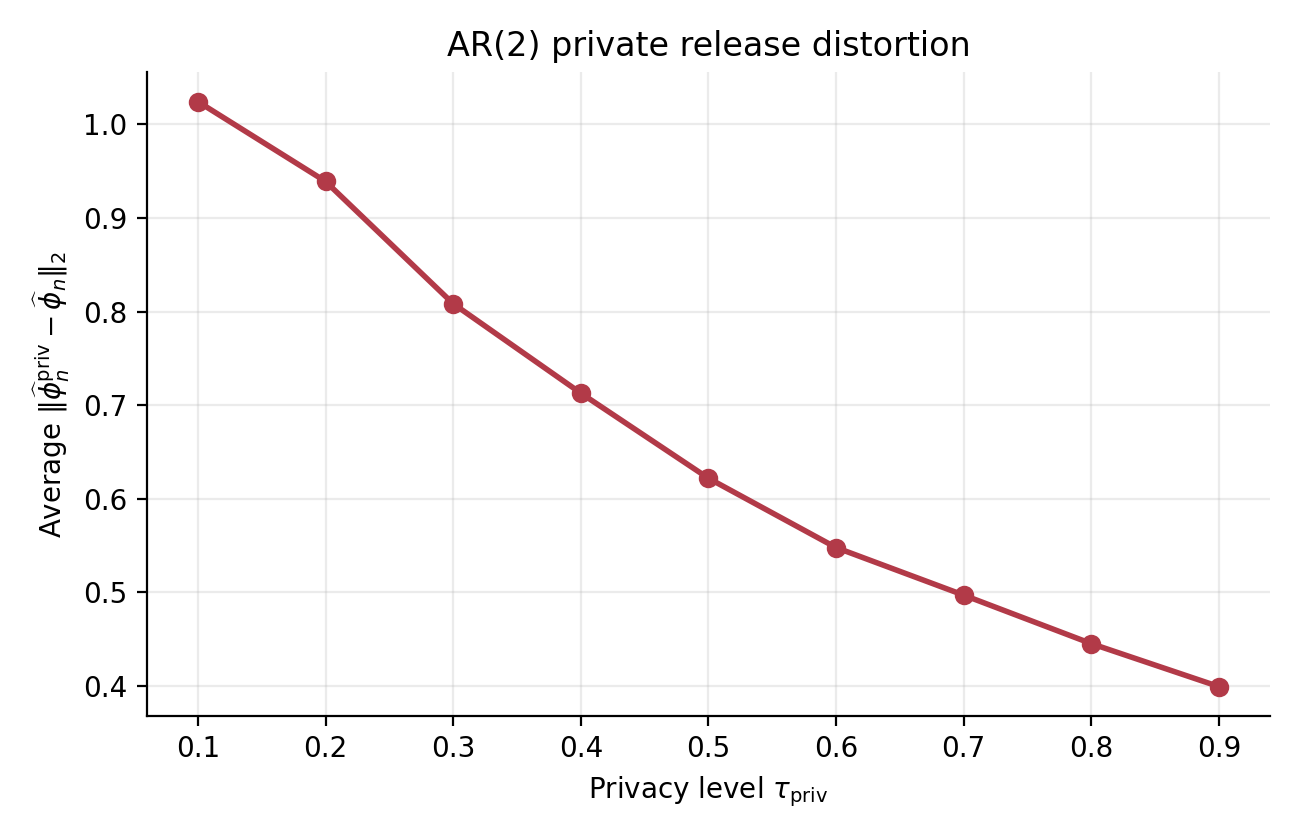}
\caption{Average Euclidean distance between the repaired public coefficient and
the nonprivate projected-moment statistic.}
\label{fig:ar2-distance-vs-tau}
\end{figure}

The nonprivate columns are the same in every row because the same
\(R=1000\) simulated paths are reused across privacy levels.  The scale in
\eqref{app:ar2-sigma} is proportional to \(1/\tau_{\rm priv}\), and the
average public-to-nonprivate distance decreases from approximately \(1.024\)
at \(\tau_{\rm priv}=0.1\) to approximately \(0.399\) at
\(\tau_{\rm priv}=0.9\).

The ratio of the coupling bound to the structural radius is
\[
        \frac{2L_{\rm LS}L_{\Phi_{\rm LS}}}
             {1-\alpha_{\rm AR}},
\]
and the numerical run additionally uses the factor-two-conservative Gaussian
constant.  At the stronger privacy levels, the public release is therefore
dominated by noise and by the subsequent stability repair.  The distortion quantifies the cost of this horizon-uniform calibration.

\clearpage

\section{Supplementary numerical material}
\label{app:numerical-supplement}
\setcounter{table}{0}
\renewcommand{\thetable}{\thesection.\arabic{table}}
\renewcommand{\theHtable}{\theHsection.\arabic{table}}

This note gives the finite-noise risk comparison and the exceptional-event
bounds over the path-length grid.  The comparisons use the positive-projection
benchmark of Section~\ref{sec:release-design-examples} under both the paper's standing $\ell^1$ coupling
envelopes and the Euclidean coupling envelopes used for the output-level
Gaussian geometry.

\subsection{Finite-noise comparison of softmax and positive projection}

Let $d=4$, $m=d^2=16$, and
\[
 K_0(\alpha)=(1-\alpha)\frac{\mathbf1\mathbf1^\top}{d}+\alpha I_d,
 \qquad
 F_0=\frac1dK_0(\alpha),
\]
viewed as a vector in $\Delta_m$.  Table~\ref{tab:finite-noise} uses $\alpha=0.3$ and isolates
privacy-induced risk by setting the empirical flow equal to $F_0$.
Write $\varphi$ for the standard Gaussian density and $r\in\{1,2\}$ for the
index of the envelope norm $\|\cdot\|_r$.  The scales are
\[
 \sigma_{{\rm pr},r}=\frac{C_\varphi b_{{\rm pr},r}}{\tau_{\rm sm}},
 \qquad
 \sigma_{{\rm sm},r}=\frac{C_\varphi b_{{\rm sm},r}}{\tau_{\rm sm}},
 \qquad C_\varphi=\frac1{\sqrt{2\pi}}.
\]
Indeed, $\frac12\|\partial_v\varphi\|_{L^1}=C_\varphi\|v\|_2
\le C_\varphi\|v\|_1$ for every direction $v$.  The $\ell^1$ block uses
the standing calibration of the paper and the Euclidean block uses the
output geometry of Proposition~\ref{prop:flow-output-accounting}.  In both blocks the local
rows are sufficient scales from the displayed Dobrushin coupling, whereas the
structural rows use the exact first-order maximum over the row-TV tangent
class.

The projection benchmark is
\[
 \Pi_{\Delta_m^\delta},
 \qquad
 \Delta_m^\delta=\{p\in\Delta_m:p_a\ge\delta\ \text{for all }a\},
\]
with $\delta=10^{-4}$ and $\delta=F_{\min}/2$.  The final column is the Monte
Carlo frequency with which unregularized Euclidean projection produces at
least one zero cell.  Each row uses $2\times10^5$ Gaussian draws and the fixed
seed recorded in the accompanying script.

\begin{table}[ht]
\centering
\scriptsize
\caption{Finite-noise risk ratios (softmax/$\Pi_{\Delta_m^\delta}$) at the
linear Gaussian smoothing scales.  The first block uses $\ell^1$ coupling
envelopes and the second Euclidean coupling envelopes.}
\label{tab:finite-noise}
\resizebox{\textwidth}{!}{%
\begin{tabular}{l l c c c c c c c c c}
\toprule
norm & class & $\tau_{\rm sm}$ & $\sigma_{\rm pr}/F_{\min}$
& \multicolumn{3}{c}{Forward KL risk}
& \multicolumn{3}{c}{Euclidean risk} & zero-cell frequency \\
\cmidrule(lr){5-7}\cmidrule(lr){8-10}
& & & & first order & $\delta=10^{-4}$ & $\delta=F_{\min}/2$
& first order & $\delta=10^{-4}$ & $\delta=F_{\min}/2$ & \\
\midrule
$\ell^1$ & local & 0.50 & 0.018 & 1.130 & 1.129 & 1.129 & 1.660 & 1.660 & 1.660 & $0/200000$\\
& local & 0.25 & 0.035 & 1.130 & 1.129 & 1.129 & 1.660 & 1.661 & 1.661 & $0/200000$\\
& local & 0.05 & 0.177 & 1.130 & 1.081 & 1.088 & 1.660 & 1.667 & 1.671 & $0/200000$\\
& structural & 0.50 & 0.703 & 1.008 & 0.420 & 1.640 & 1.481 & 1.715 & 2.236 & 0.625450\\
& structural & 0.25 & 1.407 & 1.008 & 0.509 & 2.533 & 1.481 & 2.365 & 3.208 & 0.987875\\
& structural & 0.05 & 7.034 & 1.008 & 1.797 & 10.962 & 1.481 & 2.690 & 4.322 & 1.000000\\
\addlinespace
$\ell^2$ & local & 0.50 & 0.009 & 1.065 & 1.064 & 1.064 & 1.564 & 1.564 & 1.564 & $0/200000$\\
& local & 0.25 & 0.018 & 1.065 & 1.065 & 1.065 & 1.564 & 1.565 & 1.565 & $0/200000$\\
& local & 0.05 & 0.089 & 1.065 & 1.054 & 1.054 & 1.564 & 1.566 & 1.566 & $0/200000$\\
& structural & 0.50 & 0.272 & 0.608 & 0.534 & 0.603 & 0.894 & 0.900 & 0.938 & 0.000945\\
& structural & 0.25 & 0.544 & 0.608 & 0.288 & 0.837 & 0.894 & 0.950 & 1.183 & 0.309425\\
& structural & 0.05 & 2.720 & 0.608 & 0.504 & 2.808 & 0.894 & 2.089 & 3.025 & 0.999965\\
\bottomrule
\end{tabular}}
\end{table}

The local comparisons remain close to their leading coefficients when the
noise is small.  The structural ordering depends on both the envelope norm and
the finite-noise geometry.  Under the standing $\ell^1$ calibration, the
leading structural ratios already exceed one.  Under Euclidean envelopes they
are below one, but the ordering changes as the noise grows and depends on the
public positivity floor.  Against unregularized projection, softmax retains
the exact forward log-loss advantage established in the main paper: its output
is positive, whereas projection has infinite expected forward KL loss whenever
a zero cell has positive probability.

\subsection{Exceptional-event bounds over the path-length grid}

Table~\ref{tab:appA-explicit-failure} reports the compact $n=5000$ results.  For completeness,
Table~\ref{tab:failure-grid} records upper bounds at each path length.
The script \texttt{anc/code/exceptional\_event\_bounds.py} selects a tilt and a positive test
vector for each cell type, evaluates the row bound of Lemma~\ref{lem:appA-explicit-cell-tail} using rational
arithmetic, and rounds the resulting probability bounds upward.
Entries above one are vacuous.  The small-$n$ portions of the utility figures are
therefore indexed by the smoothing allocation $\tau_{\rm sm}$ alone; the full
bound $\tau_{\rm sm}+\delta_{T,n}$ becomes useful at larger $n$.

\begin{table}[ht]
\centering
\scriptsize
\caption{Dependence of the explicit exceptional-event bounds on $n$ for
$\eta=0.01$.}
\label{tab:failure-grid}
\resizebox{\textwidth}{!}{%
\begin{tabular}{llcccccc}
\toprule
 & $\alpha$ & $n=250$ & $500$ & $1000$ & $2000$ & $5000$ & $10000$\\
\midrule
$\delta_{{\rm orb},n}$ & 0.0 & 10.9 & 3.63 & 0.549 & 0.0235 & $3.2\times10^{-6}$ & $1.2\times10^{-12}$\\
 & 0.1 & 9.49 & 2.90 & 0.299 & $3.4\times10^{-3}$ & $4.6\times10^{-9}$ & $7.6\times10^{-19}$\\
 & 0.2 & 11.3 & 4.68 & 0.820 & 0.0252 & $7.4\times10^{-7}$ & $2.0\times10^{-14}$\\
 & 0.3 & 14.1 & 7.52 & 2.15 & 0.174 & $9.3\times10^{-5}$ & $3.3\times10^{-10}$\\
\midrule
$\delta_{{\rm loc},n}$ & 0.0 & 46.9 & 4.62 & 0.0742 & $3.4\times10^{-5}$ & $4.0\times10^{-15}$ & $1.1\times10^{-31}$\\
 & 0.1 & 41.0 & 3.03 & 0.0180 & $6.5\times10^{-7}$ & $3.2\times10^{-20}$ & $1.9\times10^{-42}$\\
 & 0.2 & 58.5 & 6.07 & 0.0659 & $7.8\times10^{-6}$ & $1.4\times10^{-17}$ & $2.9\times10^{-37}$\\
 & 0.3 & 89.1 & 12.5 & 0.242 & $9.2\times10^{-5}$ & $5.0\times10^{-15}$ & $3.8\times10^{-32}$\\
\bottomrule
\end{tabular}}
\end{table}

\subsection{Reproducibility code}
\subsubsection*{First-order envelope calculation}
\begin{lstlisting}[language=Python]
import numpy as np, itertools

d=4; m=d*d

def setup(alpha):
    K0=(1-alpha)*np.full((d,d),1/d)+alpha*np.eye(d)
    F0=(K0/d).reshape(-1)
    PH=np.eye(m)-np.ones((m,m))/m
    return K0,F0,PH

def idx(i,k): return i*d+k

def norms(v,F0,PH,kind='l1'):
    if kind=='l1':
        return np.linalg.norm(v,1), np.linalg.norm(v/F0,1)  # raw log-score l1 modulus
    return np.linalg.norm(v), np.linalg.norm(PH@(v/F0))

def local_class(alpha,kmax=1000,kind='l1'):
    K0,F0,PH=setup(alpha)
    res={}
    for x in range(d):
      for j in range(d):
       for jp in range(d):
        if j==jp: continue
        epr=esm=0.
        for k in range(kmax):
          pk=(1-alpha)*alpha**k
          if pk<1e-20: break
          for u in range(d):
            v=np.zeros(m)
            v[idx(x,j)]+=1; v[idx(x,jp)]-=1
            v[idx(j,j)]+=k; v[idx(jp,jp)]-=k
            v[idx(j,u)]+=1; v[idx(jp,u)]-=1
            a,b=norms(v,F0,PH,kind)
            epr+=pk*a/d; esm+=pk*b/d
        res[(x,j,jp)]=(epr,esm)
    return max(x[0] for x in res.values()),max(x[1] for x in res.values())

def orbit_class(alpha,kind='l1'):
    K0,F0,PH=setup(alpha)
    rows=[(a,b) for a in range(d) for b in range(d) if a!=b]
    bpr=bsm=0.
    for combo in itertools.product(rows,repeat=d):
      E=np.zeros((d,d))
      for i,(a,b) in enumerate(combo): E[i,a]+=1; E[i,b]-=1
      c=E.sum(axis=0)
      dF=(c[:,None]/(d*(1-alpha)))*K0+E/d
      v=dF.reshape(-1)
      a,b=norms(v,F0,PH,kind)
      bpr=max(bpr,a); bsm=max(bsm,b)
    return bpr,bsm

for alpha in [0.1,0.2,0.3]:
    for kind in ['l1','l2']:
      lp,ls=local_class(alpha,kind=kind); op,os=orbit_class(alpha,kind=kind)
      print(alpha,kind,'local',lp,ls,ls/lp,'orbit',op,os,os/op)
\end{lstlisting}

\subsubsection*{Finite-noise risk calculation}
\begin{lstlisting}[language=Python]
from __future__ import annotations
import numpy as np

d=4;m=d*d;Cq=1/np.sqrt(2*np.pi)

def F0_of(alpha):
    K0=(1-alpha)*np.full((d,d),1/d)+alpha*np.eye(d)
    return (K0/d).reshape(-1)

def proj_simplex(Y):
    U=-np.sort(-Y,axis=1);css=np.cumsum(U,axis=1)-1
    k=np.arange(1,Y.shape[1]+1);cond=U-css/k>0
    r=cond.shape[1]-1-np.argmax(cond[:,::-1],axis=1)
    tau=css[np.arange(Y.shape[0]),r]/(r+1)
    return np.maximum(Y-tau[:,None],0)

def proj_delta(Y,delta):
    s=1-m*delta
    return delta+s*proj_simplex((Y-delta)/s)

def kl(F,G):
    with np.errstate(divide='ignore'):
        return np.sum(F*np.log(F/G),axis=1)

def run_block(name,env,N=200000):
    rng=np.random.default_rng(20260925)
    alpha=.3;F0=F0_of(alpha);fmin=F0.min();J=np.diag(F0)-np.outer(F0,F0)
    out=[]
    for cls,(bpr1,bsm1,scale) in env.items():
      for tau in [.5,.25,.05]:
        spr=Cq*bpr1*scale/tau;ssm=Cq*bsm1*scale/tau
        Z=rng.standard_normal((N,m))
        Y=np.log(F0)+ssm*Z;G=np.exp(Y-Y.max(1,keepdims=True));G/=G.sum(1,keepdims=True)
        kl_sm=kl(F0[None,:],G).mean();mse_sm=((G-F0)**2).sum(1).mean()
        Y2=F0+spr*Z;P0=proj_simplex(Y2);pzero=(P0.min(1)<=0).mean()
        res=[]
        for delta in [1e-4,fmin/2]:
          Pd=proj_delta(Y2,delta)
          res.append((kl(F0[None,:],Pd).mean(),((Pd-F0)**2).sum(1).mean()))
        kl_sm_fo=ssm**2/2*(1-np.sum(F0**2));kl_pr_fo=spr**2/2*(1-1/m)*np.sum(1/F0)
        mse_sm_fo=ssm**2*np.sum(J**2);mse_pr_fo=spr**2*(m-1)
        row=(name,cls,tau,spr/fmin,kl_sm_fo/kl_pr_fo,kl_sm/res[0][0],kl_sm/res[1][0],mse_sm_fo/mse_pr_fo,mse_sm/res[0][1],mse_sm/res[1][1],pzero)
        out.append(row)
        print(' & '.join([name,cls,f'{tau:.2f}',f'{spr/fmin:.3f}',f'{row[4]:.3f}',f'{row[5]:.3f}',f'{row[6]:.3f}',f'{row[7]:.3f}',f'{row[8]:.3f}',f'{row[9]:.3f}',(f'{pzero:.8f}' if pzero else '0/200000')]))
    return out

if __name__=='__main__':
  l1={'structural':(3.8571428571428577,68.57142857142858,.01),'local':(4.857142857142862,91.42857142857153,1/5000)}
  l2={'structural':(1.491472358415793,20.60315014550851,.01),'local':(2.43613491340561,44.5139033563516,1/5000)}
  run_block('l1',l1)
  run_block('l2',l2)
\end{lstlisting}



\begin{thebibliography}{10}

\bibitem{Adamczak2008}
Rados{\l}aw Adamczak.
\newblock A tail inequality for suprema of unbounded empirical processes with
  applications to {Markov} chains.
\newblock {\em Electronic Journal of Probability}, 13:1000--1034, 2008.

\bibitem{AdamczakBednorz2015}
Rados{\l}aw Adamczak and Witold Bednorz.
\newblock Exponential concentration inequalities for additive functionals of
  {Markov} chains.
\newblock {\em ESAIM: Probability and Statistics}, 19:440--481, 2015.

\bibitem{AlquierFrielEverittBoland2016NoisyMonteCarlo}
Pierre Alquier, Nial Friel, Richard Everitt, and Aidan Boland.
\newblock Noisy {M}onte {C}arlo: Convergence of {M}arkov chains with
  approximate transition kernels.
\newblock {\em Statistics and Computing}, 26(1--2):29--47, 2016.

\bibitem{AthreyaNey1978NewApproach}
Krishna~B. Athreya and Peter~E. Ney.
\newblock A new approach to the limit theory of recurrent markov chains.
\newblock {\em Transactions of the American Mathematical Society},
  245:493--501, 1978.

\bibitem{BalleBartheGaboardiGeumlek2019Mixing}
Borja Balle, Gilles Barthe, Marco Gaboardi, and Joseph Geumlek.
\newblock Privacy amplification by mixing and diffusion mechanisms.
\newblock In {\em Advances in Neural Information Processing Systems 32}, pages
  13277--13287, 2019.

\bibitem{BarndorffNielsenSchou1973}
Ole Barndorff-Nielsen and Georg Schou.
\newblock On the parametrization of autoregressive models by partial
  autocorrelations.
\newblock {\em Journal of Multivariate Analysis}, 3:408--419, 1973.

\bibitem{BednorzLatuszynskiLatala2008}
Witold Bednorz, Krzysztof {\L}atuszy{\'n}ski, and Rafa{\l} Lata{\l}a.
\newblock A regeneration proof of the central limit theorem for uniformly
  ergodic {Markov} chains.
\newblock {\em Electronic Communications in Probability}, 13:85--98, 2008.

\bibitem{Billingsley1999Convergence}
Patrick Billingsley.
\newblock {\em Convergence of Probability Measures}.
\newblock Wiley Series in Probability and Statistics. John Wiley \& Sons, 2
  edition, 1999.

\bibitem{BrockwellDavis1991}
Peter~J. Brockwell and Richard~A. Davis.
\newblock {\em Time Series: Theory and Methods}.
\newblock Springer, 1991.

\bibitem{DeDekenCoolsVanDeynsePutmanBarbe2025CarePathwayMC}
V.-J. De~Deken, W.~Cools, H.~Van~Deynse, K.~Putman, and K.~Barb{\'e}.
\newblock A {M}arkov {C}hain methodology for care pathway mapping using health
  insurance data, a study case on pediatric {TBI}.
\newblock {\em Computer Methods and Programs in Biomedicine}, 263:108659, 2025.

\bibitem{DelMoralLedouxMiclo2003Contraction}
Pierre Del~Moral, Michel Ledoux, and Laurent Miclo.
\newblock On contraction properties of {M}arkov kernels.
\newblock {\em Probability Theory and Related Fields}, 126(3):395--420, 2003.

\bibitem{Dobrushin1956NonstationaryI}
R.~L. Dobrushin.
\newblock Central limit theorem for nonstationary {M}arkov chains. {I}.
\newblock {\em Theory of Probability and Its Applications}, 1(1):65--80, 1956.

\bibitem{DworkLei2009}
Cynthia Dwork and Jing Lei.
\newblock Differential privacy and robust statistics.
\newblock In {\em Proceedings of the 41st Annual ACM Symposium on Theory of
  Computing}, pages 371--380. ACM, 2009.

\bibitem{DworkMcSherryNissimSmith2006}
Cynthia Dwork, Frank McSherry, Kobbi Nissim, and Adam Smith.
\newblock Calibrating noise to sensitivity in private data analysis.
\newblock In {\em Theory of Cryptography Conference}, pages 265--284. Springer,
  2006.

\bibitem{DworkRoth2014}
Cynthia Dwork and Aaron Roth.
\newblock {\em The Algorithmic Foundations of Differential Privacy}.
\newblock Now Publishers, 2014.

\bibitem{FangSantos2019Directional}
Zheng Fang and Andres Santos.
\newblock Inference on directionally differentiable functions.
\newblock {\em The Review of Economic Studies}, 86(1):377--412, 2019.

\bibitem{FeldmanMironovTalwarThakurta2018Iteration}
Vitaly Feldman, Ilya Mironov, Kunal Talwar, and Abhradeep Thakurta.
\newblock Privacy amplification by iteration.
\newblock In {\em 2018 IEEE 59th Annual Symposium on Foundations of Computer
  Science}, pages 521--532, 2018.

\bibitem{FerreHerveLedoux2013}
D{\'e}borah Ferr{\'e}, Lo{\"i}c Herv{\'e}, and James Ledoux.
\newblock Regular perturbation of {$V$}-geometrically ergodic {Markov} chains.
\newblock {\em Journal of Applied Probability}, 50:184--194, 2013.

\bibitem{FoucrierEtAl2022HospitalPathwaysCOVID}
Arnaud Foucrier, Jules Perrio, Johann Grisel, Pascal Cr{\'e}pey, Etienne Gayat,
  Antoine Vieillard-Baron, Fr{\'e}d{\'e}ric Batteux, Tobias Gauss, Pierre
  Squara, Seak-Hy Lo, Matthias Wargon, and Romain Hellmann.
\newblock Transition matrices model as a way to better understand and predict
  intra-hospital pathways of {COVID}-19 patients.
\newblock {\em Scientific Reports}, 12:17508, 2022.

\bibitem{HeMachanavajjhalaDing2014Blowfish}
Xi~He, Ashwin Machanavajjhala, and Bolin Ding.
\newblock {Blowfish} privacy: Tuning privacy-utility trade-offs using policies.
\newblock In {\em Proceedings of the 2014 ACM SIGMOD International Conference
  on Management of Data}, SIGMOD '14, pages 1447--1458, New York, NY, USA,
  2014. Association for Computing Machinery.

\bibitem{HervePene2010}
Lo{\"i}c Herv{\'e} and Fran{\c c}oise P{\`e}ne.
\newblock The {Nagaev--Guivarc'h} method via the {Keller--Liverani} theorem.
\newblock {\em Bulletin de la Soci{\'e}t{\'e} Math{\'e}matique de France},
  138:415--489, 2010.

\bibitem{HoreMcElroyRoy2025MultivariatePrivacy}
Gaurab Hore, Tucker~S. McElroy, and Anindya Roy.
\newblock Achieving privacy utility balance for multivariate time series data.
\newblock {\em Journal of Privacy and Confidentiality}, 15(3):1--28, 2025.

\bibitem{JarrowLandoTurnbull1997CreditSpreads}
Robert~A. Jarrow, David Lando, and Stuart~M. Turnbull.
\newblock A {M}arkov model for the term structure of credit risk spreads.
\newblock {\em The Review of Financial Studies}, 10(2):481--523, 1997.

\bibitem{JohndrowMattingly2017Coupling}
James~E. Johndrow and Jonathan~C. Mattingly.
\newblock Coupling and decoupling to bound an approximating {M}arkov chain,
  2017.

\bibitem{JoulinOllivier2010Curvature}
Ald{\'e}ric Joulin and Yann Ollivier.
\newblock Curvature, concentration and error estimates for markov chain monte
  carlo.
\newblock {\em The Annals of Probability}, 38(6):2418--2442, 2010.

\bibitem{KellerLiverani1999}
Gerhard Keller and Carlangelo Liverani.
\newblock Stability of the spectrum for transfer operators.
\newblock {\em Annali della Scuola Normale Superiore di Pisa, Classe di
  Scienze, Serie IV}, 28:141--152, 1999.

\bibitem{KiferMachanavajjhala2014Pufferfish}
Daniel Kifer and Ashwin Machanavajjhala.
\newblock {Pufferfish}: A framework for mathematical privacy definitions.
\newblock {\em ACM Transactions on Database Systems}, 39(1):3:1--3:36, 2014.

\bibitem{Kingman1961}
J.~F.~C. Kingman.
\newblock A convexity property of positive matrices.
\newblock {\em Quarterly Journal of Mathematics. Oxford. Second Series},
  12:283--284, 1961.

\bibitem{KontoyiannisMeyn2003}
Ioannis Kontoyiannis and Sean~P. Meyn.
\newblock Spectral theory and limit theorems for geometrically ergodic markov
  processes.
\newblock {\em The Annals of Applied Probability}, 13(1):304--362, 2003.

\bibitem{KontoyiannisMeyn2005}
Ioannis Kontoyiannis and Sean~P. Meyn.
\newblock Large deviations asymptotics and the spectral theory of
  multiplicatively regular markov processes.
\newblock {\em Electronic Journal of Probability}, 10:61--123, 2005.

\bibitem{LeeLatuszynski2014ABC}
Anthony Lee and Krzysztof {\L}atuszy{\'n}ski.
\newblock Variance bounding and geometric ergodicity of {M}arkov chain {M}onte
  {C}arlo kernels for approximate {B}ayesian computation.
\newblock {\em Biometrika}, 101(3):655--671, 2014.

\bibitem{Lemanczyk2021}
Micha{\l} Lema{\'n}czyk.
\newblock General {Bernstein}-like inequality for additive functionals of
  {Markov} chains.
\newblock {\em Journal of Theoretical Probability}, 34:1426--1454, 2021.

\bibitem{Lindvall1992Coupling}
Torgny Lindvall.
\newblock {\em Lectures on the Coupling Method}.
\newblock Wiley, 1992.

\bibitem{MalikThomas2012TransitionMatrixCreditRatings}
M.~Malik and L.~C. Thomas.
\newblock Transition matrix models of consumer credit ratings.
\newblock {\em International Journal of Forecasting}, 28(2):261--272, 2012.

\bibitem{McElroyRoyHore2023FLIP}
Tucker~S. McElroy, Anindya Roy, and Gaurab Hore.
\newblock {FLIP}: A utility preserving privacy mechanism for time series.
\newblock {\em Journal of Machine Learning Research}, 24(111):1--29, 2023.

\bibitem{MedinaAguayoLeeRoberts2016NoisyMH}
Felipe~J. Medina-Aguayo, Anthony Lee, and Gareth~O. Roberts.
\newblock Stability of noisy {M}etropolis--{H}astings.
\newblock {\em Statistics and Computing}, 26(6):1187--1211, 2016.

\bibitem{MeynTweedie2009}
Sean~P. Meyn and Richard~L. Tweedie.
\newblock {\em Markov Chains and Stochastic Stability}.
\newblock Cambridge University Press, 2 edition, 2009.

\bibitem{Mitrophanov2005Sensitivity}
A.~Yu. Mitrophanov.
\newblock Sensitivity and convergence of uniformly ergodic markov chains.
\newblock {\em Journal of Applied Probability}, 42(4):1003--1014, 2005.

\bibitem{Monahan1984}
John~F. Monahan.
\newblock A note on enforcing stationarity in autoregressive-moving average
  models.
\newblock {\em Biometrika}, 71(2):403--404, 1984.

\bibitem{Newburgh1951}
J.~D. Newburgh.
\newblock The variation of spectra.
\newblock {\em Duke Mathematical Journal}, 18:165--176, 1951.

\bibitem{NeyNummelin1987a}
Peter Ney and Esa Nummelin.
\newblock Markov additive processes. i. eigenvalue properties and limit
  theorems.
\newblock {\em The Annals of Probability}, 15(2):561--592, 1987.

\bibitem{NeyNummelin1987b}
Peter Ney and Esa Nummelin.
\newblock Markov additive processes. ii. large deviations.
\newblock {\em The Annals of Probability}, 15(2):593--609, 1987.

\bibitem{NissimRaskhodnikovaSmith2007}
Kobbi Nissim, Sofya Raskhodnikova, and Adam Smith.
\newblock Smooth sensitivity and sampling in private data analysis.
\newblock In {\em Proceedings of the 39th Annual ACM Symposium on Theory of
  Computing}, pages 75--84. ACM, 2007.

\bibitem{Nummelin1978Splitting}
Esa Nummelin.
\newblock A splitting technique for harris recurrent markov chains.
\newblock {\em Zeitschrift f{\"u}r Wahrscheinlichkeitstheorie und Verwandte
  Gebiete}, 43(4):309--318, 1978.

\bibitem{Ollivier2009Ricci}
Yann Ollivier.
\newblock Ricci curvature of markov chains on metric spaces.
\newblock {\em Journal of Functional Analysis}, 256(3):810--864, 2009.

\bibitem{PierquinEtAl2024}
Cl{\'e}ment Pierquin, Aur{\'e}lien Bellet, Marc Tommasi, and Matthieu Boussard.
\newblock {R{\'e}nyi Pufferfish} privacy: general additive noise mechanisms and
  privacy amplification by iteration via shift reduction lemmas.
\newblock In {\em Proceedings of the 41st International Conference on Machine
  Learning}, volume 235 of {\em Proceedings of Machine Learning Research},
  pages 40762--40794. PMLR, 2024.

\bibitem{PolyanskiyWu2017SDPI}
Yury Polyanskiy and Yihong Wu.
\newblock Strong data-processing inequalities for channels and {B}ayesian
  networks.
\newblock In {\em Convexity and Concentration}, volume 161 of {\em The IMA
  Volumes in Mathematics and its Applications}, pages 211--249. Springer, 2017.

\bibitem{RudolfSchweizer2018Perturbation}
Daniel Rudolf and Nikolaus Schweizer.
\newblock Perturbation theory for markov chains via wasserstein distance.
\newblock {\em Bernoulli}, 24(4A):2610--2639, 2018.

\bibitem{Schaefer1974}
Helmut~H. Schaefer.
\newblock {\em Banach Lattices and Positive Operators}.
\newblock Springer, Berlin, 1974.

\bibitem{SongWangChaudhuri2017Pufferfish}
Shuang Song, Yizhen Wang, and Kamalika Chaudhuri.
\newblock {Pufferfish} privacy mechanisms for correlated data.
\newblock In {\em Proceedings of the 2017 ACM International Conference on
  Management of Data}, SIGMOD '17, pages 1291--1306, New York, NY, USA, 2017.
  Association for Computing Machinery.

\bibitem{SonnenbergBeck1993MarkovMDM}
Frank~A. Sonnenberg and J.~Richard Beck.
\newblock Markov models in medical decision making: A practical guide.
\newblock {\em Medical Decision Making}, 13(4):322--338, 1993.

\bibitem{Thorisson2000Coupling}
Hermann Thorisson.
\newblock {\em Coupling, Stationarity, and Regeneration}.
\newblock Springer, 2000.

\bibitem{vanDerVaart1998Asymptotic}
A.~W. van~der Vaart.
\newblock {\em Asymptotic Statistics}.
\newblock Cambridge Series in Statistical and Probabilistic Mathematics.
  Cambridge University Press, 1998.

\bibitem{Villani2009OptimalTransport}
C{\'e}dric Villani.
\newblock {\em Optimal Transport: Old and New}.
\newblock Springer, 2009.

\bibitem{Wolfer2020}
Geoffrey Wolfer.
\newblock Mixing time estimation in ergodic {Markov} chains from a single
  trajectory with contraction methods.
\newblock In {\em Proceedings of the 31st International Conference on
  Algorithmic Learning Theory}, volume 117 of {\em Proceedings of Machine
  Learning Research}, pages 890--905. PMLR, 2020.

\end{thebibliography}
\end{document}